\documentclass[11pt]{amsart}
\usepackage{amsmath,amssymb,latexsym,soul,amsthm,color,enumitem,graphicx,tikz, mathtools,microtype}

\usepackage{amsfonts,amsmath,amsthm,latexsym,amssymb,marvosym,esint,xfrac,bbm,amssymb}

\usepackage[colorlinks=true, urlcolor=blue, citecolor=red, linkcolor=blue]{hyperref}
\usepackage[english]{babel}
\usepackage[left=2.5cm,right=2.5cm,top=2.7cm,bottom=2.7cm]{geometry}

\usepackage[normalem]{ulem}
\usepackage{subfig,float,tikzscale,tikz,pgfplots}
\pgfplotsset{compat=1.18}
\usetikzlibrary{patterns}
\usepgfplotslibrary{fillbetween}
\usepackage{cancel}
\numberwithin{equation}{section}

\newtheorem{theorem}{Theorem}[section]
\theoremstyle{plain}
\newtheorem{lemma}[theorem]{Lemma}
\theoremstyle{plain}
\newtheorem{proposition}[theorem]{Proposition}
\theoremstyle{plain}

\newtheorem{definition}[theorem]{Definition}
\theoremstyle{definition}
\newtheorem{remark}{Remark}[section]

\newcommand{\osc}{\operatornamewithlimits{osc}}

\newcommand{\beq}{\begin{equation}}
\newcommand{\eeq}{\end{equation}}

\def\Xint#1{\mathchoice
    {\XXint\displaystyle\textstyle{#1}}%
    {\XXint\textstyle\scriptstyle{#1}}%
    {\XXint\scriptstyle\scriptscriptstyle{#1}}%
    {\XXint\scriptscriptstyle\scriptscriptstyle{#1}}%
    \!\int}
\def\XXint#1#2#3{\setbox0=\hbox{$#1{#2#3}{\int}$}
    \vcenter{\hbox{$#2#3$}}\kern-0.5\wd0}
\def\bint{\Xint-}
\def\bint{\Xint-}
\def\dashint{\Xint{\raise4pt\hbox to7pt{\hrulefill}}}
\def\dashiint{\bint\kern-0.15cm\bint}

\title[On the  continuity of solutions to nonlocal doubly nonlinear parabolic equations...]{On the  continuity of solutions to nonlocal doubly nonlinear parabolic equations with mixed regimes}
\author{M. Savchenko,  I. Skrypnik, Y. Yevgenieva}
\begin{document}
%%%%%%%%%%%%%%%%%%%%%%%%%%%%%%%%%%%%%%%%%%%%%%%%%%%
%%%%%%%%%%%%%%%%%%%%%%%%%%%%%%%%%%%%%%%%%%%%
\begin{abstract} 
In this paper we are interesting with the continuity of locally bounded local weak solutions to the equation
\begin{equation*}
(|u|^{q-1}u)_t+ V.P. \int\limits_{\mathbb{R}^N}\frac{|u(x, t)-u(y, t)|^{p-2}}{|x-y|^{N+sp}}(u(x, t)-u(y, t))\,dy=0,\quad 0<s<1,\quad q\neq p-1.
\end{equation*}

\vskip0.2cm 
\noindent
{\bf{MSC 2020:} } 35R11, 35B65, 35K55.

\vskip0.1cm 
%%%%%%%%%%%%%%%%%%%%%%%%%%%%%%%%%%%%%%%%%%%%%%%%%%%
\noindent
{\bf{Key Words}}: {Nonlocal  Doubly Nonlinear Parabolic Equations,  Continuity}

%%%%%%%%%%%%%%%%%%%%%%%%%%%%%%%%%%%%%%%%%%%%%%%%%%%
\end{abstract}

\maketitle

	\begin{center}
		%\begin{minipage}{9cm}
			\small
			\tableofcontents
		%\end{minipage}
	\end{center}

%\addtocontents{toc}{\protect\setcounter{tocdepth}{1}}

%%%%%%%%%%%%%%%%%%%%%%%%%%%%%%%%%%%%%%%%%%%%%%%%%%%%%%%%%%%%%%%%%%%%%%%
\section{\bf Introduction and Main Results}
In this paper, we extend our previous results for local doubly nonlinear parabolic equations in the mixed regimes \cite{CiaHenSavSkrYev2026arxiv, Skr2026arxiv} to the nonlocal setting. More precisely, we consider the nonlocal parabolic equation
\begin{equation}\label{eq1.1}
(|u|^{q-1}u)_t+\mathcal{L}u=0,\quad (x, t)\in \Omega_T,\quad q >0,
\end{equation}
where $\Omega_T:=\Omega\times(0,T)$ and $\Omega\subset\mathbb{R}^N$ is a bounded domain. For $p>1$, the nonlocal operator $\mathcal{L}$ is formally defined by
\begin{equation}\label{eq1.2}
\mathcal{L} u= \operatorname{P.V.} \int\limits_{\mathbb{R}^N} K(x, y, t) |u(x, t)- u(y, t)|^{p-2}(u(x, t)- u(y, t))\,dy.
\end{equation}
Here, $\operatorname{P.V.}$ denotes the principal value of the integral. The kernel $K : \mathbb{R}^n \times \mathbb{R}^N \times (0, T) \rightarrow \mathbb{R}_+$ is assumed to be measurable, symmetric with respect to the spatial variables, and to satisfy
uniformly in $t$:
\begin{equation}\label{eq1.3}
\frac{K_1}{|x-y|^{N+sp}} \leqslant K(x, y, t)=K(y, x, t)\leqslant \frac{K_2}{|x-y|^{N+sp}},\quad \text{a. e.}\quad x, y \in \mathbb{R}^N, 
\end{equation}
for almost every $x,y\in\mathbb{R}^N$, uniformly with respect to $t\in(0,T)$, with some $0< K_1 < K_2$ and $s\in (0, 1)$, $sp<N$.  
The parameters $K_1$, $K_2$, $p$, $q$, $s$, and $N$ will be collectively referred to as the \emph{data}. Throughout the paper, $\gamma$ denotes a generic positive constant that depends only on the data and whose value may change from line to line.

\subsection{Continuity}

We postpone the formal definition of local weak solutions until Section~\ref{sec:aux} and first state our main regularity result.

\begin{theorem}\label{th1.1}
Let $u$ be a locally bounded local weak solution to \eqref{eq1.1}--\eqref{eq1.3} in $\Omega_T$. Assume that either
\begin{equation}\label{eqCondition1}
0<q< p-1,\quad 1<p<2,\quad sp+N(p-2) >0,
\end{equation}
or
\begin{equation}\label{eqCondition2}
q>p-1,\quad p>2,\quad sqp +N(p-q-1) >0.
\end{equation}
Then $u\in C(\Omega_T)$. 

More precisely, there exist constants $\gamma>0$ and
$\varepsilon,\beta\in(0,1)$, depending only on the data, such that the
following holds. Let $0<r<R<\widetilde R$ and suppose that
$$
Q_{R,\omega^{q-p+1}R^{sp}}(x_0,t_0)
\subset
Q_{\widetilde R,\widetilde R^{sp}}(x_0,t_0)
\subset\Omega_T,
$$
where
\begin{equation*}
    \omega
    :=
    2\operatorname*{ess\,sup}_{(x,t)\in
    Q_{\widetilde R,\widetilde R^{sp}}(x_0,t_0)}
    |u(x,t)|
    +\gamma
    \left(
    \int_{t_0-\widetilde R^{sp}}^{t_0}
    \int_{\mathbb{R}^N\setminus B_{\widetilde R}(x_0)}
    \frac{|u(x,t)|^{p-1}}
         {|x-x_0|^{N+sp}}
    \,dx\,dt
    \right)^{1/q}.
\end{equation*}
For $\mu\in(0,1)$, set
\begin{equation*}
    \mathcal{I}_{\mu}(r,R):=
    \int_{t_0-\omega^{q-p+1}R^{sp}
    \left(\frac{r}{R}\right)^{\mu sp}}^{t_0}
    \int_{\mathbb{R}^N\setminus B_{\widetilde R}(x_0)}
    \frac{|u(x,t)|^{p-1}}
         {|x-x_0|^{N+sp}}
    \,dx\,dt.
\end{equation*}
If $q>p-1$ and $p>2$, then
\begin{equation}\label{eqContinuity}
    \operatorname*{osc}_{
    Q_{\varepsilon r,\,
    \omega^{q-p+1}(\varepsilon r)^{sp}}(x_0,t_0)}
    u
    \leq
    \gamma\omega
    \left(\frac{r}{R}\right)^{\beta(1-\mu)}
    +\gamma\,\mathcal{I}_{\mu}(r,R)^{1/q}.
\end{equation}
If $q<p-1$ and $p<2$, then
\begin{equation}\label{eqContinuity1}
    \operatorname*{osc}_{
    Q_{\varepsilon r,\,
    \omega^{q-p+1}(\varepsilon r)^{sp}}(x_0,t_0)}
    u
    \leq
    \gamma\omega
    \left(\frac{r}{R}\right)^{\beta(1-\mu)}
    +\gamma\,\mathcal{I}_{\mu}(r,R)^{1/q}
    +\gamma\,\omega^{1-q}\,\mathcal{I}_{\mu}(r,R).
\end{equation}
\end{theorem}

\begin{remark}
The results obtained in this paper also provide all the ingredients needed to establish H\"older continuity in the doubly degenerate and doubly singular cases. These include the De Giorgi-type Lemma~\ref{lemDG}, the De Giorgi-type Lemma under an initial measure condition, Lemma~\ref{lemDGmeasuredata}, and the expansion of positivity results for $q>0$ and $p>1$, Theorems~\ref{prExpDoblyNonl} and~\ref{prExpDoblyDeg}. Here, we focus on the mixed degenerate/singular and singular/degenerate cases, which appear to be the most delicate.
\end{remark}

\subsection{Expansion of positivity}

Further important results of this paper concern the expansion of positivity, a key tool in regularity theory, particularly in the proofs of H\"older continuity and Harnack inequalities. Roughly speaking, these results convert measure-theoretic information about a solution into a pointwise bound in a smaller spatial region over a later time interval. In the nonlocal setting, this conclusion is obtained unless the relevant tail term is large.

We use the following result to establish H\"older continuity in the mixed degenerate--singular and singular--degenerate regimes, which appear to be the most delicate cases; see Theorem~\ref{th1.1}. Its potential applications extend beyond these regimes. In particular, it may also be useful in proving Harnack inequalities or establishing H\"older continuity in the doubly singular case, i.e., $q>p-1$ and $p<2$.

\begin{theorem}\label{prExpDoblyNonl}
Let $u$ be a locally bounded local weak sub(super)-solution to \eqref{eq1.1}--\eqref{eq1.3} in $\Omega_T$, and let $q> p-1$. Construct the cylinder $Q_{4r, \omega^{q-p+1}(4r)^{sp}}(x_0, t_0)\subset \mathcal{Q}$ and assume that
\begin{equation}\label{eqE1}
|B_{\frac{3}{4} r}(x_0)\cap\big\{\pm (\mu^{\pm}-u(\cdot, t))\geqslant \xi\,\omega\big\}|\geqslant \alpha|B_{\frac{3}{4} r}(x_0)|,
\end{equation}

for all $t\in (t_0-b\,\omega^{q-p+1} r^{sp}, t_0)$, with some $b$, $\xi$, $\alpha \in (0, 1)$. Then there exist numbers $\epsilon_*$, $\xi_*\in (0, 1)$, depending only on the data, $\xi$, $\alpha$, and $b$, such that either
\begin{equation}\label{eqE2}
\operatorname{Tail}(u_{\pm}, \mathcal{Q}) > \frac{1}{4}\,\epsilon_*\,\omega,
\end{equation}
or 
\begin{equation}\label{eqE3}
\mp u(x, t)\geqslant \frac{1}{4}\xi_*\,\xi\,\omega,\quad  (x, t)\in B_{\frac{r}{2}}(x_0)\times (t_0-\frac{1}{4}\,b\,\omega^{q-p+1} r^{sp}, t_0),
\end{equation}
provided that 
\begin{equation}\label{eqE4}
\pm\mu^{\pm}\leqslant \epsilon_*\,\omega.
\end{equation}
\end{theorem}

The next theorem is not used in the proof of Theorem~\ref{th1.1}, but we include it because it is of independent interest. It may be useful in establishing Harnack inequalities or proving H\"older continuity in the doubly degenerate case, i.e., $q<p-1$ and $p>2$. For a related application to Harnack inequalities in the case $q=1$ and $p>2$, we refer the reader to \cite{Lia2026arxiv}.

\begin{theorem}\label{prExpDoblyDeg}
Let $u$ be a locally bounded local weak sub(super)-solution to \eqref{eq1.1}--\eqref{eq1.3} in $\Omega_T$ and let $q< p-1$. Construct the cylinder 
$$Q^+_{r, \eta}=B_r(x_0)\times(t_0, t_0+\eta), \quad \eta =\delta (\xi \omega)^{q-p+1} r^{sp},$$
with some $\delta$, $\xi \in (0, 1)$, and assume that
\begin{equation}\label{eqExpDeg1}
|Q^+_{\frac{3}{4} r, \eta}\cap\big\{\pm (\mu^{\pm}-u)\geqslant \xi\,\omega\big\}|\geqslant \alpha|Q_{\frac{3}{4} r, \eta}|,
\end{equation}
with some  $\alpha \in (0, 1)$. Then there exist numbers  $\delta_1\in (0, 1)$, depending only on the data, and $\xi_*\in (0, 1)$, depending additionally on $\alpha$ and $\delta$, such that,  if
\begin{equation}\label{eqExpDeg2}
\pm\mu^{\pm}+\,\,4\,\operatorname{Tail}(u_{\pm}, \mathcal{Q}) \leqslant\,{\epsilon_*}\,\omega,
\end{equation}
then
\begin{equation}\label{eqExpDeg3}
\mp u(x, t)\geqslant \frac{1}{4}\xi_*\,\xi\,\omega,\quad  (x, t)\in B_{\frac{r}{2}}(x_0)\times (t_0+\frac{3}{4}\delta_1 (\xi_*\xi \omega)^{q-p+1} r^{sp}, t_0+ \delta_1 (\xi_* \xi \omega)^{q-p+1} r^{sp}),
\end{equation}
provided that $B_{4r}(x_0)\times (t_0, t_0+\delta_1 (\xi_* \xi \omega)^{q-p+1} r^{sp})\subset \mathcal{Q}$.
\end{theorem}

\begin{remark}
In fact, it is sufficient to assume condition \eqref{eqExpDeg1} only at $t=t_0$. The corresponding measure estimate over the full time interval follows from a lemma on propagation of positivity in measure. We omit the statement of this lemma because it is not needed for our purposes.
\end{remark}

\subsection{Integral Harnack inequalities}

The proof of our main result, Theorem~\ref{th1.1}, relies on the following
$L_{\rm loc}^q$--$L_{\rm loc}^q$ Harnack inequalities. These estimates are
also of independent interest and may be useful in other contexts. We
therefore state them separately.

Let
\[
    \mathcal{Q}:=B_R(x_0)\times(T_1,T_2)\subset\Omega_T,
\]
and introduce numbers $\mu^+$, $\mu^-$,  $\omega$ satisfying
\begin{equation}\label{munu}
    \mu^+
    \geqslant
    \operatorname*{ess\,sup}_{\mathcal{Q}}u,
    \qquad
    \mu^-
    \leqslant
    \operatorname*{ess\,inf}_{\mathcal{Q}}u,
    \qquad
    \omega\geqslant\mu^+-\mu^-.
\end{equation}

\begin{theorem}\label{thLq}
Let $u$ be a locally bounded local weak solution to \eqref{eq1.1}--\eqref{eq1.3} in
$\Omega_T$, and assume that $q<p-1$ and $1<p<2$. For $0<\rho\leqslant R/2$, let
\[
    Q_{\rho,t-\eta}(x_0,t)
    :=B_\rho(x_0)\times(\eta,t)
    \subset\mathcal{Q}.
\]
Then, for every $\widetilde t\in(\eta,t)$, there holds
\begin{equation}\label{eqLq}
\begin{aligned}
&\sup\limits_{\eta\leqslant \tau\leqslant  \tilde{t}}\fint\limits_{B_{\frac{1}{2}\rho}(x_0)\times\{\tau\}}\pm\big(|\mu^{\pm}|^{q-1}\mu^{\pm}-|u|^{q-1}u\big)\,dx \leqslant \gamma \inf\limits_{\tilde{t}\leqslant\tau \leqslant t}\fint\limits_{B_{\rho}(x_0)\times\{\tau\}}\pm\big(|\mu^{\pm}|^{q-1}\mu^{\pm}-|u|^{q-1}u\big)\,dx
\\&+\gamma\bigg[
\big[\max(\mu^+, -\mu^-)\big]^{\frac{(1-q)(p-1)}{2-p}}
\Big(\frac{t-\eta}{\rho^{sp}}\Big)^{\frac{1}{2-p}}+\big[\operatorname{Tail}((u-\mu^{\pm})_{\pm}, \mathcal{Q})\big]^q\bigg],
\end{aligned}
\end{equation}
where $\gamma>0$ depends only on the data.
\end{theorem}

\begin{theorem}\label{thLq,1}
Let $u$ be a locally bounded local weak solution to \eqref{eq1.1}--\eqref{eq1.3} in
$\Omega_T$, and assume that $q>p-1$ and $p>2$. For $0<\rho\leqslant R/2$, let $Q_{\rho,t-\eta}(x_0,t)   \subset\mathcal{Q}$.
Then, for every $\widetilde t\in(\eta,t)$, there holds
\begin{equation}\label{eqLq,1}
\begin{aligned}
&\sup\limits_{\eta\leqslant \tau\leqslant \tilde{t}}\fint\limits_{B_{\frac{1}{2} \rho }(x_0)\times\{\tau\}}\pm\big(|\mu^{\pm}|^{q-1}\mu^{\pm}-|u|^{q-1}u\big)\, dx \leqslant \gamma
\inf\limits_{\tilde{t}\leqslant\tau\leqslant t}\fint\limits_{B_{\rho}(x_0)\times\{\tau\}} \pm\big(|\mu^{\pm}|^{q-1}\mu^{\pm}-|u|^{q-1}u\big)\,dx
\\&+\gamma
\Big[\Big(\frac{t-\eta}{\rho^{s p}}\Big)^{\frac{q}{q-p+1}}+\big[\operatorname{Tail}((u-\mu^{\pm})_{\pm}, \mathcal{Q})]^q\Big],
\end{aligned}
\end{equation}
where $\gamma>0$ depends only on the data.
\end{theorem}

%%%%%%%%%%%%%%%%%%%%%%%%%%%%%%%%%%%%%%%%%%%%%%%%%%%%%%%%%%%%%%%%%%%%%%%
\subsection{Overview of Related Results}

%In this subsection, we provide an overview of the development of the regularity theory for local and nonlocal doubly nonlinear equations, place our main result in this broader context, and discuss the main ideas and techniques used in its proof.

The local counterpart of \eqref{eq1.1} is the following doubly nonlinear parabolic equation:
\begin{equation}\label{eq:loc_dn_eq}
(|u|^{q-1}u)_t-\operatorname{div}(|\nabla u|^{p-2}\nabla u)=0,\qquad p>1,\ q>0.
\end{equation}
The regularity theory for \eqref{eq:loc_dn_eq} is by now well developed, although its behavior depends substantially on the relative position of $p$ and $q$. It is customary to distinguish the following cases:
\begin{itemize}
    \item $p-1=q$ and $p>1$: the Trudinger equation;
    \item $p-1>q$ and $p>2$: the doubly degenerate regime; 
    \item $p-1<q$ and $1<p<2$: the doubly singular regime; 
    \item ($p-1>q$ and $1<p<2$) or ($p-1<q$ and $p>2$): the mixed regimes.
\end{itemize}
In the existing literature, doubly nonlinear parabolic equations are commonly written in several closely related forms, with different choices of the nonlinearities in the time derivative and the diffusion term and, consequently, different parametrizations of the corresponding exponents. Although the parametrizations and the corresponding conditions on the exponents may differ from one formulation to another, the classification into doubly degenerate, doubly singular, and mixed regimes is preserved under the corresponding changes of variables. We therefore describe the available regularity results in terms of these regimes, independently of the particular formulation in which the equation is written.

The regularity theory has been developed to different extents in these regimes. In the Trudinger case ($p-1=q$), Gianazza and Vespri \cite{GiaVes2006} and Kinnunen, Kuusi \cite{KinKuu2007} established Harnack inequalities, while Kuusi, Siljander, and Urbano \cite{KuuSilUrb2012} and Kuusi, Laleoglu, Siljander, and Urbano \cite{KuuLalSilUrb2012} proved Hölder continuity. In the doubly degenerate and doubly singular cases, the regularity theory was developed in a series of works. Ivanov \cite{Iva1989, Iva1991-1, Iva1991-2} established Hölder estimates, including estimates near the boundary and uniform Hölder estimates for quasilinear parabolic equations admitting double degeneration. Porzio and Vespri \cite{PorVes1993} subsequently obtained Hölder estimates for local solutions of doubly nonlinear degenerate parabolic equations. Later, Fornaro and Sosio \cite{ForSos2008} established intrinsic Harnack estimates and derived  Hölder continuity consequences, while Henriques \cite{Hen2020} proved local Hölder regularity in the doubly singular setting. These results were subsequently extended to possibly sign-changing solutions by Bögelein, Duzaar, and Liao \cite{BogDuzLia2021}, Liao and Schätzler \cite{LiaSch2022}, and Bögelein, Duzaar, Liao, and Schätzler \cite{BogDuzLiaSch2023}.

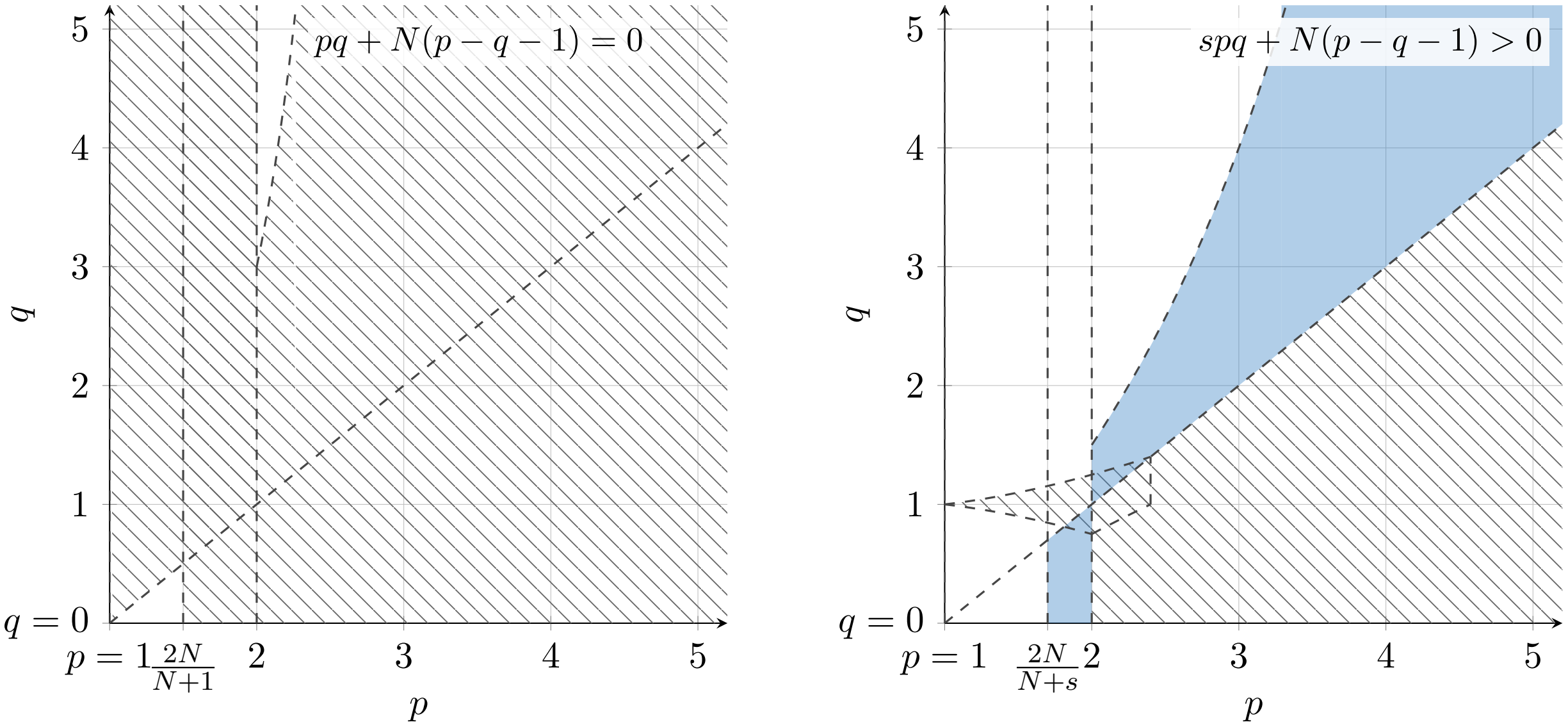
\begin{figure}[!ht]
\centering
\subfloat[
Local equation. The gray hatched regions indicate the parameter ranges covered by the existing H\"older regularity results.
\label{fig:loc}
]{%
\begin{minipage}[t]{0.48\textwidth}
    \centering
    \newcommand{\HatchDistance}{6pt}
\newcommand{\HatchThickness}{0.35pt}

\pgfdeclarepatternformonly[\HatchDistance,\HatchThickness]
{my45hatch}{\pgfpoint{0pt}{0pt}}{\pgfpoint{\HatchDistance}{\HatchDistance}}{\pgfpoint{\HatchDistance}{\HatchDistance}}%
{
  \pgfsetlinewidth{\HatchThickness}
  \pgfpathmoveto{\pgfpoint{0pt}{0pt}}
  \pgfpathmoveto{\pgfpoint{0pt}{\HatchDistance}}
\pgfpathlineto{\pgfpoint{\HatchDistance}{0pt}}
  \pgfusepath{stroke}
}

\definecolor{existinggray}{RGB}{105,105,105}
\definecolor{ourblue}{RGB}{78,140,190}
\definecolor{boundarygray}{RGB}{70,70,70}

\begin{tikzpicture}
\begin{axis}[
% Use \linewidth so the picture auto-fits inside subfigures/minipages
  width=1\linewidth,
  height=1\linewidth,
  scale=1,
  xmin=1, xmax=5.2,
  ymin=0, ymax=5.2,
  % Remove top/right borders (no box frame)
  axis lines=left,
  xlabel={$p$},
  ylabel={$q$},
  ylabel style={
			at={(axis description cs:-0.1,0.5)},
			anchor=south
		},
  xlabel style={
			at={(axis description cs:0.5,-0.1)},
			anchor=north
		},
  % Ticks: add special tick at p=1.5 with label 2N/(N+1)
  xtick={1,1.5,2,3,4,5},
  xticklabels={$p=1$,$\frac{2N}{N+1}$,2,3,4,5},
  % Remove duplicated "0" at the origin by hiding the y=0 label
  ytick={0,1,2,3,4,5},
  yticklabels={$q=0$,1,2,3,4,5},
  % Light grid at major ticks
  grid=both,
  major grid style={line width=0.2pt, draw=black!25},
  minor tick num=0,
  clip=true,
  unbounded coords=discard,
  restrict y to domain=0:5.2,
  % -------- Legend as a text box (NO line samples) --------
  legend entries={},
  legend pos=north east,
  legend cell align=left,
  legend style={
    draw=none,
    fill=white,
    fill opacity=0.85,
    text opacity=1,
    font=\small
  },
]

% Boundary: top and bottom of the plotting window
\addplot[name path=top, domain=0:5.2, samples=2, draw=none] {5.2};
\addplot[name path=bottom, domain=0:5.2, samples=2, draw=none] {0};

% Boundary: curve == lambda=1 (i.e., q=p-1)
\addplot[
  name path=curve,
  domain=1.02:5.2, samples=120,
  draw=none
] {x-1};

% Boundary: gline == q=3(p-1)/(3-p)
\addplot[
  name path=gline,
  domain=1:5.2, samples=120,
  draw=none
] {3*(x-1)/(3-x)};

% ------------------------------------------------------------
% LINES DRAWING
% ------------------------------------------------------------

% Draw Line: lambda=1
\addplot[dashed, semithick, draw=boundarygray, domain=1:5.2, samples=200] {x-1};

% Draw Line: q=3(p-1)/(3-p)
\addplot[dashed, semithick, draw=boundarygray, domain=2:3, samples=200] {3*(x-1)/(3-x)};

% Draw Line: Vertical interval boundaries
\addplot[dashed, semithick, draw=boundarygray] coordinates {(1,0) (1,5.2)};
\addplot[dashed, semithick, draw=boundarygray] coordinates {(1.5,0) (1.5,5.2)};
\addplot[dashed, semithick, draw=boundarygray] coordinates {(2,0) (2,5.2)};

% ------------------------------------------------------------
% REGIONS DRAWING
% ------------------------------------------------------------

% Draw region: lambda>1 and p>2
\addplot[
  pattern=my45hatch,
  pattern color=existinggray,
  draw=none
] fill between[
  of=bottom and curve,
  soft clip={domain=2:5.2}
];

% Draw region: lambda<1 and 1<p<2
\addplot[
  pattern=my45hatch,
  pattern color=existinggray,
  draw=none
] fill between[
  of=top and curve,
  soft clip={domain=1:2}
];

% Draw region: lambda<1 and p>2 and ... 
% q=5.2 -> p=N(q+1)/(N+q)=3*6.2/8.2 = 2.268292683
\addplot[
  pattern=my45hatch,
  pattern color=existinggray,
  draw=none
] fill between[
  of=gline and curve,
  soft clip={domain=2:2.268}
];
\addplot[
  pattern=my45hatch,
  pattern color=existinggray,
  draw=none
] fill between[
  of=top and curve,
  soft clip={domain=2.268:5.2}
];

% Draw region: lambda>1 and 1<p<2 and ...
\addplot[
  pattern=my45hatch,
  pattern color=existinggray,
  draw=none
] fill between[
  of=bottom and top,
  soft clip={domain=1.5:2}
];

% Caption for the Barenblatt curve 
\node[
  anchor=north west,
  fill=white, fill opacity=0.85, text opacity=1,
  inner sep=2pt,
  font=\small,
  align=left
] at (rel axis cs:0.32,0.98) {%
$pq+N(p-q-1)=0$%
};

\end{axis}
\end{tikzpicture}
\end{minipage}%
}%
\hfill
\subfloat[
Nonlocal equation. The gray hatched regions indicate the doubly
degenerate regime $p>2$, $0<q<p-1$, studied in \cite{Li2026}, and the curvilinear regions treated in \cite{AdiMod2025arxiv}. The blue regions indicate the parameter ranges covered by the present paper.
\label{fig:nonloc}
]{%
\begin{minipage}[t]{0.48\textwidth}
    \centering
    \newcommand{\HatchDistance}{6pt}
\newcommand{\HatchThickness}{0.35pt}

\definecolor{existinggray}{RGB}{105,105,105}
\definecolor{ourblue}{RGB}{61,133,198}%{78,140,190}
\definecolor{boundarygray}{RGB}{70,70,70}

\begin{tikzpicture}
\begin{axis}[
% Use \linewidth so the picture auto-fits inside subfigures/minipages
  width=1\linewidth,
  height=1\linewidth,
  scale=1,
  xmin=1, xmax=5.2,
  ymin=0, ymax=5.2,
  % Remove top/right borders (no box frame)
  axis lines=left,
  xlabel={$p$},
  ylabel={$q$},
  ylabel style={
			at={(axis description cs:-0.1,0.5)},
			anchor=south
		},
  xlabel style={
			at={(axis description cs:0.5,-0.1)},
			anchor=north
		},
  % Ticks: add special tick at p=1.5 with label 2N/(N+1)
  xtick={1,1.7,2,3,4,5},
  xticklabels={$p=1$,$\frac{2N}{N+s}$,2,3,4,5},
  % Remove duplicated "0" at the origin by hiding the y=0 label
  ytick={0,1,2,3,4,5},
  yticklabels={$q=0$,1,2,3,4,5},
  % Light grid at major ticks
  grid=both,
  major grid style={line width=0.2pt, draw=black!25},
  minor tick num=0,
  clip=true,
  unbounded coords=discard,
  restrict y to domain=0:5.2,
  % -------- Legend as a text box (NO line samples) --------
  legend entries={},
  legend pos=north east,
  legend cell align=left,
  legend style={
    draw=none,
    fill=white,
    fill opacity=0.85,
    text opacity=1,
    font=\small
  },
]

% Boundary: top and bottom of the plotting window
\addplot[name path=top, domain=0:5.2, samples=2, draw=none] {5.2};
\addplot[name path=bottom, domain=0:5.2, samples=2, draw=none] {0};

% Boundary: curve == lambda=1 (i.e., q=p-1)
\addplot[
  name path=curve,
  domain=1.02:5.2, samples=120,
  draw=none
] {x-1};

% Boundary: gline == q=3*(p-1)/(3-0.5*p)
\addplot[
  name path=gline,
  domain=1:5.2, samples=120,
  draw=none
] {3*(x-1)/(3-0.5*x)};

% Boundary Adimurthi: lambda>1 p>2 q<1: adi1 == q=p-1-(p-1)/(1+3/(0.5*p))
\addplot[
  name path=adi1,
  domain=2:2.4, samples=120,
  draw=none
] {x-1-(x-1)/(1+3/(0.5*x))};

% Boundary Adimurthi: lambda>1 p>2 q>1: adi2 == p=2*N/(N-s)

% Boundary Adimurthi: lambda<1 q>1: adi3 == q=1+(p-1)/(1+3/(0.5*p))
\addplot[
  name path=adi3,
  domain=1:2.4, samples=120,
  draw=none
] {1+(x-1)/(1+3/(0.5*x))};

% Boundary Adimurthi: lambda<1 q<1: adi4 == q=1-(p-1)/(1+3/(0.5*p))
\addplot[
  name path=adi4,
  domain=1:2, samples=120,
  draw=none
] {1-(x-1)/(1+3/(0.5*x))};

% ------------------------------------------------------------
% LINES DRAWING
% ------------------------------------------------------------

% Draw Line: lambda=1
\addplot[dashed, semithick, draw=boundarygray, domain=1:5.2, samples=200] {x-1};

% Draw Line: q=3*(p-1)/(3-0.5*p)
\addplot[dashed, semithick, draw=boundarygray, domain=2:4, samples=200] {3*(x-1)/(3-0.5*x)};

% Draw Adimurthi Lines
\addplot[dashed, semithick, draw=boundarygray, domain=2:2.4, samples=200] {x-1-(x-1)/(1+3/(0.5*x))};
\addplot[dashed, semithick, draw=boundarygray] coordinates {(2.4,1) (2.4,1.4)};
\addplot[dashed, semithick, draw=boundarygray, domain=1:2.4, samples=200] {1+(x-1)/(1+3/(0.5*x))};
\addplot[dashed, semithick, draw=boundarygray, domain=1:2, samples=200] {1-(x-1)/(1+3/(0.5*x))};

% Draw Line: Vertical interval boundaries
\addplot[dashed, semithick, draw=boundarygray] coordinates {(1,0) (1,5.2)};
\addplot[dashed, semithick, draw=boundarygray] coordinates {(1.7,0) (1.7,5.2)};
\addplot[dashed, semithick, draw=boundarygray] coordinates {(2,0) (2,5.2)};

% ------------------------------------------------------------
% REGIONS DRAWING
% ------------------------------------------------------------

% Draw region: lambda>1 and p>2
\addplot[
  pattern=my45hatch,
    pattern color=existinggray,
    draw=none
] fill between[
  of=bottom and curve,
  soft clip={domain=2:5.2}
];

% Draw Adimurthi regions
\addplot[
  pattern=my45hatch,
  pattern color=existinggray,
  draw=none
] fill between[
  of=adi1 and adi3,
  soft clip={domain=2:2.4}
];
\addplot[
  pattern=my45hatch,
  pattern color=existinggray,
  draw=none
] fill between[
  of=adi3 and adi4,
  soft clip={domain=1:2}
];

% Draw OUR region: lambda<1 and p>2 and ... 
% q=5.2 -> p=N(q+1)/(N+0.5*q)=3*6.2/5.6 = 3.321428571
\addplot[
  fill=ourblue,
  fill opacity=0.4,
  draw=none
] fill between[
  of=gline and curve,
  soft clip={domain=2:3.29}
];
\addplot[
  fill=ourblue,
  fill opacity=0.4,
  draw=none
] fill between[
  of=top and curve,
  soft clip={domain=3.29:5.2}
];

% Draw OUR region: lambda>1 and 1<p<2 and ...
\addplot[
  fill=ourblue,
  fill opacity=0.4,
  draw=none
] fill between[
  of=bottom and curve,
  soft clip={domain=1.7:2}
];

% Caption for the Barenblatt curve 
\node[
  anchor=north east,
  fill=white, fill opacity=0.85, text opacity=1,
  inner sep=2pt,
  font=\small,
  align=left
] at (rel axis cs:0.98,0.98) {%
$spq +N(p-q-1) >0$%
};

\end{axis}
\end{tikzpicture}
\end{minipage}%
}
\caption{Parameter ranges for the local H\"older continuity of solutions to local and nonlocal doubly nonlinear equations, illustrated for fixed values of $N$ and, in the nonlocal case, $s$.}
\end{figure}

The mixed regimes are more delicate, and the question of Hölder continuity in these cases remained open for a long time. Recently, Ciani, Henriques, Savchenko, Skrypnik, and Yevgenieva \cite{CiaHenSavSkrYev2026arxiv} established Hölder continuity in the mixed regimes up to the Barenblatt limits by means of integral Harnack inequalities. This result was subsequently extended to possibly sign-changing solutions by Skrypnik \cite{Skr2026arxiv}.
The parameter range for which H\"older continuity has been established for the local doubly-nonlinear equation \eqref{eq:loc_dn_eq} is illustrated in Fig.\,\ref{fig:loc}.

Alongside the developments in the local theory, nonlocal equations have attracted considerable attention in recent years. The first systematic results for the fractional elliptic $p$-Laplace equation
\begin{equation*}
    \mathcal{L}u=0 \qquad \text{in } \Omega,
\end{equation*}
where $\mathcal{L}$ is an operator of the type \eqref{eq1.2}, were obtained by Di Castro, Kuusi, and Palatucci. In \cite{CasKuuPal2014}, they proved a nonlocal Harnack inequality, and in \cite{CasKuuPal2016}, they studied the local behavior of fractional $p$-minimizers within the De Giorgi--Nash--Moser framework. Higher H\"older regularity in the superquadratic case was established by Brasco, Lindgren, and Schikorra in \cite{BraLinSch2018}. Moreover, Cozzi \cite{Coz2016} introduced a complementary approach through the notion of fractional De Giorgi classes and used this framework to prove local boundedness, H\"older continuity, and Harnack inequalities for a general class of nonlocal problems.

The regularity theory for the fractional parabolic $p$-Laplacian has also developed substantially. In the degenerate case $p\geq 2$, Brasco, Lindgren, and Str\"omqvist \cite{BraLinStr2021} obtained H\"older estimates with explicit exponents by adapting Moser's iteration method to the nonlocal parabolic setting. Ding, Zhang, and Zhou \cite{DinZhaZho2021} considered a nonhomogeneous parabolic fractional $p$-Laplace equation. Under suitable structural assumptions on the source term, they proved local boundedness of weak solutions and, in the superquadratic case, their H\"older continuity.

More recently, Liao \cite{Lia2024} established local H\"older regularity for a class of parabolic fractional $p$-Laplace equations with measurable kernels. The proof combines De Giorgi's iteration with a refinement of DiBenedetto's intrinsic scaling method and includes a careful control of the nonlocal tail during the reduction of the oscillation. In \cite{Lia2024a}, Liao further obtained a general modulus of continuity for locally bounded local weak solutions under a minimal tail condition. Nakamura \cite{Nak2023} studied fractional parabolic De Giorgi classes and proved local boundedness, semicontinuity, and a nonlocal weak Harnack estimate. In recent work \cite{KimLeePra2026}, Kim, Lee, and Prasad established local H\"older continuity for nonlocal porous medium and fast diffusion equations with general measurable kernels.

The regularity theory for nonlocal doubly nonlinear equations of the form \eqref{eq1.1} is much less complete. Most of the available results concern the nonlocal Trudinger equation, which corresponds to the balanced case $q=p-1$. An early contribution to this case is due to Banerjee, Garain, and Kinnunen \cite{BanGarKin2022}, where a local boundedness estimate for weak subsolutions, a reverse H\"older inequality for positive weak supersolutions, and a logarithmic decay estimate were proved. Adimurthi \cite{Adi2025arxiv} later established local H\"older continuity for bounded sign-changing weak solutions to the nonlocal Trudinger equation. Shang and Zhang \cite{ShaZha2026} proved weak Harnack estimates for weak supersolutions. Recently, Ciani and Nakamura \cite{CiaNak2026arxiv} developed a regularity theory for nonlocal parabolic De Giorgi classes and applied it to the nonlocal Trudinger equation.

Only a few results are currently available for the general case $q\neq p-1$. Banerjee, Garain, and Kinnunen \cite{BanGarKin2023} studied lower semicontinuity and the pointwise behavior of weak supersolutions to nonlocal doubly nonlinear parabolic equations. Misawa and Yamaura \cite{MisYam2025} proved an expansion of positivity for nonnegative weak supersolutions by adapting the intrinsic scaling to the nonlocal setting. H\"older continuity has been studied only recently. Li \cite{Li2026} established this property in the doubly degenerate case $p>2$ and $0<q<p-1$, under a suitable parabolic tail condition. Adimurthi and Modasiya \cite{AdiMod2025arxiv} obtained H\"older regularity in a part of the mixed singular-degenerate range. The parameter ranges currently covered by the existing H\"older regularity results for nonlocal doubly nonlinear equations are shown by the dashed regions in Fig.~\ref{fig:nonloc}.

\subsection{Novelty and significance}

The main result of this paper is Theorem~\ref{th1.1}, the H\"older continuity of local weak solutions to equation \eqref{eq1.1} in the mixed regimes. By extending the approach developed in \cite{CiaHenSavSkrYev2026arxiv, Skr2026arxiv} to the nonlocal setting, we prove H\"older continuity under the conditions \eqref{eqCondition1} and \eqref{eqCondition2}. The corresponding parameter ranges are shown in blue in Fig.\,\ref{fig:nonloc}, together with the ranges covered by the existing results, thereby illustrating the contribution of the present paper.

We also establish expansion of positivity results in Theorems~\ref{prExpDoblyNonl} and \ref{prExpDoblyDeg}, which provide tools for the further development of regularity theory for nonlocal doubly nonlinear equations. In particular, they may serve as key ingredients in proving H\"older continuity in the doubly singular and doubly degenerate regimes, as well as in establishing Harnack inequalities.

To prove the main result, we adapt standard techniques, including intrinsic scaling, expansion of positivity, oscillation reduction, and the method of alternatives, to the nonlocal setting. An additional difficulty arises from the nonlocal tail, which must be carefully controlled throughout the proof. At the same time, the nonlocal $p$-Laplace operator provides a mechanism for propagating positivity that compensates for the loss of information in the time direction. This mechanism, observed in the recent work of Liao \cite{Lia2026arxiv}, considerably simplifies the proof of the expansion of positivity for the nonlocal doubly-nonlinear equation \eqref{eq1.1}.

%%%%%%%%%%%%%%%%%%%%%%%%%%%%%%%%%%%%%%%%%%%%%%%%%%%%%%%%%%%%%%%%%%%%%%%
\subsection{Structure of the paper}

The paper is organized as follows. In Section \ref{sec:aux}, we introduce the notation and function spaces used throughout the paper and recall the definition of local weak solutions. We state the Sobolev embedding theorem and an algebraic lemma that will be used in the sequel. We then establish the energy estimates and De Giorgi-type lemmas needed for the subsequent arguments. Section \ref{sec:ExpPos} is devoted to the expansion of positivity. We first establish the corresponding result for the doubly nonlinear equation. For the parabolic $p$-Laplacian, two auxiliary lemmas are proved, concerning the propagation of positivity in measure and the shrinking of the measure of the corresponding sublevel sets. Combining these results with the De Giorgi-type lemmas from Section \ref{sec:aux}, we obtain the corresponding pointwise estimates in the singular case $1<p<2$ and in the degenerate case $p>2$.   Section \ref{sec:harnack} contains the proofs of the  $L^q_{loc}-L^q_{loc}$ Harnack type estimates in Theorems \ref{thLq} and \ref{thLq,1}, corresponding to the cases $q<p-1, p<2$ and $q>p-1, p>2$, respectively. Section \ref{sec:RedOsc} then uses these estimates to establish Proposition \ref{prMain}, which provides the required reduction of oscillation: if the local extrema are suitably controlled and the nonlocal tail and time scale are sufficiently small, the oscillation is reduced by a fixed factor in a smaller intrinsic cylinder. This oscillation decay is iterated in Section \ref{sec:ProofTh1} to obtain the Hölder continuity asserted in Theorem \ref{th1.1}.

%%%%%%%%%%%%%%%%%%%%%%%%%%%%%%%%%%%%%%%%%%%%%%%%%%%%%%%%%%%%%%%%%%%%%%%
\section{\bf Auxiliary Propositions}\label{sec:aux}

\subsection{Definitions and Notations}

\subsubsection{\textbf{Function Spaces}}

Let $p>1$ and $s\in(0,1)$. We define the fractional Sobolev space $W^{s,p}(\mathbb{R}^N)$ by
$$W^{s, p}(\mathbb{R}^N):=\big\{ u\in L^p(\mathbb{R}^N) : \int\limits_{\mathbb{R}^N}\int\limits_{\mathbb{R}^N}\frac{|u(x)-u(y)|^p}{|x-y|^{N+sp}}\,dx dy < \infty\big\},$$
equipped with the norm 
$$||u||_{W^{s, p}(\mathbb{R}^N)}:= \Big(\int\limits_{\mathbb{R}^N}|u|^p dx \Big)^{\frac{1}{p}}+
\bigg(\int\limits_{\mathbb{R}^N}\int\limits_{\mathbb{R}^N}\frac{|u(x)-u(y)|^p}{|x-y|^{N+sp}}\,dx dy\bigg)^{\frac{1}{p}}.$$
For a domain $\Omega\subset\mathbb{R}^N$, the corresponding fractional
Sobolev space $W^{s, p}(\Omega)$ is defined analogously. We also denote
$$W^{s, p}_0(\Omega):=\big\{ u\in W^{s, p} (\mathbb{R}^N): u=0 \quad \text{a.e. in}\quad\mathbb{R}^N\setminus\Omega\big\}.$$
In what follows, we need the following parabolic embedding, which is a standard consequence of the elliptic Sobolev embedding theorem  (see e.g. \cite[Proposition A.3]{Lia2024}).

\begin{lemma}\label{lemEmbedding}
Let $p\geqslant1$  and $s\in(0,1)$,  $sp<N$. For any function $u\in L^p(t_1, t_2; W^{s, p}(B_r(x_0)))\cap L^\infty (t_1, t_2; L^{2}(B_r(x_0)))$, compactly supported 
in $B_{r(1-\sigma)}(x_0)$ with some $\sigma \in (0, 1)$ and for  a.e.  $t\in (t_1, t_2)$, there holds
\begin{equation*}
\begin{aligned}
&\int\limits^{t_2}_{t_1}\int\limits_{B_r(x_0)}|u|^{p\left(1+\frac{2s}{N}\right)}dx dt
\leqslant 
\gamma \biggr(\sup\limits_{t\in (t_1, t_2)}\int\limits_{B_r(x_0)}|u|^{2}\,dx\biggr)^{\frac{sp}{N}}
\\&\times
\biggr(\int\limits^{t_2}_{t_1}\int\limits_{B_r(x_0)}\int\limits_{B_r(x_0)}
\frac{|u(x, t)-u(y, t)|^p}{|x-y|^{N+sp}}dx dy dt+\frac{1}{\sigma^{N+sp} r^{sp}}\int\limits^{t_2}_{t_1}\int\limits_{B_r(x_0)}|u|^p dx dt\biggr),
\end{aligned}
\end{equation*}
where $\gamma>0$ depends only on $N$, $s$, and $p$. 
\end{lemma}

\subsubsection{\textbf{Notion of Weak Solution}}

\begin{definition}
A measurable function
$u:\mathbb{R}^N\times(0,T]\rightarrow\mathbb{R}$ satisfying
\begin{equation}\label{eqDefinition1}
u\in C_{loc}(0, T; L^{q+1}_{loc}(\Omega))\cap L^p_{loc}(0, T; W^{s, p}_{loc}(\Omega))
\end{equation}
is called a local weak subsolution (supersolution) to \eqref{eq1.1}, with
the kernel $K$ satisfying \eqref{eq1.3}, if the following conditions
hold. For every compact subset $E\subset\Omega$ and every
subinterval $[t_1,t_2]\subset(0,T]$, we have
\begin{equation}\label{eqDefinition2}
\int\limits_{t_1}^{t_2}\int\limits_{\mathbb{R}^N}\frac{|u(x, t)|^{p-1}}{1+|x|^{N+sp}}\,dx dt <\infty,
\end{equation}
and
\begin{equation}\label{eqDefinition3}
\begin{aligned}
&\int\limits_{E}|u|^{q-1} u\varphi dx\Big|^{t_2}_{t_1}-\int\limits^{t_2}_{t_1}\int\limits_{E}|u|^{q-1}u \varphi_t\,dx dt
\\&+\int\limits^{t_2}_{t_1}\int\limits_{\mathbb{R}^N}\int\limits_{\mathbb{R}^N}K(x, y, t) |u(x, t)-u(y, t)|^{p-2}(u(x, t)-u(y, t))(\varphi(x, t)-\varphi(y, t))\,dx dy dt\leqslant ( \geqslant) 0,
\end{aligned}
\end{equation}
for every nonnegative test function
$$\varphi \in W^{1,q+1}_{loc}(0, T; L^{q+1}(E))\cap L^p_{loc}(0, T; W^{s, p}_0(E)).$$

A function that is both a local weak subsolution and a local weak
supersolution is called a local weak solution.
\end{definition}

We also introduce the following tail term, which naturally arises in the nonlocal setting:
\begin{equation}\label{eqTail}
\operatorname{Tail}\big(u, Q_{\rho, \theta}(x_0, t_0)\big):= \biggr(\int\limits^{t_0}_{t_0-\theta}\int\limits_{\mathbb{R}^N\setminus B_\rho(x_0)}\frac{|u(x, t)|^{p-1}}{|x-x_0|^{N+sp}}\,dx\,dt\biggr)^{\frac{1}{q}},
\end{equation}
where 
$$Q_{\rho, \theta}(x_0, t_0):=B_\rho(x_0)\times (t_0-\theta, t_0).$$

\subsection{Algebraic Lemma}

In what follows, we will need the following inequalities:
\begin{lemma}\label{lemAlg}
There exists  $c = c(p)>0$ such that
 \begin{equation}\label{eqalg1}
 \frac{1}{c}\,\big(|a|+|b|\big)^{p-1}|a-b|\leqslant ||a|^{p-1}a -|b|^{p-1} b|\leqslant c\,\big(|a|+|b|\big)^{p-1}|a-b|,\quad p>0, \quad a, b\in \mathbb{R},
 \end{equation}
 \begin{equation}\label{eqalg2}
 a^p-b^p\leqslant p a^{p-1}(a-b)\leqslant \epsilon a^p+\frac{c}{\epsilon^{p-1}} (a-b)^p,\quad p>1,\quad \epsilon>0,\quad a>b>0,
 \end{equation}
 \begin{equation}\label{eqalg3}
 a^\lambda-b^\lambda \geqslant \lambda(a-b)\,a^{\lambda-1},\quad 0<\lambda <1,\quad a>b>0.
 \end{equation}
\end{lemma}

\subsection{Energy Estimates}

\begin{lemma}\label{lemEnergy}
Let $u$ be a local weak sub(super)-solution to \eqref{eq1.1}-\eqref{eq1.3} in $\Omega_T$ and let $k(t)$ be absolutely continuous in $(0, T)$.
Then for every cylinder $Q_{8r, 8\eta}:=Q_{8r, 8\eta}(x_0, t_0)\subset \Omega_T$ and every piecewise smooth cutoff function $\zeta(x, t)$ compactly supported in $B_r:=B_r(x_0)$ for all
$t\in (t_0-\eta, t_0)$ there holds
\begin{equation}\label{eqenergy}
\begin{aligned}
\int\limits_{B_r\times\{\tau\}}\!\!\!g(u^{\pm}_{k(\tau)})\zeta^p\,dx\Big|^{t_0}_{t_0-\eta}&+\int\limits_{t_0-\eta}^{t_0}\int\limits_{B_r}\int\limits_{B_r}
\frac{|u^{\pm}_{k(\tau)}(x, \tau)-u^{\pm}_{k(\tau)}(y, \tau)|^p}{|x-y|^{N+sp}}\min[\zeta(x, \tau), \zeta(y, \tau)]^p\,dx dy d\tau\\
&+\int\limits^{t_0}_{t_0-\eta}\int\limits_{B_r}u^{\pm}_{k(\tau)}(x, \tau)\zeta^p(x, \tau)\,\bigg(\int\limits_{B_r}\frac{\big[u^{\mp}_{k(\tau)}(y, \tau)\big]^{p-1}}{|x-y|^{N+sp}}dy\bigg)\,dx\,d\tau\\
&\leqslant \mp\iint\limits_{Q_{r, \eta}}k'(\tau)h(u^{\pm}_{k(\tau)})\zeta^p(x, \tau) dxd\tau+\gamma \iint\limits_{Q_{r, \eta}}g(u^{\pm}_{k(\tau)})\zeta^{p-1}(x, \tau)|\zeta_\tau| dxd\tau\\
&+\gamma\int\limits^{t_0}_{t_0-\eta}\int\limits_{B_r}\int\limits_{B_r}\max[u^{\pm}_{k(\tau)}(x, \tau), u^{\pm}_{k(\tau)}(y, \tau)]^p\frac{|\zeta(x, \tau)-\zeta(y, \tau)|^p}{|x-y|^{N+sp}}\,dxdyd\tau\\
&+\int\limits^{t_0}_{t_0-\eta}\int\limits_{B_r}u^{\pm}_{k(\tau)}(x, \tau)\zeta^p(x, \tau)\bigg(\int\limits_{\mathbb{R}^N\setminus B_r}\frac{\big[u^{\pm}_{k(\tau)}(y, \tau)\big]^{p-1}}{|x-y|^{N+sp}} dy\bigg) dx d\tau.
\end{aligned}
\end{equation}
Here
$$g(u^{\pm}_{k(\tau)}):=\int\limits^{u^{\pm}_{k(\tau)}}_0|z\pm k(\tau)|^{q-1}\,z dz,\qquad h(u^{\pm}_{k(\tau)}):=\int\limits^{u^{\pm}_{k(\tau)}}_0|z\pm k(\tau)|^{q-1} dz.$$

\end{lemma}
\begin{proof}
Consider  the case of sub-solution, using $\varphi= u^{+}_{k(t)} \zeta^p$ as a testing function in
the weak formulation, the  resulting integral from the fractional diffusion term is treated as in \cite[Proposition 2.1]{Lia2024}.
Concerning the parabolic part, formally we can write
$$|u|^{q-1}u_t u^{+}_{k(t)}\zeta^p=\frac{\partial}{\partial t}\Big(\int\limits^u_{k(t)}|z|^{q-1}(z-k(t))_+ dz \zeta^p\Big)
+k'(t)\int\limits^u_{k(t)}|z|^{q-1} dz\zeta^p-p\int\limits^u_{k(t)}|z|^{q-1}(z-k(t))_+dz \zeta^{p-1}\zeta_t,$$
integrating this equality we arrive at the required conclusion. A rigorous treatment of the
time derivative can be adapted, for example, from \cite{BogDuzLia2021, BogDuzLiaSch2023}.
\end{proof}

\subsection{De Giorgi Type Lemma}

Construct the cylinder
$$\mathcal{Q}:=B_R(x_0)\times (t_1, t_2)\subset \Omega_T,$$
and let $\mu^+$, $\mu^-$ and $\omega$ be the numbers such that
\begin{equation}\label{munu}
\mu^+\geqslant \sup\limits_{\mathcal{Q}} u,\quad \mu^-\leqslant \inf\limits_{\mathcal{Q}} u,\quad \omega \geqslant \mu^+ -\mu^-.
\end{equation}
A standard consequence of the Energy estimates and Sobolev embedding theorem is the following De Giorgi type lemma.
\begin{lemma}\label{lemDG}
Let $u$ be a locally bounded, local weak sub(super)-solution to \eqref{eq1.1}-\eqref{eq1.3}. Fix $\xi \in (0, 1)$ and let $\rho\in (0, \frac{1}{2}R)$, $\theta >0$ be such that $Q_{\rho, \theta}:=Q_{\rho, \theta}(x_0, t_0) \subset \mathcal{Q}$. There exist numbers $C>1$ and $\nu \in (0, 1)$ depending only on the data and $\rho$, $\theta$,  $\xi\,\omega$ such that if
\begin{equation}\label{eqDG1}
\pm \mu^{\pm}\leqslant 16\,\xi\,\omega,
\end{equation}
and
\begin{equation}\label{eqDG2}
\big|Q_{\rho, \theta}\cap \big\{\pm u \geqslant -\xi\,\omega\big\}\big|\leqslant \nu |Q_{\rho, \theta}|,
\end{equation}
then either
\begin{equation}\label{eqDG3}
C\,\operatorname{Tail}(u_{\pm}, \mathcal{Q})\geqslant \,\xi\,\omega,
\end{equation}
or
\begin{equation}\label{eqDG4}
\pm u \leqslant -\frac{1}{4}\,\xi\,\omega,\quad \text{in}\quad Q_{\frac{1}{2}\rho, \frac{1}{2}\theta}.
\end{equation}
\end{lemma}
\begin{proof}
Throughout the proof, we assume that \eqref{eqDG3} fails, so that
\begin{equation}\label{eqDG5}
C\,\operatorname{Tail}(u_{\pm}, \mathcal{Q})\leqslant \,\xi\,\omega,
\end{equation}
where $C$ is a sufficiently large constant to be chosen later.

We consider the case of sub-solutions, the argument
for supersolutions being similar.
For $\sigma \in (0, 1]$ set
\[
\begin{aligned}
r_\sigma&:=\frac{\rho}{2}(1+\sigma),
&\qquad
\bar r_\sigma&:=\frac{r_\sigma+r_{\sigma/2}}{2},\\
\eta_\sigma&:=\frac{\theta}{2}(1+\sigma),
&
\bar\eta_\sigma&:=\frac{\eta_\sigma+\eta_{\sigma/2}}{2},
\end{aligned}
\]
and define the time-dependent levels
$$
k_\sigma(t):=\frac{1}{2}\xi\omega +\frac{1}{2}\sigma \xi \omega -\tilde{C}^q\,\mathcal{K}(t),
$$
where
$$\mathcal{K}(t):= (\xi\,\omega)^{1-q}\,
\int\limits_{t_1}^t\int\limits_{\mathbb{R}^N\setminus B_R(x_0)}\frac{[u_+(x, \tau)]^{p-1}}{|x-x_0|^{N+sp}}dx\, d\tau.$$

We also set
\[
\begin{aligned}
B_\sigma&:=B_{r_\sigma}(x_0),
&\qquad
\bar B_\sigma&:=B_{\bar r_\sigma}(x_0),\\
Q_\sigma&:=B_\sigma\times(t_0-\eta_\sigma,t_0),
&
\bar Q_\sigma&:=\bar B_\sigma\times(t_0-\bar\eta_\sigma,t_0).
\end{aligned}
\]
Define the cutoff function $\zeta(x, t):=\zeta_1(x)\zeta_2(t)$, where $\zeta_1(x)\in C^1_0(\bar{B}_\sigma)$ and $\zeta_2(t)\in C^1(\mathbb{R})$ satisfy the following conditions:
$$0\leqslant \zeta_1(x)\leqslant 1, \quad \zeta_1(x)=1 \quad \text{in}\quad B_{\sigma/2},\quad \text{and}\quad |\nabla \zeta_1(x)|\leqslant\frac{2}{r_\sigma-r_{\sigma/2}},$$
$$
 0\leqslant \zeta_2(t)\leqslant 1,\quad \zeta_2(t)=
\begin{cases}
0, & t\leqslant t_0-\bar\eta_\sigma,\\
1, & t\geqslant t_0-\eta_{\sigma/2},
\end{cases} \quad
|\zeta'_2(t)|\leqslant \frac{2}{\eta_\sigma-\eta_{\sigma/2}}.
$$

 We  use inequality \eqref{eqenergy} for the function $u^+_{-k_\sigma(t)}=(u+k_\sigma(t))_+$  and obtain
 \begin{equation}\label{eqDG6}
  \begin{aligned}
 &\sup\limits_{t_0-\bar{\eta}_{\sigma}\leqslant \tau \leqslant t_0}\int\limits_{\bar{B}_\sigma\times\{\tau\}}\,\,\int\limits^u_{-k_\sigma(\tau)}
 |z|^{q-1}(z+k_\sigma(\tau))\,dz\,\zeta^p\,dx\\&+\int\limits^{t_0}_{t_0-\bar{\eta}_\sigma}\int\limits_{\bar{B}_\sigma}\int\limits_{\bar{B}_\sigma}
 \frac{|u^+_{-k_\sigma(\tau)}(x, \tau) -u^+_{-k_\sigma(\tau)}(y, \tau)|^p}{|x-y|^{N+sp}}\min[\zeta(x, \tau), \zeta(y, \tau)]^p\,dx\,dy\,d\tau
 \\&\leqslant -\tilde{C}^q\,\iint\limits_{Q_\sigma}\mathcal{K}'(\tau)\,\int\limits^u_{-k_\sigma(\tau)}|z|^{q-1}\,
 dz\,\zeta^p\,dx\,d\tau+ \gamma \iint\limits_{Q_\sigma}\int\limits^u_{-k_\sigma(\tau)}
 |z|^{q-1}(z+k_\sigma(\tau))\,dz\zeta^{p-1}\,|\zeta'_\tau|dx \,d\tau\\&+\gamma \iint\limits_{Q_\sigma}\int\limits_{B_\sigma}\big[u^+_{-k_\sigma(\tau)}(x, \tau)+u^+_{-k_\sigma(\tau)}(y, \tau)\big]^p\,\frac{|\zeta(x, \tau)-\zeta(y, \tau)|^p}{|x-y|^{N+sp}}dx\, dy \,d\tau\\&+\gamma \iint\limits_{Q_\sigma}
 u^+_{-k_\sigma(\tau)}(x, \tau)\zeta^p(x, \tau)\bigg(\int\limits_{\mathbb{R}^N\setminus B_\sigma}\frac{\big[u^+_{-k_\sigma(\tau)}(y, \tau)\big]^{p-1}}{|x-y|^{N+sp}} dy\bigg)dx \,d\tau=\mathcal{J}_1+\mathcal{J}_2+\mathcal{J}_3+\mathcal{J}_4.
 \end{aligned}
  \end{equation}
By \eqref{eqDG1}  and the bound $k_\sigma(\tau)<\xi\omega$, we have in $\mathcal{Q}$
$$u^+_{k_\sigma(\tau)}\leqslant(\mu^++\xi\omega)_+\leqslant 17\,\xi\omega,$$
and
$$\int\limits^u_{-k_\sigma(\tau)} |z|^{q-1}(z+k_\sigma(\tau))\,dz\leqslant \int\limits^{8\xi \omega}_{-\xi \omega}|z|^{q-1}(z+\xi \omega) dz
\leqslant\int\limits^{8\xi \omega}_0z^q\,dz+\xi\omega\int\limits^{8\xi\omega}_0z^{q-1} dz\leqslant \gamma (\xi\omega)^{q+1},$$
so we estimate $\mathcal{J}_2$ as follows
\begin{equation*}
\mathcal{J}_2\leqslant \frac{\gamma (\xi \omega)^{q+1}}{\sigma \theta}\big|Q_\sigma\cap\big\{u\geqslant -k_\sigma(\cdot)\big\}\big|.
\end{equation*}
To estimate $\mathcal{J}_3$, we use the Lipschitz continuity of the spatial cutoff function,
$$
|\zeta(x,\tau)-\zeta(y,\tau)|
\leqslant \frac{\gamma}{\sigma\rho}|x-y|.
$$
Consequently,
\begin{equation*}
  \mathcal{J}_3\leqslant  \frac{\gamma (\xi \omega)^p}{\sigma^p \rho^{p}}\iint\limits_{Q_\sigma}\int\limits_{B_\sigma}\frac{\chi_{\{u\geqslant -k_\sigma(\cdot)\}}}{|x-y|^{N+(s-1)p}}dx\, dy\, d\tau
  \leqslant \frac{\gamma (\xi \omega)^p}{\sigma^p \rho^{ps}}\big|Q_\sigma\cap\big\{u\geqslant -k_\sigma(\cdot)\big\}\big|.
\end{equation*}
Choosing $C=4^{\frac{1}{q}}\tilde{C}$ and using \eqref{eqDG5}, we obtain
$$k_\sigma(\tau)\geqslant \frac{1}{4}\,\xi\,\omega.$$
We next establish a lower bound for the integral
appearing in $\mathcal{J}_1$. To this end, we first show that the quantity
$|u|+\frac{1}{2}|u-k_\sigma(\tau)|$ is comparable
to $\xi\omega$ whenever $u\geqslant-k_\sigma(\tau)$. For $u\geqslant k_\sigma(\tau)$, we have
$$
\frac{1}{4}\xi\omega \leqslant k_\sigma(\tau)\leqslant u\leqslant |u|+\frac{1}{2}| u-k_\sigma(\tau)|\leqslant  \frac{3}{2} u\leqslant   \frac{3}{2} \mu^{+}\leqslant 24 \xi\omega, $$
whereas for $-k_\sigma(\tau)\leqslant u\leqslant k_\sigma(\tau)$,
$$\frac{1}{8} \xi \omega \leqslant \frac{1}{2} k_\sigma(\tau)\leqslant |u|+\frac{1}{2}(k_\sigma(\tau) - u)\leqslant |u|+\frac{1}{2}|u-k_\sigma(\tau)|\leqslant 2 k_\sigma(\tau)\leqslant 2 \xi \omega.
$$
Combining these bounds with \eqref{eqalg1} from
Lemma~\ref{lemAlg} yields, for $ u \geqslant -k_\sigma(\tau)$
\begin{equation}\label{eqDG7}
\begin{aligned}
&\int\limits^{u}_{-k_\sigma(\tau)}|z|^{q-1} dz\geqslant \int\limits^{u}_{\frac{1}{2}(u-k_\sigma(\tau))}|z|^{q-1}\,dz=
\frac{1}{q}\Big[|u|^{q-1} u- \Big(\frac{1}{2}\Big)^q |u-k_\sigma(\tau)|^{q-1}(u-k_{\sigma}(\tau))\Big]\\&\geqslant 
\frac{1}{ \gamma}(u +k_\sigma(\tau))
\Big[|u|+\frac{1}{2} |u-k_\sigma(\tau)|\Big]^{q-1}\geqslant \frac{1}{\gamma}(\xi \omega)^{q-1}(u +k_\sigma(\tau))=\frac{1}{\gamma}(\xi \omega)^{q-1}\,u^+_{-k_\sigma(\tau)},
\end{aligned}
\end{equation}
and hence,
\begin{equation*}
\begin{aligned}
\mathcal{J}_1&\leqslant -\tilde{C}^q\frac{(\xi\omega)^{q-1}}{\gamma}\iint\limits_{Q_\sigma}u^+_{-k_\sigma(\tau)}\,\mathcal{K}'(\tau)\zeta^p\,dx\, d\tau
\\&=-\frac{\tilde{C}^q}{\gamma}\iint\limits_{Q_\sigma}u^+_{-k_\sigma(\tau)}(x, \tau)\,\zeta^p(x, \tau)\bigg(\,\int\limits_{\mathbb{R}^N\setminus B_R(x_0)}\frac{[u_+(y, \tau)]^{p-1}}{|y-x_0|^{N+sp}}\,dy\bigg)\,dx\,d\tau.
\end{aligned}
\end{equation*}
Finally, using the facts that
$$|y-x|\geqslant \frac{R-\bar{r}_\sigma}{R} |y-x_0|\geqslant \frac{1}{2}|y-x_0|,\quad x\in \bar{B}_\sigma,\quad y\in \mathbb{R}^N\setminus B_R,$$
and
$$|y-x|\geqslant r_\sigma-\bar{r}_\sigma= \frac{1}{8}\sigma\, \rho,\quad x\in \bar{B}_\sigma,\quad y\in \mathbb{R}^N\setminus B_\sigma,$$
we obtain
\begin{equation*}
\begin{aligned}
&\mathcal{J}_4\leqslant\gamma \iint\limits_{Q_\sigma}
 u^+_{-k_\sigma(\tau)}(x, \tau)\zeta^p(x, \tau)\bigg(\sup\limits_{x\in \bar{B}_\sigma}\,\,\int\limits_{\mathbb{R}^N\setminus B_R(x_0)}\frac{\big[u^+_{-k_\sigma(\tau)}(y, \tau)\big]^{p-1}}{|x-y|^{N+sp}} dy\bigg)dx\, d\tau \\&+\gamma \iint\limits_{Q_\sigma}
 u^+_{-k_\sigma(\tau)}(x, \tau)\zeta^p(x, \tau)\bigg(\sup\limits_{x\in \bar{B}_\sigma}\,\,\int\limits_{B_R(x_0)\setminus B_\sigma}\frac{\big[u^+_{-k_\sigma(\tau)}(y, \tau)\big]^{p-1}}{|x-y|^{N+sp}} dy\bigg)dx \,d\tau\\&\leqslant
 \gamma \iint\limits_{Q_\sigma}
 u^+_{-k_\sigma(\tau)}(x, \tau)\zeta^p(x, \tau)\bigg(\frac{(\xi\omega)^{p-1}}{R^{sp}}+\int\limits_{\mathbb{R}^N\setminus B_R(x_0)}\frac{\big[u_+(y, \tau)\big]^{p-1}}{|y-x_0|^{N+sp}} dy\bigg)dx\, d\tau\\&+\frac{\gamma}{\sigma^{N+sp}}\iint\limits_{Q_\sigma}
 u^+_{-k_\sigma(\tau)}(x, \tau)\zeta^p(x, \tau)\bigg(\int\limits_{B_R(x_0)\setminus B_\sigma}\frac{\big[u^+_{-k_\sigma(\tau)}(y, \tau)\big]^{p-1}}{
 |y-x_0|^{N+sp}} dy\bigg)dx\, d\tau\\&\leqslant \gamma \iint\limits_{Q_\sigma}
 u^+_{-k_\sigma(\tau)}(x, \tau)\zeta^p(x, \tau)\bigg(\int\limits_{\mathbb{R}^N\setminus B_R(x_0)}\frac{\big[u_+(y, \tau)\big]^{p-1}}{|y-x_0|^{N+sp}} dy\bigg)dx\, d\tau+\frac{\gamma (\xi \omega)^p}{\sigma^{N+sp}\rho^{sp}}\big|Q_\sigma\cap \big\{u\geqslant -k_\sigma(\cdot)\big\}\big|.
 \end{aligned}
\end{equation*}
The first term on the right-hand side of this inequality  cancels with the   right-hand side of the estimate for $\mathcal{J}_1$, 
provided that $\tilde{C}$ is chosen so that $\frac{\tilde{C}^q}{\gamma} = \gamma$.

Next we will estimate the left-hand side of \eqref{eqDG6}.  By \eqref{eqDG7}, we have 
\begin{multline*}
\int\limits^{u}_{-k_\sigma(\tau)}|z|^{q-1}(z+k_\sigma(\tau)) dz\geqslant \int\limits^{u}_{\frac{1}{2}(u-k_\sigma(\tau))}|z|^{q-1}(z+k_\sigma(\tau))\,dz
\\\geqslant \frac{1}{2}(u +k_\sigma(\tau))\,\int\limits^{u}_{\frac{1}{2}(u-k_\sigma(\tau))}|z|^{q-1}\,dz
\geqslant \frac{1}{\gamma}(\xi \omega)^{q-1}\,\big[u^+_{-k_\sigma(\tau)}\big]^2,
\end{multline*}
and consequently,
\begin{multline*}
\sup\limits_{t_0-\bar{\eta}_{\sigma}\leqslant \tau \leqslant t_0}\int\limits_{\bar{B}_\sigma\times\{\tau\}}\int\limits^u_{-k_\sigma(\tau)}
 |z|^{q-1}(z+k(\tau))\,dz\zeta^p\,dx\geqslant \frac{(\xi\omega)^{q-1}}{\gamma} \sup\limits_{t_0-\bar{\eta}_{\sigma}\leqslant \tau \leqslant t_0}\int\limits_{\bar{B}_\sigma\times\{\tau\}}\big[u^+_{-k_\sigma(\tau)}\big]^2\,\zeta^p\,dx.
\end{multline*}
Combining this with the previous estimates, we can rewrite \eqref{eqDG6} as
\begin{multline}\label{eqDG8}
(\xi \omega)^{q-1}\,\sup\limits_{t_0-\bar{\eta}_{\sigma}\leqslant \tau \leqslant t_0}\int\limits_{\bar{B}_\sigma\times\{\tau\}}\big[u^+_{-k_\sigma(\tau)}\big]^2\,\zeta^p\,dx\\+
\int\limits^{t_0}_{t_0-\bar{\eta}_\sigma}\int\limits_{\bar{B}_\sigma}\int\limits_{\bar{B}_\sigma}
 \frac{|u^+_{-k_\sigma(\tau)}(x, \tau) -u^+_{-k_\sigma(\tau)}(y, \tau)|^p}{|x-y|^{N+sp}}\min[\zeta(x, \tau), \zeta(y, \tau)]^p\,dx\,dy\,d\tau
\\\leqslant \frac{\gamma (\xi \omega)^p}{\sigma^\gamma \rho^{sp}}\Big[1+(\xi \omega)^{q+1-p}\frac{\rho^{sp}}{\theta}\Big]
\big|Q_\sigma\cap \big\{u\geqslant -k_\sigma(\cdot)\big\}\big|. 
\end{multline}

Now, using Lemma \ref{lemEmbedding}, we obtain 
\begin{multline*}
\big(\frac{\sigma}{4}\xi\omega\big)^{p(1+\frac{2s}{N})}\big|Q_{\sigma/2}\cap \big\{u\geqslant -k_{\sigma/2}(\cdot)\big\}\big|\leqslant
\iint\limits_{\bar{Q}_\sigma}\big[u^+_{-k_\sigma(\tau)}(x, \tau)\big]^{p(1+\frac{2s}{N})}[\zeta(x, \tau)]^{p(1+\frac{sp}{N})}\,dx \,d\tau \\\leqslant \gamma \bigg(\sup\limits_{t_0-\bar{\eta}_{\sigma}\leqslant \tau \leqslant t_0}\int\limits_{\bar{B}_\sigma\times\{\tau\}}\big[u^+_{-k_\sigma(\tau)}\big]^2\,\zeta^p\,dx\bigg)^{\frac{sp}{N}}\\\times
\bigg(\int\limits^{t_0}_{t_0-\bar{\eta}_\sigma}\int\limits_{\bar{B}_\sigma}\int\limits_{\bar{B}_\sigma}
 \frac{|u^+_{-k_\sigma(\tau)}(x, \tau)\zeta(x, \tau) -u^+_{-k_\sigma(\tau)}(y, \tau)\zeta(y,\tau)|^p}{|x-y|^{N+sp}}\,dx\,dy\,d\tau
+\frac{\gamma}{\sigma^\gamma\rho^{sp}}\iint\limits_{\bar{Q}_\sigma}[u^+_{-k_\sigma(\tau)}]^p dx\,d\tau \bigg).
\end{multline*}
To estimate the first term in the last line of the preceding inequality, we use
\begin{multline*}
|u^+_{-k_\sigma(\tau)}(x, \tau)\zeta(x, \tau) -u^+_{-k_\sigma(\tau)}(y, \tau)\zeta(y,\tau)|^p\\\leqslant
\gamma|u^+_{-k_\sigma(\tau)}(x, \tau) -u^+_{-k_\sigma(\tau)}(y, \tau)|^p\zeta^p(x, \tau)+\gamma |\zeta(x, \tau) -\zeta(y,\tau)|^p[u^+_{-k_\sigma(\tau)}(x, \tau)]^p.
\end{multline*}
Substituting this estimate into the preceding inequality, and then applying \eqref{eqDG8} together with the estimate for $\mathcal{J}_3$, and setting
\[
\mathbf{Y}(\sigma):=
\frac{\big|Q_{\sigma}\cap \big\{u\geqslant -k_{\sigma}(\cdot)\big\}\big|}
{|Q_{\sigma}|},
\]
we arrive at
\begin{equation*}
\mathbf{Y}(\sigma/2)\leqslant \frac{\gamma}{\sigma^\gamma}
\Big((\xi\omega)^{p-1-q}\frac{\theta}{\rho^{sp}}\Big)^{\frac{sp}{N}}\Big[1+(\xi \omega)^{q+1-p}\frac{\rho^{sp}}{\theta}\Big]^{1+\frac{sp}{N}}
\big[\mathbf{Y}(\sigma)\big]^{1+\frac{sp}{N}}.
\end{equation*}
By interpolation this inequality yields $\lim\limits_{\sigma \rightarrow 0}Y(\sigma)=0$, provided that
$$\mathbf{Y}(1)\leqslant \nu:=\frac{1}{\gamma}(\xi \omega)^{q+1-p}\frac{\rho^{sp}}{\theta}\Big[1+(\xi \omega)^{q+1-p}\frac{\rho^{sp}}{\theta}\Big]^{-1-\frac{N}{sp}}.$$
This condition follows from \eqref{eqDG2}, since
$$\big|Q_{\rho, \theta}\cap\big\{u\geqslant -k_1(\cdot)\big\}\big|\leqslant \big|Q_{\rho, \theta}\cap\big\{u\geqslant -\xi\,\omega\big\}\big|\leqslant \nu\,|Q_{\rho, \theta}|.$$
 Together with the above choice of $C=4^{\frac{1}{q}}\tilde{C}$, this yields \eqref{eqDG4} and completes the proof.
\end{proof}
\begin{remark}\label{rem:nu}
We will use Lemma \ref{lemDG} with the choice $\theta=b(\xi\omega)^{q-p+1}\,r^{sp}$ with some $b\in (0, 1]$. Calculations give that the number
$$\nu=\frac{1}{\gamma}\,b^{\frac{N}{sp}}$$
satisfies the above condition.
\end{remark}

\subsection{De Giorgi-type Lemma Involving the Initial Data}

\begin{lemma}\label{lemDGdata1}
Let $q>0$ and $p>1$, let $u$ be a locally bounded, local weak sub(super)-solution to \eqref{eq1.1}-\eqref{eq1.3} in $\Omega_T$. Fix $\xi \in (0, 1)$ and let $\rho\in (0, \frac{1}{2}R)$.  There exist numbers $C>1$, $\nu_0 >0$  depending only on the data  such that if
\begin{equation}\label{eqDGdt1}
\pm \mu^{\pm}\leqslant 8\,\xi\,\omega,
\end{equation}
and
\begin{equation}\label{eqDGdt2}
\pm u(x, t_0)\leqslant -\xi\,\omega,\quad x\in B_\rho(x_0),
\end{equation}
then either
\begin{equation}\label{eqDGdt3}
C\,\operatorname{Tail}(u_{\pm}, \mathcal{Q})\geqslant \,\xi\,\omega,
\end{equation}
or
\begin{equation}\label{eqDGdt4}
\pm u \leqslant -\frac{1}{4}\,\xi\,\omega,\quad \text{in}\quad B_{\frac{\rho}{2}}(x_0)\times (t_0, t_0+ \nu_0\,\theta),\quad \theta:=(\xi \omega)^{q-p+1}\,\rho^{sp},
\end{equation}
provided that $B_{4\rho}(x_0)\times(t_0, t_0+\nu_0\,\theta) \subset \mathcal{Q}.$
\end{lemma}
\begin{proof}
It suffices to consider the case of  sub-solution. Let $$k_\sigma(t)=\frac{1}{2}\xi \omega+\frac{1}{2}\sigma \xi \omega- \tilde{C}^q \mathcal{K}(t),$$  
where $\mathcal{K}(t)$ is defined as in the previous lemma.  We retain the notation \(r_\sigma\), \(\bar r_\sigma\), \(B_\sigma\), and \(\bar B_\sigma\) introduced in the proof of Lemma~\ref{lemDG}, and let \(\zeta_1(x)\) be the corresponding spatial cutoff function. We apply \eqref{eqenergy} to the function \(u^+_{-k_\sigma(t)}\) in
$ B_\sigma\times(t_0,t_0+\nu_0\theta).$  Since \(k_\sigma(t_0)\leqslant\xi\omega\), assumption \eqref{eqDGdt2} implies
$$u(x,t_0)\leqslant-\xi\omega\leqslant-k_\sigma(t_0),$$
and hence \(u^+_{-k_\sigma(t_0)}(x,t_0)=0\). Thus, the contribution at the initial time level vanishes. Moreover, since the cutoff function is independent of time, the term involving \(\zeta_t\) vanishes as well. Arguing as in the derivation of \eqref{eqDG8}, we obtain
\begin{multline}\label{eqDGdt5}
(\xi \omega)^{q-1}\,\sup\limits_{t_0\leqslant \tau \leqslant t_0+\nu_0\theta}\int\limits_{\bar{B}_\sigma\times\{\tau\}}\big[u^+_{-k_\sigma(\tau)}\big]^2\,\zeta^p_1(x)\,dx\\+
\int\limits^{t_0+\nu_0\theta}_{t_0}\int\limits_{\bar{B}_\sigma}\int\limits_{\bar{B}_\sigma}
 \frac{|u^+_{-k_\sigma(\tau)}(x, \tau) -u^+_{-k_\sigma(\tau)}(y, \tau)|^p}{|x-y|^{N+sp}}\min[\zeta_1(x), \zeta_1(y)]^p\,dx\,dy\,d\tau
 \\\leqslant \frac{\gamma (\xi \omega)^p}{\sigma^\gamma \rho^{sp}}
\big|B_\sigma\times(t_0, t_0+\nu_0\theta)\cap \big\{u\geqslant -k_\sigma(\cdot)\big\}\big|. 
\end{multline}
From this, by the Sobolev embedding theorem, proceeding as in the proof of the previous lemma and denoting by $\mathbf{Y}(\sigma):=\frac{\big|B_{\sigma}\times(t_0, t_0+\nu_0\theta)\cap \big\{u\geqslant -k_{\sigma}(\cdot)\big\}\big|}{|B_{\sigma}|\,\nu_0\theta}$, we obtain
\begin{equation*}
\mathbf{Y}(\sigma/2)\leqslant \frac{\gamma}{\sigma^\gamma}
\nu_0^{\frac{sp}{N}}
\big[\mathbf{Y}(\sigma)\big]^{1+\frac{sp}{N}},
\end{equation*}
which yields $\lim\limits_{\sigma \rightarrow 0}\mathbf{Y}(\sigma)=0$, provided that 
$$\mathbf{Y}(1)\leqslant \frac{1}{\gamma \nu_0}.$$
 Choosing $\nu_0=\frac{1}{\gamma}$ and recalling the above choice $C=4^{\frac{1}{q}}\tilde{C}$, we complete the proof of the lemma.
\end{proof}

\subsection{De Giorgi-type Lemma Under an Initial Measure Condition}

The following lemma incorporates the proofs of both, a  De Giorgi lemma and its version involving the initial data.

\begin{lemma}\label{lemDGmeasuredata}
Let $q>0$ and $p>1$, let $u$ be a locally bounded, local weak sub (super)-solution to \eqref{eq1.1}-\eqref{eq1.3} in $\Omega_T$. Fix $\xi \in (0, 1)$ and let $\rho\in (0, \frac{1}{2}R)$.  There exist numbers $C>1$, $\delta_1$, $\nu_1 \in (0, 1)$  depending only on the data  such that if
\begin{equation}\label{eqDGmdt1}
\pm \mu^{\pm}\leqslant 8\,\xi\,\omega,
\end{equation}
and
\begin{equation}\label{eqDGmdt2}
\big|B_\rho(x_0)\cap\big\{\pm u(\cdot, t_0)\geqslant -\xi \omega\big\}\big|
\leqslant \nu_1|B_\rho(x_0)|,
\end{equation}
then either
\begin{equation}\label{eqDGmdt3}
C\,\operatorname{Tail}(u_{\pm}, \mathcal{Q})\geqslant \,\xi\,\omega,
\end{equation}
or
\begin{equation}\label{eqDGmdt4}
\pm u \leqslant -\frac{1}{4}\,\xi\,\omega,\quad \text{in}\quad B_{\frac{\rho}{2}}(x_0)\times (t_0+\frac{1}{2}\delta_1\theta, t_0+ \delta_1\,\theta),\quad \theta:=(\xi \omega)^{q-p+1}\,\rho^{sp},
\end{equation}
provided that $B_{4\rho}(x_0)\times(t_0, t_0+\delta_1\,\theta) \subset \mathcal{Q}.$
\end{lemma}
\begin{proof}
It suffices to consider the case of  sub-solution. Set $k_\sigma(t)=\frac{1}{2}\xi \omega+\frac{1}{2}\sigma \xi \omega- \tilde{C}^q \mathcal{K}(t)$,  where $\mathcal{K}(t)$ is  as in Lemma \ref{lemDG},  and let $\zeta_1(x)$ be the cutoff function from that lemma. We use inequality \eqref{eqenergy} for the function $u^+_{k(t)}$,  the term involving $\zeta_t$ vanishes due to the fact that $\zeta$ is independent of $t$. Thus, similarly to \eqref{eqDG8}, using \eqref{eqDGmdt2} we obtain
\begin{multline*}
(\xi \omega)^{q-1}\,\sup\limits_{t_0+\delta_1\theta-\bar{\eta}_\sigma \leqslant \tau \leqslant t_0+\delta_1\theta}\int\limits_{\bar{B}_\sigma\times\{\tau\}}\big[u^+_{-k_\sigma(\tau)}\big]^2\,\zeta^p_1(x)\,dx+\\+
\int\limits^{t_0+\delta_1\theta}_{t_0+\delta_1-\bar{\eta}_\sigma }\int\limits_{\bar{B}_\sigma}\int\limits_{\bar{B}_\sigma}
 \frac{|u^+_{-k_\sigma(\tau)}(x, \tau) -u^+_{-k_\sigma(\tau)}(y, \tau)|^p}{|x-y|^{N+sp}}\min[\zeta_1(x), \zeta_1(y)]^p\,dx\,dy\,d\tau
 \leqslant\\\leqslant \frac{\gamma (\xi \omega)^p}{\sigma^\gamma \rho^{sp}}
\big|Q_\sigma\cap \big\{u\geqslant -k_\sigma(\cdot)\big\}\big|+\gamma \,\nu_1 (\xi \omega)^{q+1}\,|B_\sigma|\leqslant
 \frac{\gamma (\xi \omega)^p}{\sigma^\gamma \rho^{sp}}\,\bigg[\big|Q_\sigma\cap \big\{u\geqslant -k_\sigma(\cdot)\big\}\big|+\frac{\nu_1}{\delta_1}|Q_\sigma|\bigg], 
\end{multline*}
with $B_\sigma$, $Q_\sigma$, $\bar{\eta}_\sigma$ as in Lemma \ref{lemDG}.
Now, assume first that with some $0< \sigma_0 <1$ there holds
$$\big|Q_{\sigma_0}\cap \big\{u\geqslant -k_{\sigma_0}(\cdot)\big\}\big|\leqslant \frac{\nu_1}{\delta_1}|Q_{\sigma_0}|,$$
choose $\nu_1$ from the condition $\nu_1\leqslant \delta_1\,\nu$,
where $\nu \in (0, 1)$ is the number defined in Lemma \ref{lemDG}. By 
this lemma we arrive at the required \eqref{eqDGmdt4}. Assume now that for any $\sigma \in (0, 1)$ there holds
$$\big|Q_{\sigma}\cap \big\{u\geqslant -k_{\sigma}(\cdot)\big\}\big|\geqslant \frac{\nu_1}{\delta_1}|Q_\sigma|,$$
which yields
\begin{multline*}
(\xi \omega)^{q-1}\,\sup\limits_{t_0+\delta_1\theta-\bar{\eta}_\sigma \leqslant \tau \leqslant t_0+\delta_1\theta}\int\limits_{\bar{B}_\sigma\times\{\tau\}}\big[u^+_{-k_\sigma(\tau)}\big]^2\,\zeta^p_1(x)\,dx+\\+
\int\limits^{t_0+\delta_1\theta}_{t_0+\delta_1-\bar{\eta}_\sigma }\int\limits_{\bar{B}_\sigma}\int\limits_{\bar{B}_\sigma}
 \frac{|u^+_{-k_\sigma(\tau)}(x, \tau) -u^+_{-k_\sigma(\tau)}(y, \tau)|^p}{|x-y|^{N+sp}}\min[\zeta_1(x), \zeta_1(y)]^p\,dx\,dy\,d\tau
 \leqslant\\\leqslant 
 \frac{\gamma (\xi \omega)^p}{\sigma^\gamma \rho^{sp}}\,\big|Q_\sigma\cap \big\{u\geqslant -k_\sigma(\cdot)\big\}\big|. 
\end{multline*}
By the Sobolev embedding theorem, similarly to Lemma \ref{lemDG}, we obtain
\begin{equation*}
\mathbf{Y}(\sigma/2):=\frac{\big|Q_{\sigma/2}\cap \big\{u\geqslant -k_{\sigma/2}(\cdot)\big\}\big|}{|Q_{\sigma/2}|}\leqslant \frac{\gamma}{\sigma^\gamma}
\delta_1^{\frac{sp}{N}}
\big[\mathbf{Y}(\sigma)\big]^{1+\frac{sp}{N}},
\end{equation*}
which yields $\lim\limits_{\sigma \rightarrow 0}\mathbf{Y}(\sigma)=0$, provided that 
$$\mathbf{Y}(1)\leqslant \frac{1}{\gamma \delta_1}.$$
Choosing $\delta_1$ sufficiently small so that $\delta_1=\frac{1}{\gamma}$ we complete the proof of the lemma.
\end{proof}

\subsection{De Giorgi-type Lemma for the Parabolic $p$ Laplacian}

The following lemma is the De Giorgi-type lemma as for the nonlocal parabolic $p$-Laplacian. 
\begin{lemma}\label{lemDGp}
Let $q>0$ and $p>1$, let $u$ be a locally bounded, local weak sub (super)-solution to \eqref{eq1.1}-\eqref{eq1.3} in $\Omega_T$, let with some $0<\lambda <\Lambda$ there holds
\begin{equation}\label{eqDGp1}
\lambda \omega \leqslant \pm \mu^{\pm}\leqslant \Lambda \omega.
\end{equation}
Fix $b\in (0, 1]$, $\xi\in (0, \frac{1}{2}\lambda]$, $\rho\in (0, \frac{1}{2}R]$ and construct the cylinder $Q_{\rho, b\xi^{2-p}\omega^{q-p+1}\rho^{sp}}(x_0, t_0)\subset \mathcal{Q}$. There exist numbers $C>1$, $\nu\in (0, 1)$ depending only on the data and $\lambda$, $\Lambda$ such that if
\begin{equation}\label{eqDGp2}
\big|Q_{\rho, b\xi^{2-p}\omega^{q-p+1} \rho^{sp}}(x_0, t_0)\cap \big\{\pm(\mu^{\pm}-u)\leqslant \xi\omega\big\}\big|\leqslant \nu |Q_{\rho, b\,\xi\omega^{2-p}\omega^{q-p+1} \rho^{sp}}(x_0, t_0)|,
\end{equation}
then either
\begin{equation}\label{eqDGp3}
C\,\operatorname{Tail}((u-\mu^{\pm})_{\pm}, \mathcal{Q})> \,\xi\,\omega,
\end{equation}
or
\begin{equation}\label{eqDGp4}
\pm(\mu^{\pm}-u)\geqslant \frac{1}{4}\xi\,\omega,\quad \text{in}\quad Q_{\frac{1}{2}\rho, \frac{1}{2} b\xi^{2-p}\omega^{q-p+1}\rho^{sp}}(x_0, t_0).
\end{equation}
\end{lemma}

\begin{proof}
Without loss, consider only the case of sub-solution, the proof of the lemma is similar to that of Lemma \ref{lemDG} and uses  energy estimates \eqref{eqenergy} and the Sobolev embedding theorem, we give a short sketch here.  For any $\sigma \in (0, 1)$
define $k_\sigma(t):=\mu^+-\frac{1}{2}\xi\omega-\frac{1}{2}\sigma\xi\omega+\frac{1}{4}C^q\mathcal{K}(t)$, with
$$\mathcal{K}(t)=\omega^{1-q}\int\limits_{t_1}^{t_2}\int\limits_{\mathbb{R}^N\setminus B_R(x_0)}\frac{[(u-\mu^+)_+]^{p-1}}{|x-x_0|^{N+sp}}dx dt$$
and let $r_\sigma$, $\bar{r_\sigma}$, $\eta_\sigma$, $\bar{\eta}_\sigma$, $B_\sigma$, $\bar{B}_\sigma$, $Q_\sigma$, $\bar{Q}_\sigma$ and the cutoff functions $\zeta_1(x)$, $\zeta_2(t)$ be the same as in the previous lemma. Observe that on the set $Q_\sigma \cap\{u\geqslant k_\sigma(\cdot)\}$ there holds
$$\frac{1}{2}\lambda\omega\leqslant k_\sigma(\cdot) \leqslant u\leqslant \mu^+\leqslant \Lambda\, \omega,$$
provided that \eqref{eqDGp3} is violated. Thus
$$\gamma(\lambda)\,\omega\leqslant u+\frac{1}{2}(u+k_\sigma(\cdot))\leqslant \gamma(\Lambda)\,\omega,\quad\text{if}\quad u\geqslant k_\sigma(\cdot),$$
and by the algebraic Lemma \ref{lemAlg}
\begin{equation*}
\int\limits^u_{k_\sigma(\cdot)}z^{q-1}\,dz\geqslant \int\limits^u_{\frac{1}{2}(u+k_\sigma(\cdot))}z^{q-1}\,dz\geqslant \gamma (u-k_\sigma(\cdot))_+
\Big[u+\frac{1}{2}(u+k_\sigma(\cdot))\Big]^{q-1}\geqslant \gamma(\lambda, \Lambda)\omega^{q-1}u^+_{k_\sigma(\cdot)},
\end{equation*}
\begin{equation*}
\gamma(\lambda, \Lambda)\omega^{q-1}\big[u^+_{k_\sigma(\cdot)}\big]^2\leqslant \int\limits^u_{k_\sigma(\cdot)}z^{q-1}(z-k_\sigma(\cdot))\,dz
\leqslant \gamma(\lambda, \Lambda)\omega^{q-1}(\xi\,\omega)^2,\quad \text{if}\quad u\geqslant k_\sigma(\cdot).
\end{equation*}
Hence, the energy estimate \eqref{eqenergy} for the function $u^+_{k_\sigma(\cdot)}$,  similarly to \eqref{eqDG8} can be written as (for the details we refer the reader to \cite[Lemma 3.1]{Lia2024a})
\begin{multline*}
\gamma(\lambda, \Lambda)\,\omega^{q-1}\,\sup\limits_{t_0-\bar{\eta}_{\sigma}\leqslant \tau \leqslant t_0}\int\limits_{\bar{B}_\sigma\times\{\tau\}}\big[u^+_{k_\sigma(\tau)}\big]^2\,\zeta^p\,dx+\\+
\int\limits^{t_0}_{t_0-\bar{\eta}_\sigma}\int\limits_{\bar{B}_\sigma}\int\limits_{\bar{B}_\sigma}
 \frac{|u^+_{k_\sigma(\tau)}(x, \tau) -u^+_{k_\sigma(\tau)}(y, \tau)|^p}{|x-y|^{N+sp}}\min[\zeta(x, \tau), \zeta(y, \tau)]^p\,dx\,dy\,d\tau
 \leqslant\\\leqslant \frac{\gamma(\lambda, \Lambda) (\xi \omega)^p}{\sigma^\gamma\,b\, \rho^{sp}}
\big|Q_\sigma\cap \big\{u\geqslant k_\sigma(\cdot)\big\}\big|,
\end{multline*}
provided that \eqref{eqDGp3} is violated. Set
$$\mathbf{Y}(\sigma):=\frac{\big|Q_{\sigma}\cap \big\{u\geqslant k_{\sigma/2}(\cdot)\big\}\big|}{|Q_{\sigma}|},$$
then by the Sobolev embedding we arrive at
\begin{equation*}
\mathbf{Y}(\sigma/2)\leqslant \frac{\gamma(\lambda, \Lambda)}{b\,\sigma^\gamma}
\big[\mathbf{Y}(\sigma)\big]^{1+\frac{sp}{N}}.
\end{equation*}
By interpolation this inequality yields $\lim\limits_{\sigma \rightarrow 0}\mathbf{Y}(\sigma)=0$, provided that
$$\mathbf{Y}(1)\leqslant \nu:=\frac{1}{\gamma(\lambda, \Lambda)}b^{\frac{N}{sp}},$$
which holds by \eqref{eqDGp2}.
This completes the proof of the lemma.
\end{proof}

The proofs of the next two lemmas are completely analogous to those of Lemmas \ref{lemDGdata1} and \ref{lemDGmeasuredata} (see \cite{Lia2026arxiv}). We omit the details and leave them to the reader.

\begin{lemma}\label{lemDGdata}
Let $q>0$ and $p>1$, let $u$ be a locally bounded, local weak sub (super)- solution to \eqref{eq1.1}-\eqref{eq1.3} in $\Omega_T$, let with some $0<\lambda <\Lambda$ there holds
\begin{equation}\label{eqDGdata1}
\lambda \omega \leqslant \pm \mu^{\pm}\leqslant \Lambda \omega.
\end{equation}
Fix  $\xi\in (0, \frac{1}{2}\lambda)$, $\rho\in (0, \frac{1}{2}R]$, there exist numbers $C>1$, $\nu_0 > 0$ depending only on the data and $\lambda$, $\Lambda$ such that if
\begin{equation}\label{eqDGdata2}
\pm (\mu^{\pm}- u(\cdot, t_0))\geqslant \xi\,\omega,\quad x\in B_\rho(x_0),
\end{equation}
then either
\begin{equation}\label{eqDGdata3}
C\,\operatorname{Tail}((u-\mu^{\pm})_{\pm}, \mathcal{Q})> \,\xi\,\omega,
\end{equation}
or
\begin{equation}\label{eqDGdata4}
\pm(\mu^{\pm}-u)\geqslant \frac{1}{2}\xi\,\omega,\quad \text{in}\quad B_{\frac{\rho}{2}}(x_0)\times(t_0, t_0+\nu_0 \xi^{2-p}\omega^{q-p+1}\rho^{sp}),
\end{equation}
provided that $B_{4\rho}(x_0)\times(t_0, t_0+\nu_0 \xi^{2-p}\omega^{q-p+1}\rho^{sp}) \subset \mathcal{Q}.$
\end{lemma}

\begin{lemma}\label{lemDGmeasuredt}
Let $q>0$ and $p>1$, let $u$ be a locally bounded, local weak sub (super)- solution to \eqref{eq1.1}-\eqref{eq1.3} in $\Omega_T$, let with some $0<\lambda <\Lambda$ there holds
\begin{equation}\label{eqDGmeasuredata1}
\lambda \omega \leqslant \pm \mu^{\pm}\leqslant \Lambda \omega.
\end{equation}
Fix  $\xi\in (0, \frac{1}{2}\lambda)$, $\rho\in (0, \frac{1}{2}R]$, there exist numbers $C>1$, $\delta_1$, $\nu_1 \in (0, 1)$ depending only on the data and $\lambda$, $\Lambda$ such that if
\begin{equation}\label{eqDGmeasureDGdata2}
\big|B_\rho(x_0)\cap\big\{\pm(\mu^{\pm}-u(\cdot, t_0))\leqslant \xi\,\omega\big\}\big|\leqslant \nu_1|B_\rho(x_0)|,
\end{equation}
then either
\begin{equation}\label{eqDGmeasuredata3}
C\,\operatorname{Tail}((u-\mu^{\pm})_{\pm}, \mathcal{Q})> \,\xi\,\omega,
\end{equation}
or
\begin{equation}\label{eqDGmeasuredata4}
\pm(\mu^{\pm}-u)\geqslant \frac{1}{2}\xi\,\omega,\quad \text{in}\quad B_{\frac{\rho}{2}}(x_0)\times(t_0, t_0+\delta_1 \xi^{2-p}\omega^{q-p+1}\rho^{sp}),
\end{equation}
provided that $B_{4\rho}(x_0)\times(t_0, t_0+\delta_1 \xi^{2-p}\omega^{q-p+1}\rho^{sp}) \subset \mathcal{Q}.$
\end{lemma}

\section{\bf Expansion of Positivity}\label{sec:ExpPos}

\subsection{Proof of Theorem~\ref{prExpDoblyNonl}: Case $q > p-1$}\label{sec:ExpPos_sing}

We prove Theorem~\ref{prExpDoblyNonl} in the case of sub-solution, while the case of super-solution can be treated completely similarly.

Inside the cylinder $Q_{r, b\omega^{q-p+1}r^{sp}}(x_0, t_0)$, we consider the cylinder of a smaller height $Q_{r, \eta}(x_0, \bar{t})$ with $\eta=b(\xi_*\xi\omega)^{q-p+1}r^{sp}$ and $\xi_*\in (0, \frac{1}{4}\,\xi)$ to be chosen, and arbitrary $\bar{t}\in (t_0-b\big(1-(\xi_*\xi)^{q-p+1}\big)\omega^{q-p+1} r^{sp}, t_0)$.
Choosing the cutoff function $\zeta(x)$ such that $\zeta(x)\in C^1_0(B_{\frac{7}{8}r}(x_0))$, $\zeta(x)=1$ in $B_{\frac{3}{4}r}(x_0)$, $0\leqslant \zeta(x)\leqslant 1$, and $|\nabla \zeta(x)|\leqslant \frac{8}{r}$, we apply energy estimate \eqref{eqenergy} to the function $(u+\xi_*\,\xi\,\omega)_+$, and obtain 
\begin{equation*}
\begin{aligned}
&\int\limits^{\bar{t}}_{\bar{t}-\eta}\int\limits_{B_{\frac{3}{4} r}(x_0)}(u(x, \tau)+\xi_*\xi\omega)_+\,\bigg(\int\limits_{B_{\frac{3}{4}r}(x_0)}\frac{\big[(u(y, \tau)+\xi_*\xi\omega)_-\big]^{p-1}}{|x-y|^{N+sp}}dy\bigg)\,dx\,d\tau
\\\leqslant &\gamma \int\limits_{B_{r}(x_0)\times\{\bar{t}-\eta\}}\int\limits^u_{-\xi_*\xi\omega}|z|^{q-1}(z+\xi_*\xi\omega) dz  dx
\\&+\gamma\int\limits^{\bar{t}}_{\bar{t}-\eta}\int\limits_{B_r(x_0)}\int\limits_{B_r(x_0)}\max[(u(x, t)+\xi_*\xi\omega)_+, (u(y, \tau)+\xi_*\xi\omega)_+]^p\frac{|\zeta(x)-\zeta(y)|^p}{|x-y|^{N+sp}}\,dxdyd\tau
\\&+\int\limits^{\bar{t}}_{\bar{t}-\eta}\int\limits_{B_{\frac{7}{8}r}(x_0)}(u(x, \tau)+\xi_*\xi\omega)_+\bigg(\sup\limits_{x\in B_{\frac{7}{8} r}(x_0)}\int\limits_{\mathbb{R}^N\setminus B_r(x_0)}\frac{\big[(u(y, \tau)+\xi_*\xi\omega)_+\big]^{p-1}}{|x-y|^{N+sp}} dy\bigg) dx d\tau.
\end{aligned}
\end{equation*}
The integrals on the right-hand side will be estimated as in Lemma \ref{lemDG}. Choosing $\epsilon_*=\xi_*\xi$ and using \eqref{eqE4},
we obtain the following estimate for the first integral
$$(u+\xi_*\xi\omega)_+\leqslant \mu^++\xi_*\omega\leqslant 2\,\xi_*\xi\omega,$$
and then
$$\int\limits^u_{-\xi_*\xi\omega}|z|^{q-1}(z+\xi_*\xi\omega)dz \leqslant \int\limits^{\xi_*\xi\omega}_{-\xi_*\xi\omega}|z|^{q-1}(z+\xi_*\xi\omega)dz\leqslant\gamma (\xi_*\xi\omega)^{q+1}.$$
The third integral is estimated as follows:
\begin{equation*}
\begin{aligned}
&\int\limits^{\bar{t}}_{\bar{t}-\eta}\int\limits_{B_{\frac{7}{8}r}(x_0)}(u(x, \tau)+\xi_*\xi\omega)_+\bigg(\sup\limits_{x\in B_{\frac{7}{8} r}(x_0)}\int\limits_{\mathbb{R}^N\setminus B_r(x_0)}\frac{\big[(u(y, \tau)+\xi_*\omega)_+\big]^{p-1}}{|x-y|^{N+sp}} dy\bigg) dx d\tau
\\\leqslant &\gamma\int\limits^{\bar{t}}_{\bar{t}-\eta}\int\limits_{B_{\frac{7}{8}r}(x_0)}(u(x, \tau)+\xi_*\xi\omega)_+\bigg(\int\limits_{B_R(x_0)\setminus B_r(x_0)}\frac{\big[(u(y, \tau)+\xi_*\xi\omega)_+\big]^{p-1}}{|y-x_0|^{N+sp}} dy\bigg) dx d\tau
\\&+\gamma\int\limits^{\bar{t}}_{\bar{t}-\eta}\int\limits_{B_{\frac{7}{8}r}(x_0)}(u(x, \tau)+\xi_*\xi\omega)_+\bigg(\int\limits_{\mathbb{R}^N\setminus B_R(x_0)}\frac{\big[(u(y, \tau)+\xi_*\xi\omega)_+\big]^{p-1}}{|x-y|^{N+sp}} dy\bigg) dx d\tau
\\\leqslant&\frac{\gamma}{r^{sp}}(\xi_*\xi\omega)^p|Q_{r,\eta}(x_0, \bar{t})|+\gamma \xi_*\xi\omega \big[\operatorname{Tail} (u_+, \mathcal{Q})\big]^q|B_r(x_0)|
\\\leqslant&\frac{\gamma}{b r^{sp}}\Big[(\xi_*\xi\omega)^p+\gamma (\xi_*\xi\omega)^{p-q} \big[\operatorname{Tail} (u_+, \mathcal{Q})\big]^q\Big]|Q_{r,\eta}(x_0, \bar{t})|.
\end{aligned}
\end{equation*}
Assuming that inequality \eqref{eqE2} is violated, we obtain
$$\int\limits^{\bar{t}}_{\bar{t}-\eta}\int\limits_{B_{\frac{3}{4} r}(x_0)}(u(x, \tau)+\xi_*\xi\omega)_+\,\bigg(\int\limits_{B_{\frac{3}{4}r}(x_0)}\frac{\big[(u(y, \tau)+\xi_*\xi\omega)_-\big]^{p-1}}{|x-y|^{N+sp}}dy\bigg)\,dx\,d\tau\leqslant\frac{\gamma}{b r^{sp}}(\xi_*\xi\omega)^p|Q_{r,\eta}(x_0, \bar{t})|.$$
By \eqref{eqE1}, choosing $\xi_*\leqslant \frac{1}{4}$, we get
\begin{equation*}
\begin{aligned}
&\int\limits_{B_{\frac{3}{4}r}(x_0)}\frac{\big[(u(y, \tau)+\xi_*\xi\omega)_-\big]^{p-1}}{|x-y|^{N+sp}}dy\geqslant 
\frac{\gamma}{r^{N+sp}}\int\limits_{B_{\frac{3}{4}r}(x_0)}\big[(u(y, \tau)+\xi_*\xi\omega)_-\big]^{p-1}dy
\\\geqslant&
\frac{\gamma \alpha}{r^{sp}}\big((\xi-\mu^+-\xi^*\xi)\omega\big)^{p-1}\geqslant \frac{\gamma \alpha}{r^{sp}}\big(\xi(1-\xi_*)\omega\big)^{p-1}\geqslant\frac{\gamma \alpha (\xi\omega)^{p-1}}{r^{sp}},
\end{aligned}
\end{equation*}
for all $\tau\in (\bar{t}-\eta, \bar{t})$. Hence 
\begin{equation*}
\big|Q_{\frac{3}{4}r, \eta}(x_0, \bar{t})\cap\big\{u\geqslant -\frac{1}{2}\xi_*\xi\omega\big\}\big|\leqslant \frac{\gamma }{\alpha\,b}\,(\xi_*\xi)^{p-1}|Q_{\frac{3}{4}r, \eta}(x_0, \bar{t})|.
\end{equation*}
Using De Giorgi type Lemma \ref{lemDG} and choosing $\xi_*$ such that $\frac{\gamma }{\alpha\,b}\xi_*^{p-1}=\nu(b)$, we conclude that
$$u\leqslant -\frac{1}{4}\xi_*\xi\omega, \quad \text{in}\quad B_{\frac{1}{2}r}(x_0)\times (\bar{t}-\frac{1}{2}\eta, \bar{t}).$$
Since $\bar{t}$ is arbitrary in the interval $(t_0-b\omega^{q-p+1} r^{sp}+ b(\xi_*\xi\omega)^{q-p+1} r^{sp}, t_0)$, this completes the proof of the proposition. \qed
%\end{proof} 

\subsection{Proof of Theorem~\ref{prExpDoblyDeg}: Case $q < p-1$}\label{sec:ExpPos_deg}

In order to prove Theorem~\ref{th1.1}, we consider the case of sub-solution, while the case of super-solution can be treated completely similarly.

Applying energy estimate \eqref{eqenergy} to the function $(u+\xi_*\,\xi\,\omega)_+$ in the cylinder $Q^+_{r, \eta}$ with the cutoff function $\zeta(x)$ introduced in the previous section~\ref{sec:ExpPos_sing}, we obtain 

\begin{equation*}
\begin{aligned}
&\int\limits^{t_0+\eta}_{t_0}\int\limits_{B_{\frac{3}{4} r}(x_0)}(u(x, \tau)+\xi_*\xi\omega)_+\,\bigg(\int\limits_{B_{\frac{3}{4}r}(x_0)}\frac{\big[(u(y, \tau)+\xi_*\xi\omega)_-\big]^{p-1}}{|x-y|^{N+sp}}dy\bigg)\,dx\,d\tau
\\\leqslant& \gamma \int\limits_{B_{r}(x_0)\times\{t_0\}}\int\limits^u_{-\xi_*\xi\omega}|z|^{q-1}(z+\xi_*\xi\omega) dz  dx
\\&+\gamma\int\limits^{t_0+\eta}_{t_0}\int\limits_{B_r(x_0)}\int\limits_{B_r(x_0)}\max[(u(x, t)+\xi_*\xi\omega)_+, (u(y, \tau)+\xi_*\xi\omega)_+]^p\frac{|\zeta(x)-\zeta(y)|^p}{|x-y|^{N+sp}}\,dxdyd\tau
\\&+\int\limits^{t_0+\eta}_{t_0}\int\limits_{B_{\frac{7}{8}r}(x_0)}(u(x, \tau)+\xi_*\xi\omega)_+\bigg(\sup\limits_{x\in B_{\frac{7}{8} r}(x_0)}\int\limits_{\mathbb{R}^N\setminus B_r(x_0)}\frac{\big[(u(y, \tau)+\xi_*\xi\omega)_+\big]^{p-1}}{|x-y|^{N+sp}} dy\bigg) dx d\tau.
\end{aligned}
\end{equation*}
The integrals on the right-hand side are estimated in the same way as in the previous section~\ref{sec:ExpPos_sing}. Choosing $\epsilon_*=\xi_*\xi$ and using \eqref{eqExpDeg2}, we obtain that
$$(u+\xi_*\xi\omega)_+\leqslant \mu^++\xi_*\omega\leqslant 2\xi_*\xi\omega$$
and then
$$\int\limits^u_{-\xi_*\xi\omega}|z|^{q-1}(z+\xi_*\xi\omega)dz \leqslant \int\limits^{\xi_*\xi\omega}_{-\xi_*\xi\omega}|z|^{q-1}(z+\xi_*\xi\omega)dz\leqslant\gamma (\xi_*\xi\omega)^{q+1}.$$
Moreover,
\begin{equation*}
\begin{aligned}
&\int\limits^{\bar{t}}_{\bar{t}-\eta}\int\limits_{B_{\frac{7}{8}r}(x_0)}(u(x, \tau)+\xi_*\xi\omega)_+\bigg(\sup\limits_{x\in B_{\frac{7}{8} r}(x_0)}\int\limits_{\mathbb{R}^N\setminus B_r(x_0)}\frac{\big[(u(y, \tau)+\xi_*\omega)_+\big]^{p-1}}{|x-y|^{N+sp}} dy\bigg) dx d\tau
\\\leqslant& \frac{\gamma}{r^{sp}}(\xi_*\xi\omega)^p|B_r(x_0)|\eta+\gamma \xi_*\xi\omega \big[\operatorname{Tail} (u_+, \mathcal{Q})\big]^q|B_r(x_0)|\leqslant
 \gamma (\xi_* \xi \omega)^{q+1}|B_r(x_0)|.
\end{aligned}
\end{equation*}
Thus, we obtain
$$\int\limits^{t_0+\eta}_{t_0}\int\limits_{B_{\frac{3}{4} r}(x_0)}(u(x, \tau)+\xi_*\xi\omega)_+\,\bigg(\int\limits_{B_{\frac{3}{4}r}(x_0)}\frac{\big[(u(y, \tau)+\xi_*\xi\omega)_-\big]^{p-1}}{|x-y|^{N+sp}}dy\bigg)\,dx\,d\tau\leqslant\gamma (\xi_* \xi \omega)^{q+1}|B_r(x_0)|.$$
By \eqref{eqExpDeg1}, choosing $\xi_*\leqslant \frac{1}{4}$, we get
\begin{equation*}
\begin{aligned}
&\int\limits^{t_0+\eta}_{t_0}\int\limits_{B_{\frac{3}{4}r}(x_0)}\frac{\big[(u(y, \tau)+\xi_*\xi\omega)_-\big]^{p-1}}{|x-y|^{N+sp}}dy d\tau\geqslant 
\frac{\gamma}{r^{N+sp}}\int\limits^{t_0+\eta}_{t_0}\int\limits_{B_{\frac{3}{4}r}(x_0)}\big[(u(y, \tau)+\xi_*\xi\omega)_-\big]^{p-1}dy d\tau
\\\geqslant& \frac{\gamma \alpha}{r^{sp}}\big((\xi-\mu^+-\xi^*\xi)\omega\big)^{p-1}\geqslant \gamma \alpha \delta\big(\xi(1-\xi_*)\omega\big)^{p-1}\geqslant \gamma \alpha \delta (\xi\omega)^{q}.
\end{aligned}
\end{equation*}
Hence, 
\begin{equation*}
\inf\limits_{t_0\leqslant \tau\leqslant t_0+\eta}\big|B_{\frac{3}{4}r}(x_0)\cap\big\{u(\cdot, \tau)\geqslant -\frac{1}{2}\xi_*\xi\omega\big\}\big|\leqslant \frac{\gamma }{\alpha\,\delta}\,\xi_*^{q}|B_{\frac{3}{4}r}(x_0)|,
\end{equation*}
which ensures the existence of a time level $t_*\in (t_0, t_0+\eta)$ such that
\begin{equation*}
\big|B_{\frac{3}{4}r}(x_0)\cap\big\{u(\cdot, t_*)\geqslant -\frac{1}{2}\xi_*\xi\omega\big\}\big|\leqslant \frac{\gamma }{\alpha\,\delta}\,\xi_*^{q}|B_{\frac{3}{4}r}(x_0)|.
\end{equation*}
Use De Giorgi-type lemma under an initial measure condition, Lemma \ref{lemDGmeasuredata} and choose $\xi_*$ from the condition
$$\frac{\gamma}{\alpha \delta}\xi_*^q\leqslant \nu_1,\quad \text{i. e.}\quad \xi^q_*\leqslant \frac{\alpha\delta}{\gamma}\,\nu_1,$$
which guarantees the existence of $\delta_1\in (0, 1)$ depending only on the data and $\nu_1\in (0, 1)$ depending additionally on $\delta$, such that
\begin{equation}\label{eqExpDeg4}
u\leqslant -\frac{1}{4}\xi_*\xi \omega,\quad \text{in}\quad B_{\frac{1}{2}r}(x_0)\times(t_*+\frac{1}{2}\delta_1(\xi_*\xi \omega)^{q-p+1}r^{sp}, t_*+\delta_1 (\xi_*\xi \omega)^{q-p+1}r^{sp}).
\end{equation}
Our choice of $t_*$ implies that
\begin{multline*}(t_*+\frac{1}{2}\delta_1(\xi_*\xi \omega)^{q-p+1}r^{sp}, t_*+\delta_1 (\xi_*\xi \omega)^{q-p+1}r^{sp})\supset (t_0+\eta +\frac{1}{2}\delta_1(\xi_*\xi \omega)^{q-p+1}r^{sp}, t_0+\delta_1(\xi_*\xi \omega)^{q-p+1} r^{sp})\\\supset(t_0+\frac{3}{4}\delta_1(\xi_*\xi \omega)^{q-p+1} r^{sp}, t_0 +\delta_1 (\xi_*\xi \omega)^{q-p+1} r^{sp}),
\end{multline*}
provided that 
$$\xi_*\leqslant \Big(\frac{\delta_1}{4 \delta}\Big)^{\frac{1}{p-1-q}}.$$
Finally, choosing $\xi_*$ such that
$$\xi_*:=\min\big(\Big(\frac{\alpha\delta}{\gamma}\,\nu_1\Big)^{\frac{1}{q}}, \Big(\frac{\delta_1}{4 \delta}\Big)^{\frac{1}{p-1-q}}\big),$$
and using  \eqref{eqExpDeg4} we  complete the proof of the proposition. \qed
%\end{proof}

\subsection{Expansion of Positivity for the Parabolic $p$-Laplacian}

\subsubsection{\textbf{Propagation of Positivity in Measure}}

The following lemma propagates measure theoretical information forward in time.

\begin{lemma}\label{lemPropagation}
Let $u$ be a locally bounded, local, weak sub(super)-solution to \eqref{eq1.1}- \eqref{eq1.3} in $\Omega_T$, $q>0$, $p>1$. 
Suppose also  that
\begin{equation}\label{eqProp1}
\lambda\,\omega \leqslant \pm \mu^{\pm}\leqslant \Lambda\,\omega,
\end{equation}
with some $0<\lambda <\Lambda$ and let  there holds
\begin{equation}\label{eqProp2}
\big|B_r(x_0)\cap\big\{\pm(\mu^{\pm}-u(\cdot, t_0))\geqslant \xi\,\omega\big\}\big|\geqslant \alpha |B_r(x_0)|,
\end{equation}
with some $0<\xi\leqslant \frac{1}{2}\,\lambda$ and some $\alpha \in (0, 1)$. Then there exist constants $\tilde{\epsilon}$, $\tilde{\delta} \in (0, 1)$ depending
only on the data,  $\alpha$,  $\lambda$, $\Lambda$ such that
either
\begin{equation}\label{eqProp3}
\,\operatorname{Tail}((u-\mu^{\pm})_{\pm}, \mathcal{Q}) > (\tilde{\delta} \,\xi)^{\frac{1}{q}}\,\omega,
\end{equation}
or
\begin{equation}\label{eqProp4}
\big|B_r(x_0)\cap\big\{\pm(\mu^{\pm}-u(\cdot, t_0))\geqslant \tilde{\epsilon}\,\xi\,\omega\big\}\big|\geqslant \frac{1}{4}\alpha |B_r(x_0)|,
\quad\text{for all}\quad  t\in(t_0, t_0+ \tilde{\delta}\xi^{2-p}\,\omega^{q-p+1}\,r^{sp}), 
\end{equation}
provided that  $B_{4r}(x_0)\times (t_0, t_0+ \xi^{2-p}\omega^{q-p+1}\,r^{sp})\subset \mathcal{Q}$.

\end{lemma}

\begin{proof}
We only show the case of sub-solutions. 
Use the energy estimate \eqref{eqenergy} for the function $u^+_k$  in the cylinder $B_{r}(x_0)\times I$, $I:= (t_0, t_0+ \tilde{\delta}\xi^{2-p}\omega^{q-p+1}\,r^{sp})$, with
$k=\mu^+ -\,\xi\omega$  and the cutoff function $\zeta(x)\in C^1_0(B_{r(1-\sigma/2)}(x_0)$ that equals to one on $B_{r(1-\sigma)}(x_0)$, satisfying $|\nabla \zeta|\leqslant \frac{2}{\sigma r}$. Estimating the diffusion term in the standard way,  we obtain
\begin{multline*}
\sup\limits_{t\in I}\int\limits_{B_{r(1-\sigma)}(x_0)\times\{t\}}\int\limits^u_{k}z^{q-1}(z-k)\,dz\,dx\leqslant 
\int\limits_{B_{r}(x_0)\times\{t_0\}}\int\limits^u_{k}z^{q-1}(z-k)\,dz\,dx +\frac{\gamma\,\tilde{\delta}}{\sigma^p}\xi^2\omega^{q+1} |B_r(x_0)|+
\\+\gamma \int\limits_I\int\limits_{B_{r(1-\sigma/2)}(x_0)}(u(x,t)-k)_+\bigg(\sup\limits_{x\in B_{r(1-\sigma/2)}(x_0)}\int\limits_{\mathbb{R}^N\setminus B_r(x_0)}\frac{\big[(u(y, t)-k)_+\big]^{p-1}}{|x-y|^{N+sp}} dy\bigg) dx dt.
\end{multline*}
Assuming that \eqref{eqProp3} is violated, we estimate the last term as follows
\begin{multline*}
\int\limits_I\int\limits_{B_{r(1-\sigma/2)}(x_0)}(u(x,t)-k)_+\bigg(\sup\limits_{x\in B_{r(1-\sigma/2)}(x_0)}\int\limits_{\mathbb{R}^N\setminus B_r(x_0)}\frac{\big[(u(y, t)-k)_+\big]^{p-1}}{|x-y|^{N+sp}} dy\bigg) dx dt
\leqslant\\\leqslant \frac{\gamma}{\sigma^{N+sp}}\int\limits_I\int\limits_{B_{r}(x_0)}(u(x,t)-k)_+\bigg(\int\limits_{B_R(x_0)\setminus B_r(x_0)}\frac{\big[(u(y, t)-k)_+\big]^{p-1}}{|y-x_0|^{N+sp}} dy\bigg) dx dt+\\+
\gamma\int\limits_I\int\limits_{B_{r}(x_0)}(u(x,t)-k)_+\bigg(\int\limits_{\mathbb{R}^N\setminus B_R(x_0)}\frac{\big[(u(y, t)-k)_+\big]^{p-1}}{|y-x_0|^{N+sp}} dy\bigg) dx dt
\leqslant\\\leqslant \frac{\gamma\,\tilde{\delta}}{\sigma^{N+sp}}\xi^2\omega^{q+1} |B_r(x_0)|+\gamma \xi\omega \big[\operatorname{Tail} (u_+, \mathcal{Q})\big]^q|B_r(x_0)|\leqslant\frac{\gamma\,\tilde{\delta}}{\sigma^{N+sp}}\xi^2\omega^{q+1} |B_r(x_0)|.
\end{multline*}
So, assuming that inequality \eqref{eqProp3} is violated, we obtain
\begin{equation}\label{eqProp5}
\sup\limits_{t\in I}\int\limits_{B_{r(1-\sigma)}(x_0)\times\{t\}}\int\limits^u_{k}z^{q-1}(z-k)\,dz\,dx\leqslant 
\int\limits_{B_{r}(x_0)\times\{t_0\}}\int\limits^u_{k}z^{q-1}(z-k)\,dz\,dx +\frac{\gamma\,\tilde{\delta}}{\sigma^{N+p}}\xi^2\omega^{q+1} |B_r(x_0)|.
\end{equation}
To complete the proof of the lemma we need to estimate the integrals on the left and right-hand side of \eqref{eqProp5}. 
Set $k_\epsilon:=\mu^+-\epsilon\,\xi\,\omega$, by \eqref{eqProp1}
$$\int\limits^u_{k}z^{q-1}(z-k)\,dz\geqslant \int\limits^{k_\epsilon}_{k}z^{q-1}(z-k)\,dz\geqslant \gamma(\lambda, \Lambda)\omega^{q-1}
\int\limits^{k_\epsilon}_k (z-k)^2\,dz=\gamma(\lambda, \Lambda)(1-\epsilon)^2\xi^2\omega^{q+1},$$
and
\begin{multline*}
\int\limits^u_{k}z^{q-1}(z-k)\,dz\leqslant \int\limits^{\mu^+}_{k}z^{q-1}(z-k)\,dz=\int\limits^{k_\epsilon}_{k}z^{q-1}(z-k)\,dz+
\int\limits^{\mu^+}_{k_\epsilon}z^{q-1}(z-k)\,dz\leqslant\\\leqslant \int\limits^{k_\epsilon}_{k}z^{q-1}(z-k)\,dz+\gamma(\lambda, \Lambda)\epsilon^2\xi^2\omega^{q+1},
\end{multline*}
and hence \eqref{eqProp5}, \eqref{eqProp2} yield for all $t\in I$
\begin{multline*}
\big|B_{r(1-\sigma)}(x_0)\cap\big\{u(\cdot, t)\geqslant k_\epsilon\big\}\big|\leqslant \Bigg[1+\frac{\int\limits^{\mu^+}_{k_\epsilon}z^{q-1}(z-k)\,dz}{\int\limits^{k_\epsilon}_{k}z^{q-1}(z-k)\,dz}\Bigg](1-\alpha)|B_r(x_0)|+
\frac{\gamma(\lambda, \Lambda)\,\tilde{\delta}}{\sigma^{N+p}} |B_r(x_0)|\leqslant\\\leqslant
\Big[(1+\gamma(\lambda, \Lambda)\epsilon^2)(1-\alpha)+\frac{\gamma(\lambda, \Lambda)\,\tilde{\delta}}{\sigma^{N+p}}\Big] |B_r(x_0)|,
\end{multline*}
from which we conclude
\begin{equation*}
\big|B_{r}(x_0)\cap\big\{u(\cdot, t)\geqslant k_\epsilon\big\}\big|\leqslant \Big[N\sigma+ (1+\gamma(\lambda, \Lambda)\epsilon^2)(1-\alpha)+\frac{\gamma(\lambda, \Lambda)\,\tilde{\delta}}{\sigma^{N+p}}\Big]|B_r(x_0)|, 
\end{equation*}
Choose $\sigma$, $\epsilon$ small enough such that  $N\sigma=\frac{1}{8}\alpha$, $(1+\gamma(\lambda, \Lambda)\epsilon^2)(1-\alpha)=1-\frac{\alpha}{2}$ and fix $\tilde{\delta}$ from the condition $\frac{\gamma(\lambda, \Lambda)\,\tilde{\delta}}{\sigma^{N+p}}=\frac{1}{8}\alpha$, we arrive at the required \eqref{eqProp4}, which proves the lemma.
\end{proof}

\subsubsection{\textbf{The Measure Shrinking Lemma}}
\begin{lemma}\label{lemShrinking}
Let $u$ be a locally bounded, local, weak sub(super)-solution to \eqref{eq1.1}- \eqref{eq1.3} in $\Omega_T$, $q>0$, $p>1$, and let
\begin{equation}\label{eqShr1}
\lambda\,\omega \leqslant \pm \mu^{\pm}\leqslant \Lambda\,\omega,
\end{equation}
with some $0<\lambda <\Lambda$.  Suppose also that with some $\xi\in (0, \frac{1}{2}\lambda)$, $\delta$, $\epsilon\in \big(0, \frac{1}{2}\big)$
there holds
\begin{equation}\label{eqShr2}
\big|B_{\frac{3}{4} r}(x_0)\cap\big\{\pm(\mu^{\pm}-u(\cdot, t))\geqslant \xi\,\omega\big\}\big|\geqslant \alpha |B_{\frac{3}{4} r}(x_0)|,
\end{equation}
for all $t\in (t_0-\delta (\epsilon \xi)^{2-p}\omega^{q-p+1} r^{sp}, t_0)$. Then there exists $\gamma >0$ depending only on the data and $\lambda$, $\Lambda$ such that either
\begin{equation}\label{eqShr3}
\operatorname{Tail}(\pm(\mu^{\pm}-u)_{\pm}, \mathcal{Q}) > (\epsilon \xi)^{\frac{1}{q}}\,\omega,
\end{equation}
or
\begin{equation}\label{eqShr4}
\big|Q_{\frac{3}{4} r, \delta \eta}(x_0, t_0)\cap\big\{\pm(\mu^{\pm}-u)_{\pm}\leqslant \frac{1}{2}\epsilon \xi \omega\big\}\big|\leqslant \frac{\gamma\,\epsilon^{p-1}}{\delta\,\alpha}|Q_{\frac{3}{4} r, \delta\eta}(x_0, t_0)|,\quad \eta:=(\epsilon \xi)^{2-p}\omega^{q-p+1} r^{sp},
\end{equation}
provided that $|Q_{4 r, \eta}(x_0, t_0)\subset \mathcal{Q}$.
\end{lemma}
\begin{proof}
Consider the case of sub-solution and use  energy estimate \eqref{eqenergy} for the function $u^+_k$ with $k=\mu^+-\epsilon \xi\,\omega$. The cutoff function $\zeta(x)$ is such that $\zeta(x)\in C^1_0(B_{\frac{7}{8}r}(x_0))$, $\zeta(x)=1$ in $B_{\frac{3}{4}r}(x_0)$, $0\leqslant \zeta(x)\leqslant 1$ and $|\nabla \zeta(x)|\leqslant \frac{8}{r}$. We obtain 
\begin{multline*}
\int\limits^{t_0}_{t_0-\delta \eta}\int\limits_{B_{\frac{3}{4} r}(x_0)}u^+_k(x, \tau)\,\bigg(\int\limits_{B_{\frac{3}{4}r}(x_0)}\frac{\big[u^-_k(y, \tau)\big]^{p-1}}{|x-y|^{N+sp}}dy\bigg)\,dx\,d\tau\leqslant\\\leqslant \gamma \int\limits_{B_{r}(x_0)\times\{t_0-\delta \eta\}}\int\limits^u_{k}\,z^{q-1}(z-k) dz  dx+\\+
\gamma\int\limits^{t_0}_{t_0-\delta \eta}\int\limits_{B_r(x_0)}\int\limits_{B_r(x_0)}\max[u^+_k(x, \tau), u^+_k(y, \tau)]^p\frac{|\zeta(x, \tau)-\zeta(y, \tau)|^p}{|x-y|^{N+sp}}\,dxdyd\tau+\\+
\int\limits^{t_0}_{t_0-\delta \eta}\int\limits_{B_{\frac{7}{8}r}(x_0)}u^+_k(x, \tau)\bigg(\sup\limits_{x\in B_{\frac{7}{8} r}(x_0)}\int\limits_{\mathbb{R}^N\setminus B_r(x_0)}\frac{\big[ u^+_k(y, \tau)\big]^{p-1}}{|x-y|^{N+sp}} dy\bigg) dx d\tau.
\end{multline*}
Estimating the integrals on the right-hand side similarly to that of Lemma \ref{lemPropagation}, while the left-hand side we estimate as 
in Theorem \ref{prExpDoblyNonl}, we arrive at
\begin{equation*}
\alpha\,\epsilon (\xi\omega)^p\big|Q_{\frac{3}{4} r, \delta \eta}(x_0, t_0)\cap\big\{\pm(\mu^{\pm}-u)_{\pm}\leqslant \frac{1}{2}\epsilon \xi \omega\big\}\big|\leqslant \frac{\gamma(\lambda, \Lambda)}{\delta}(\epsilon \xi \omega)^p |Q_{\frac{3}{4} r, \delta\eta}(x_0, t_0)|,
\end{equation*}
provided that \eqref{eqShr3} is violated, which proves \eqref{eqShr4}. This completes the proof of the lemma.
\end{proof}

The next two propositions translate measure theoretical information into a point-wise estimate over an
expanded ball of later times. This is essentially the expansion of positivity for singular ($p<2$) or degenerate ($p>2$) 
parabolic $p$-Laplacian. Having at hands lemma on propagation of positivity in measure and shrinking lemma, the proof of these results is almost standard. So, we give only a short sketch of the proof here.

\begin{proposition}\label{prExpSing}
Let $u$ be a locally bounded, local, weak sub(super)-solution to \eqref{eq1.1}- \eqref{eq1.2} in $\Omega_T$, $q>0$, $1<p<2$. 
Construct the cylinder  $B_{4r}(x_0)\times (t_0, t_0+ \omega^{q-p+1}\,r^{sp})\subset \mathcal{Q}$, and suppose also 
that
\begin{equation}\label{eqExp1}
\lambda\,\omega \leqslant \pm \mu^{\pm}\leqslant \Lambda\,\omega,
\end{equation}
with some $0<\lambda <\Lambda$ and let the following hold
\begin{equation}\label{eqExp2}
\big|B_r(x_0)\cap\big\{\pm(\mu^{\pm}-u(\cdot, t_0))\geqslant \xi\,\omega\big\}\big|\geqslant \alpha |B_r(x_0)|,
\end{equation}
with some $0<\xi\leqslant \frac{1}{2}\,\lambda$ and some $\alpha \in (0, 1)$. Then there exist constants $\xi_*$, $\delta \in (0, 1)$, $C>1$ depending
only on the data,  $\alpha$,  $\lambda$, $\Lambda$ such that
either
\begin{equation}\label{eqExp3}
C\,\operatorname{Tail}((u-\mu^{\pm})_{\pm}, \mathcal{Q}) > (4^{-1}\xi_*\,\xi)^{\frac{1}{q}}\,\omega,
\end{equation}
or
\begin{equation}\label{eqExp4}
\pm(\mu^{\pm}-u)\geqslant \xi_*\,\xi\,\omega \quad \text{in}\quad  B_{\frac{r}{2}}(x_0)\times (t_0+\frac{1}{4}\delta \xi^{2-p}\omega^{q-p+1} r^{sp}, t_0+ \delta\,\xi^{2-p}\,\omega^{q-p+1}\,r^{sp})
\end{equation}
\end{proposition}

\begin{proof}
Consider the case of sub-solution, while the case of super-solution can be considered completely similar.  Let $k=\mu^+-\xi\omega$, first, use
Lemma \ref{lemPropagation} for the function $u^+_k$, which guarantees the choice of $\epsilon$, $\delta$ small enough such that
\begin{equation*}
\big|B_r(x_0)\cap\big\{\mu^+-u(\cdot, t)\geqslant \epsilon\xi\omega\big\}\big|\geqslant \frac{1}{4} \alpha|B_r(x_0)|,
\end{equation*}
for all $t\in (t_0, t_0+\delta \xi^{2-p}\omega^{q-p+1} r^{sp})$.
Now in the cylinder 
$B_{r}(x_0)\times (t_0, t_0+ \delta\,\xi^{2-p}\omega^{q-p+1}\,r^{sp})$
construct  $Q_{r, \delta \eta}(x_0, \bar{t})$, $\eta=(\xi_*\epsilon \xi)^{2-p}\omega^{q-p+1} r^{sp}$, with   $\bar{t}\in (t_0+\delta(\xi_*\epsilon \xi)^{2-p}\omega^{q-p+1} r^{sp}, t_0+\delta \xi^{2-p}\omega^{q-p+1}r^{sp})$ and choose $\xi_*\in (0, 1)$ small enough such that $\frac{\gamma(\lambda, \Lambda)}{\alpha \delta}\xi_*^{p-1}=\nu$, where $\nu \in (0, 1)$ is the number defined in De Giorgi type Lemma \ref{lemDGp}. This choice together with the measure shrinking Lemma \ref{lemShrinking} and De Giorgi type Lemma \ref{lemDGp}, redefining the relevant constants, and by the fact that
$\bar{t}$ is an arbitrary in $(t_0+\delta(\xi_*\epsilon \xi)^{2-p}\omega^{q-p+1} r^{sp}, t_0+\delta \xi^{2-p}\omega^{q-p+1}r^{sp})$, ensures \eqref{eqExp4}, this completes the proof of the proposition.

\end{proof}

\begin{proposition}\label{prExpDeg}
Let $q>0$ and $p>2$, let $u$ be a locally bounded, local, weak sub (super)-solution to \eqref{eq1.1}- \eqref{eq1.3} in $\Omega_T$,
and let  $\mu^-$ and $\mu^+$ satisfy the conditions
\begin{equation}\label{eqExp7}
\lambda\,\omega \leqslant \pm\mu^{\pm}\leqslant \Lambda\,\omega,
\end{equation}
with some $0<\lambda <\Lambda$ and let there holds
\begin{equation}\label{eqExp8}
\big|B_r(x_0)\cap\big\{\pm(\mu^{\pm}-u(\cdot, t_0))\geqslant \xi\,\omega\big\}\big|\geqslant \alpha |B_r(x_0)|,
\end{equation}
with some $\xi\in(0,\frac{1}{2}\lambda]$. Then
there exist numbers $\xi_*,\,\delta \in (0, 1)$,   $C > 1$  depending only on the data, $\lambda$, $\Lambda$ and $\alpha$, such that  either
\begin{equation}\label{eqExp9}
C\,\operatorname{Tail}((u-\mu^{\pm})_{\pm}, \mathcal{Q}) > (\xi_* \xi)^{\frac{1}{q}}\,\omega,
\end{equation}
or
\begin{equation}\label{eqExp10}
\pm(\mu^{\pm}-u)\geqslant \xi_*\xi\,\omega,\quad\text{in}\quad B_{\frac{1}{2}r}(x_0)\times (t_0+\frac{3}{4}\delta (\xi_*\xi)^{2-p}\omega^{q-p+1}
r^{sp}, t_0+\delta (\xi_*\xi)^{2-p}\omega^{q-p+1} r^{sp}),
\end{equation}
provided that $B_{4 r}(x_0)\times (t_0,  t_0+\delta (\xi_*\xi)^{2-p}\omega^{q-p+1} r^{sp})\subset \mathcal{Q}.$
\end{proposition}
\begin{proof}
The proof is analogous to that of Theorem \ref{prExpDoblyDeg}. To obtain the estimate similar to that of \eqref{eqExpDeg1} we use Lemma \ref{lemPropagation}. The rest of the proof is completely similar to that of Theorem \ref{prExpDoblyDeg} and uses shrinking Lemma \ref{lemShrinking} and De Giorgi-type Lemmas \ref{lemDGp}, \ref{lemDGmeasuredt}. For the details  we refer the reader to \cite{Lia2026arxiv}. This completes the proof of the proposition.
\end{proof}

\section{\bf Proof of Theorems~\ref{thLq} and \ref{thLq,1}}\label{sec:harnack}

In this Section we will prove $L^q_{loc}-L^q_{loc}$ Harnack type estimates, Theorems \ref{thLq} and \ref{thLq,1}.
We will only deal with $\mu^+-u$ as the  case of $u-\mu^-$ is completely similar.  The beginning of the proof of Theorems \ref{thLq} and \ref{thLq,1} is almost the same, so,  fix $\rho>0$ and define $r$, $0<\sigma<\sigma'<1$ such that $\frac{1}{2}\rho\leqslant \sigma r
<\sigma'r <r\leqslant \rho$ and  set $\bar{\sigma}:=\frac{\sigma+\sigma'}{2}$, let $B_r:=B_r(x_0)$ and consider the cutoff function $\zeta(x)\in C^1_0(B_{ \bar{\sigma} r})$, $\zeta(x)=1$ in $B_{\sigma r}$, $0\leqslant \zeta(x)\leqslant 1$ and $|\nabla \zeta(x)|\leqslant \frac{2}{(\sigma'-\sigma)r}$.

 Set   
$w(x, t):= \mu^{+}-u(x, t),$
and assume without loss that $\eta=0$. Fix $\tilde{t}\in (0, t)$, let  $t_2$ 
be arbitrary time level such that $\tilde{t}<t_2<t$ and let $0<t_1<t_2$.
 Test
  \eqref{eqDefinition3} by $\zeta^p(x)$, we obtain
\begin{multline}\label{New}
q\,\int\limits_{B_{\bar{\sigma} r}\times\{\tau\}}\int\limits^{w}_0\,|\mu^{+}-z|^{q-1}\,dz\,\zeta^p(x)\,dx \bigg|^{t_2}_{t_1}=\\=
\int\limits^{t_2}_{t_1}\int\limits_{\mathbb{R}^N}\int\limits_{\mathbb{R}^N}K(x, y, \tau)|u(x, \tau)-u(y, \tau)|^{p-2}\big(u(x, \tau)-u(y, \tau)\big)(\zeta^p(x)-\zeta^p(y))\,dxdyd\tau,
\end{multline}  
therefore, by symmetry of  integrand on the right-hand side , this equality yields for any $0<t_1<t_2<t$  
\begin{multline}\label{eqH1}
\int\limits_{B_{\sigma r}\times\{t_1\}}\big(|\mu^{+}|^{q-1}\mu^{+}-|u|^{q-1}u\big)\,dx
\leqslant
\int\limits_{B_{\rho}\times\{t_2\}}\big(|\mu^{+}|^{q-1}\mu^{+}-|u|^{q-1}u\big)\,dx+\\+
\gamma\,\int\limits^{t_2}_{0}\int\limits_{B_{\sigma' r}}\int\limits_{B_{\sigma' r}}\frac{|w(x, \tau)-w(y, \tau)|^{p-1}}{|x-y|^{N+sp}}|\zeta^p(x)-\zeta^p(y)|\,dxdyd\tau+\\+\gamma\, \int\limits^{t_2}_{t_1}\int\limits_{B_{ \bar{\sigma} r}}\int\limits_{\mathbb{R}^N\setminus B_{\sigma' r}}\frac{|w(x, \tau)-w(y, \tau)|^{p-2}(w(x, \tau)-w(y, \tau)}{|x-y|^{N+sp}}\zeta^p(x)\,dy dx d\tau.
\end{multline}

\subsection{Proof of Theorem \ref{thLq}, Case $q<p-1$ and $p<2$}
In what follows we set
$$
\begin{aligned}
\mathcal{M}:=\max(-\mu^-, \mu^+),\quad \epsilon:=\big(\mathcal{M}^{1-q} \frac{t}{(\sigma' r)^{sp}}\big)^{\frac{1}{2-p}},\\
\mathcal{I}(\sigma, \tau):=\fint\limits_{B_{\sigma r}\times \{\tau\}}\big[|\mu^+|^{q-1}\mu^+-|u|^{q-1} u\big]\,dx.
\end{aligned}
$$
Let us estimate the second and the third integrals on the right-hand side of \eqref{eqH1}, for this note that by our
choices $q < 1$. In what follows we will use the following inequality, which is a consequence of the algebraic Lemma \ref{lemAlg}
\begin{equation}\label{eqH2}
\mu^+-u\leqslant \gamma \big[|\mu^+|^{q-1}\mu^+-|u|^{q-1} u\big]\big(|\mu^+|+|u|\big)^{1-q}\leqslant \gamma \mathcal{M}^{1-q}\big[|\mu^+|^{q-1}\mu^+-|u|^{q-1} u\big].
\end{equation}
The last integral on the right-hand side of \eqref{eqH1} we estimate as follows
\begin{multline*}
\int\limits^{t_2}_{t_1}\int\limits_{B_{\bar{\sigma} r}}\int\limits_{\mathbb{R}^N\setminus B_{\sigma'r}}\frac{|w(x, \tau)-w(y, \tau)|^{p-2}(w(x, \tau)-w(y, \tau))}{|x-y|^{N+sp}}\zeta^p(x)\,dy dx d\tau\leqslant\\\leqslant \int\limits^{t_2}_{0}\int\limits_{B_{\bar{\sigma}r}}\int\limits_{B_R\setminus B_{\sigma' r}}\frac{(w(x, \tau)-w(y, \tau))^{p-1}_+}{|x-y|^{N+sp}}\zeta^p(x)\,dy dx d\tau+\\+ \int\limits^{t_2}_{0}\int\limits_{B_{\bar{\sigma} r}}\int\limits_{\mathbb{R}^N\setminus B_{R}}\frac{(w(x, \tau)-w(y, \tau))^{p-1}_+}{|x-y|^{N+sp}}\zeta^p(x)\,dy dx d\tau.
\end{multline*}
Next, since $w(y, \tau) \geqslant 0$ in $B_R$ and 
$$|y-x|\geqslant |y-x_0|-|x-x_0|\geqslant \frac{\sigma'-\sigma}{2\sigma'}|y-x_0|,\quad x\in B_{\bar{\sigma} r},\quad y \in B_R\setminus B_{\sigma' r},$$
\begin{multline*}
\int\limits^{t_2}_{0}\int\limits_{B_{\bar{\sigma}r}}\int\limits_{B_R\setminus B_{\sigma' r}}\frac{(w(x, \tau)-w(y, \tau))^{p-1}_+}{|x-y|^{N+sp}}\zeta^p(x)\,dy dx d\tau\leqslant\\\leqslant \gamma t\,\sup\limits_{\tau\in(0, t_2)}\int\limits_{B_{\bar{\sigma}r\times\{\tau\}}}w^{p-1}(x, \tau)\Big(\int\limits_{B_R\setminus B_{\sigma'r}}\frac{dy}{|x-y|^{N+sp}}\Big)\,dx
\leqslant\\\leqslant  \frac{\gamma (\sigma' r)^{N-sp}\,t}{(\sigma'-\sigma)^{N+sp}} 
\Big(\sup\limits_{\tau\in (0, t_2)}\fint\limits_{B_{\sigma' r}\times\{\tau\}}w\,dx\Big)^{p-1}\leqslant\\\leqslant\frac{\gamma (\sigma' r)^{N-sp}\,t}{(\sigma'-\sigma)^{N+sp}}  \mathcal{M}^{(1-q)(p-1)}
\Big(\sup\limits_{\tau\in (0, t_2)}\fint\limits_{B_{\sigma' r}\times\{\tau\}}\big[|\mu^+|^{q-1}\mu^+-|u|^{q-1} u\big]\,dx\Big)^{p-1}\leqslant\\\leqslant\frac{\gamma (\sigma' r)^N}{(\sigma'-\sigma)^{N+sp}} \big(\mathcal{M}^{q-1}\epsilon\big)^{2-p}\big(\sup\limits_{\tau\in (0, t_2)}\mathcal{I}(\sigma', \tau)\big)^{p-1}.
\end{multline*}
Finally, by the previous inequality, and using the fact that
$$|y-x| \geqslant \frac{1}{2} |y-x_0|,\quad x\in B_{\bar{\sigma} r},\quad y \in \mathbb{R}^N\setminus B_{R},\quad r\leqslant \frac{1}{2}R,$$
we obtain
\begin{multline*}
\int\limits^{t_2}_{0}\int\limits_{B_{\bar{\sigma} r}}\int\limits_{\mathbb{R}^N\setminus B_{R}}\frac{(w(x, \tau)-w(y, \tau))^{p-1}_+}{|x-y|^{N+sp}}\zeta^p(x)\,dy dx d\tau\leqslant\\\leqslant
\int\limits^{t_2}_{0}\int\limits_{B_{\sigma' r}}\int\limits_{\mathbb{R}^N\setminus B_{R}}\frac{(w(x, \tau)+ (u(y, \tau)-\mu^+)_+)^{p-1}}{|x-y|^{N+sp}}\zeta^p(x)\,dy dx d\tau\leqslant\\\leqslant \frac{\gamma t}{R^{sp}}\sup\limits_{\tau\in (0, t_2)}\int\limits_{B_{\sigma'r}} w^{p-1}(x, \tau)\,dx+\gamma (\sigma' r)^N\,\big[\operatorname{Tail}((u-\mu^+)_+, \mathcal{Q})\big]^q\leqslant\\\leqslant
\gamma (\sigma' r)^N\, \big(\mathcal{M}^{q-1}\epsilon\big)^{2-p}\big(\sup\limits_{\tau\in (0, t_2)}\mathcal{I}(\sigma', \tau)\big)^{p-1}+
\gamma (\sigma' r)^N \big[\operatorname{Tail}((u-\mu^+)_+, \mathcal{Q})\big]^q.
\end{multline*}
Combining the last three inequalities we estimate the second integral on the right-hand side of \eqref{eqH1} as follows
\begin{multline}\label{eqH3}
\int\limits^{t_2}_{t_1}\int\limits_{B_{\bar{\sigma} r}}\int\limits_{\mathbb{R}^N\setminus B_{\sigma'r}}\frac{|w(x, \tau)-w(y, \tau)|^{p-2}(w(x, \tau)-w(y, \tau))}{|x-y|^{N+sp}}\zeta^p(x)\,dy dx d\tau\leqslant\\\leqslant\frac{\gamma (\sigma' r)^N}{(\sigma'-\sigma)^{N+sp}} \big(\mathcal{M}^{q-1}\epsilon\big)^{2-p}\big(\sup\limits_{\tau\in (0, t_2)}\mathcal{I}(\sigma', \tau)\big)^{p-1}+\gamma (\sigma' r)^N \big[\operatorname{Tail}((u-\mu^+)_+, \mathcal{Q})\big]^q.
\end{multline}

To estimate the second term on the right-hand side of \eqref{eqH1} we need the following lemma
\begin{lemma}\label{lemHLq1}
With every $\delta \in (0, 1)$ there holds
\begin{multline}\label{eqH4}
(\sigma' r)^{-N}\int\limits^{t_2}_0 \int\limits_{B_{\sigma' r}}\int\limits_{B_{\sigma' r}}\frac{|w(x, \tau)-w(y, \tau)|^{p-1}}{|x-y|^{N+sp}}|\zeta^p(x)-\zeta^p(y)|\,dxdyd\tau\leqslant\\\leqslant \frac{\delta}{2}\,\sup\limits_{\tau \in (0, t_2)}\mathcal{I}(\sigma', \tau)+
\frac{\gamma}{\delta^\gamma (\sigma'-\sigma)^\gamma}\Big[\mathcal{I}(\sigma', t_2)+ \mathcal{M}^{q-1}\epsilon+[\operatorname{Tail}((u-\mu^+)_+, \mathcal{Q})]^q\Big].
\end{multline}
\end{lemma}
\begin{proof}

Fix
$$0 <\alpha < \frac{1}{p-1},\quad 1 <\beta < \min (\frac{1}{p-1}, 2)$$
and note that
$$|\zeta^p(x)-\zeta^p(y)|\leqslant \gamma \max\big[\zeta^{p-1}(x), \zeta^{p-1}(y) \big]\frac{|x-y|}{(\sigma'-\sigma)r}.$$
By the H\"{o}lder inequality
\begin{multline}\label{eqH5}
\int\limits^{t_2}_0 \int\limits_{B_{\sigma' r}}\int\limits_{B_{\sigma' r}}\frac{|w(x, \tau)-w(y, \tau)|^{p-1}}{|x-y|^{N+sp}}|\zeta^p(x)-\zeta^p(y)|\,dxdyd\tau\leqslant\\\leqslant
\frac{\gamma}{(\sigma'-\sigma)r}\bigg(\int\limits^{t_2}_0 \int\limits_{B_{\sigma' r}}\int\limits_{B_{\sigma' r}}\frac{|w(x, \tau)-w(y, \tau|^{p}}{|x-y|^{N+sp}}\Big(\frac{\tau}{t}\Big)^\alpha\big[w(x, \tau)+\epsilon\big]^{-\beta}\, [\max(\zeta(x), \zeta(y))]^{p}dx dy d\tau\bigg)^{\frac{p-1}{p}}\times\\\times
\bigg(\int\limits^{t_2}_0 \int\limits_{B_{\sigma'  r}}\int\limits_{B_{\sigma' r}}\Big(\frac{t}{\tau}\Big)^{\alpha(p-1)}\,\frac{\big[w(x, \tau)+\epsilon\big]^{\beta(p-1)}}{|x-y|^{N-(1-s)p}}
dx dy dt\bigg)^{\frac{1}{p}}.
\end{multline}
By our choices of $\alpha$, $\beta$ and using the H\"{o}lder inequality
\begin{multline}\label{eqH6}
\int\limits^{t_2}_0\int\limits_{B_{\sigma' r}}\int\limits_{B_{\sigma' r}}\Big(\frac{t}{\tau}\Big)^{\alpha(p-1)}\,\frac{\big[w(x, \tau)+\epsilon\big]^{\beta(p-1)}}
{|x-y|^{N-(1-s)p}}
dx dy dt\leqslant\\\leqslant \gamma (\sigma' r)^{(1-s)p}\int\limits_0^{t_2}\int\limits_{B_{\sigma' r}}\Big(\frac{t}{\tau}\Big)^{\alpha(p-1)}\,\big[w(x, \tau)+\epsilon\big]^{\beta(p-1)} dx dt\leqslant\\\leqslant \gamma (\sigma' r)^{(1-s)p} t \,\sup\limits_{\tau \in (0, t_2)}\int\limits_{B_{\sigma' r}\times\{\tau\}}
[w(x, \tau)+\epsilon]^{\beta(p-1)}\,dx\leqslant\\\leqslant \gamma (\sigma' r)^{N+(1-s)p} t \,\Big(\sup\limits_{\tau \in (0, t_2)}\fint\limits_{B_{\sigma' r}\times\{\tau\}}
[w(x, \tau)+\epsilon]\,dx\Big)^{\beta(p-1)}\leqslant\\\leqslant \gamma (\sigma' r)^{N+(1-s)p} t \,\Big(\mathcal{M}^{1-q}\sup\limits_{\tau \in (0, t_2)}
\mathcal{I}(\sigma', \tau)+\epsilon\Big)^{\beta(p-1)}=\\=\gamma (\sigma' r)^{N+(1-s)p} t \,\mathcal{M}^{\beta(1-q)(p-1)}\Big(\sup\limits_{\tau \in (0, t_2)}
\mathcal{I}(\sigma', \tau)+\mathcal{M}^{q-1}\epsilon\Big)^{\beta(p-1)}=\\=\gamma (\sigma' r)^{N+p}(\mathcal{M}^{q-1}\epsilon)^{1-\beta(p-1)}\epsilon^{(p-1)(\beta-1)}\Big(\sup\limits_{\tau \in (0, t_2)}
\mathcal{I}(\sigma', \tau)+\mathcal{M}^{q-1}\epsilon\Big)^{\beta(p-1)}.
\end{multline}
Now we need to estimate the first integral on the right-hand side of \eqref{eqH5}. For this we test \eqref{eqDefinition3} by 
$$\varphi(x, \tau)=\Big(\frac{\tau}{t}\Big)^\alpha \big[w(x, \tau)+\epsilon]^{1-\beta}\,\zeta^{p}(x),$$
which   is not an admissible test function in \eqref{eqDefinition3} as it is not differentiable in general. Nevertheless, using a mollification
procedure (see, for example,  \cite[Lemma A.2]{CasCiaIan2026}) we obtain
\begin{multline}\label{eqH7}
\int\limits^{t_2}_0\int\limits_{B_{\sigma' r}}\int\limits_{B_{\sigma' r}}K(x, y, \tau)|w(x, \tau)-w(y, \tau)|^{p-2}(w(y, \tau)-w(x, \tau))\big[\varphi(x, \tau)-\varphi(y, \tau)\big]\,dx dy d\tau+\\+
2\int\limits^{t_2}_0\int\limits_{B_{\rho}}\int\limits_{\mathbb{R}^N\setminus B_{\sigma' r}}K(x, y, \tau)|w(x, \tau)-w(y, \tau)|^{p-2}(w(y, \tau)-w(x, \tau))\,\varphi(x, \tau)\,dy dx d\tau\leqslant\\\leqslant
\int\limits^{t_2}_0\int\limits_{\mathbb{R}^N}\int\limits_{\mathbb{R}^N}K(x, y, \tau)|u(x, \tau)-u(y, \tau)|^{p-2}(u(x, \tau)-u(y, \tau))\big[\varphi(x, \tau)-\varphi(y, \tau)\big]\,dx dy d\tau+\\+\alpha\,q\int\limits^{t_2}_0\int\limits_{B_{\bar{\sigma} r}}\Big(\frac{\tau}{t}\Big)^{\alpha-1}\int\limits^w_0\frac{|\mu^+-z|^{q-1}}{(z+\epsilon)^{\beta-1}}dz
\zeta^{p}(x)dx d\tau=\\= q\int\limits_{B_{\bar{\sigma} r}\times\{t_2\}}\int\limits_0^w\frac{|\mu^+-z|^{q-1}}{[z+\epsilon]^{\beta-1}}d\,z\zeta^{p}(x)\,dx
\leqslant \frac{\gamma}{\epsilon^{\beta-1}}\int\limits_{B_{\sigma' r}\times\{t_2\}}\big[|\mu^+|^{q-1}\mu^+-|u|^{q-1}u\big]\,dx=\\= \frac{\gamma (\sigma' r)^N}{\epsilon^{\beta-1}}\,\mathcal{I}(\sigma', t_2).
\end{multline}
We will move the second integral of the left-hand  side of \eqref{eqH7} to the right and evaluate it similarly to \eqref{eqH3}
\begin{multline*}
\int\limits^{t_2}_0\int\limits_{B_{\sigma' r}}\int\limits_{\mathbb{R}^N\setminus B_{\sigma' r}}K(x, y, \tau)|w(x, \tau)-w(y, \tau)|^{p-2}(w(x, \tau)-w(y, \tau))\,\varphi(x, \tau)\,dy dx d\tau\leqslant\\\leqslant\frac{\gamma}{\epsilon^{\beta-1}}\int\limits^{t_2}_0\int\limits_{B_{\bar{\sigma} r}}\int\limits_{\mathbb{R}^N\setminus B_{\sigma' r}}\frac{(w(x, \tau)-w(y, \tau))^{p-1}_+}{|x-y|^{N+sp}}\,\zeta^p(x)\,dy dx d\tau\leqslant\\\leqslant \frac{\gamma (\sigma' r)^N}{(\sigma'-\sigma)^{N+sp}\epsilon^{\beta-1}}\Big[\big(\mathcal{M}^{q-1}\epsilon\big)^{2-p}\big(\sup\limits_{\tau\in (0, t_2)}\mathcal{I}(\sigma', \tau)\big)^{p-1}+ \big[\operatorname{Tail}\big((u-\mu^+)_+, \mathcal{Q}\big)\big]^q\Big].
\end{multline*}
Hence, inequality \eqref{eqH7} yields
\begin{multline}\label{eqH8}
\int\limits^{t_2}_0\int\limits_{B_{\sigma' r}}\int\limits_{B_{\sigma' r}}K(x, y, \tau)|w(x, \tau)-w(y, \tau)|^{p-2}(w(y, \tau)-w(x, \tau))\big[\varphi(x, \tau)-\varphi(y, \tau)\big]\,dx dy d\tau\leqslant\\ \leqslant\frac{\gamma (\sigma' r)^N}{(\sigma'-\sigma)^{N+sp}\epsilon^{\beta-1}} \bigg[
\mathcal{I}(\sigma', t_2)+\big(\mathcal{M}^{q-1}\epsilon\big)^{2-p}\big(\sup\limits_{\tau\in (0, t_2)}\mathcal{I}(\sigma', \tau)\big)^{p-1}+ \big[\operatorname{Tail}\big((u-\mu^+)_+, \mathcal{Q}\big)\big]^q\bigg].
\end{multline}

To complete the proof of the lemma we need to estimate the term on the left-hand side of \eqref{eqH8}. We may assume that $w(y, \tau) 
\geqslant w(x, \tau)$ due to symmetry and write
\begin{multline}\label{eqH9}
\Big[\varphi(x, \tau)-\varphi(y, \tau)\Big]\Big(\frac{t}{\tau}\Big)^\alpha= \Big[[w(x, \tau)+\epsilon]^{1-\beta}-[w(y, \tau)+\epsilon]^{1-\beta}
\Big]\zeta^p(x)+\\+[w(y, \tau)+\epsilon]^{1-\beta}\big[\zeta^p(x)-\zeta^p(y)\big]
\geqslant (\beta-1)\frac{(w(y, \tau)-w(x, \tau))\zeta^p(x)}{[w(y, \tau)+\epsilon]^{\beta}}+\\+[w(y, \tau)+\epsilon]^{1-\beta}\big[\zeta^p(x)-\zeta^p(y)\big],\qquad \text{if}\quad \zeta(x)\geqslant \zeta(y),
\end{multline}
and
\begin{multline}\label{eqH10}
\Big[\varphi(x, \tau)-\varphi(y, \tau)\Big]\Big(\frac{t}{\tau}\Big)^\alpha =\Big[[w(x, \tau)+\epsilon]^{1-\beta}-[w(y, \tau)+\epsilon]^{1-\beta}
\Big]\zeta^p(y)+\\+[w(x, \tau)+\epsilon]^{1-\beta}\big[\zeta^p(x)-\zeta^p(y)\big]
\geqslant (\beta-1)\frac{(w(y, \tau)-w(x, \tau))\zeta^p(y)}{[w(y, \tau)+\epsilon]^{\beta}}+\\+[w(x, \tau)+\epsilon]^{1-\beta}\big[\zeta^p(x)-\zeta^p(y)\big],\qquad \text{if}\quad \zeta(y)\geqslant \zeta(x).
\end{multline}
Applying \eqref{eqalg2} from the algebraic Lemma \ref{lemAlg} with the choices
\begin{equation*}
\begin{aligned}
a=\zeta(x),\quad b=\zeta(y),\quad \delta=\frac{\beta-1}{2}\frac{w(y,\tau)-w(x, \tau)}{w(y, \tau)+\epsilon},\quad \text{if}\quad \zeta(x)\geqslant \zeta(y),\\
a=\zeta(y),\quad b=\zeta(x),\quad \delta=\frac{\beta-1}{2}\frac{w(y,\tau)-w(x, \tau)}{[w(y, \tau)+\epsilon]^\beta}[w(x, \tau)+\epsilon]^{\beta-1},\quad \text{if}\quad \zeta(y)\geqslant \zeta(x),
\end{aligned}
\end{equation*}
from \eqref{eqH9}, \eqref{eqH10}, using \eqref{eqalg3} with $\lambda=\beta-1$, we obtain
\begin{multline*}
(w(y, \tau)-w(x, \tau))^{p-1}\big[\varphi(x, \tau)-\varphi(y, \tau)\big]\geqslant \frac{\beta-1}{2}(w(y, \tau)-w(x, \tau))^p\Big(\frac{\tau}{t}\Big)^\alpha\max\big[\zeta(x), \zeta(y)\big]^p-\\-\gamma [w(y, \tau)+\epsilon]^{p-\beta}\Big(\frac{\tau}{t}\Big)^\alpha|\zeta(x)-\zeta(y)|^p-\gamma\frac{[w(y, \tau)+\epsilon]^{\beta(p-1)}}{[w(x, \tau)+\epsilon]^{\beta p-p}}\Big(\frac{\tau}{t}\Big)^\alpha|\zeta(x)-\zeta(y)|^p.
\end{multline*}

Therefore, from \eqref{eqH8}, using \eqref{eq1.3} we arrive at
\begin{multline}\label{eqH11}
\frac{\beta-1}{2}K_1\int\limits^{t_2}_0 \int\limits_{B_{\sigma' r}}\int\limits_{B_{\sigma' r}}\frac{|w(x, \tau)-w(y, \tau)|^{p}}{|x-y|^{N+sp}}\Big(\frac{\tau}{t}\Big)^\alpha\big[w(x, \tau)+\epsilon\big]^{-\beta}\, [\max(\zeta(x), \zeta(y))]^{p}dx dy d\tau\leqslant\\\leqslant \gamma \int\limits^{t_2}_0 \int\limits_{B_{\sigma'r}}\int\limits_{B_{\sigma' r}}\Big(\frac{\tau}{t}\Big)^\alpha \frac{[w(y, \tau)+\epsilon]^{p-\beta}}{|x-y|^{N+sp}}|\zeta(x)-\zeta(y)|^p\,dx\,dy\,d\tau+\\+\gamma \int\limits^{t_2}_0 \int\limits_{B_{\sigma'r}}\int\limits_{B_{\sigma'r}}\Big(\frac{\tau}{t}\Big)^\alpha \frac{[w(y, \tau)+\epsilon]^{\beta (p-1)}}{|x-y|^{N+sp}}[w(x, \tau)+\epsilon]^{p-\beta p}|\zeta(x)-\zeta(y)|^p\,dx\,dy\,d\tau+\\+\frac{\gamma (\sigma' r)^N}{(\sigma'-\sigma)^{N+sp}\epsilon^{\beta-1}} \bigg[
\mathcal{I}(\sigma', t_2)+\big(\mathcal{M}^{q-1}\epsilon\big)^{2-p}\big(\sup\limits_{\tau \in (0, t_2)} \mathcal{I}(\sigma', \tau)\big)^{p-1}+ \big[\operatorname{Tail}\big((u-\mu^+)_+, \mathcal{Q}\big)\big]^q\bigg].
\end{multline}
The first two integrals on the right-hand side of \eqref{eqH11} can be estimated in the standard way. By the H\"{o}lder inequality, similarly to \eqref{eqH3}
\begin{multline}\label{eqH12}
\int\limits^{t_2}_0 \int\limits_{B_{\sigma' r}}\int\limits_{B_{\sigma' r}}\Big(\frac{\tau}{t}\Big)^\alpha \frac{[w(y, \tau)+\epsilon]^{p-\beta}}{|x-y|^{N+sp}}|\zeta(x)-\zeta(y)|^p\,dx\,dy\,d\tau\leqslant\\\leqslant \frac{\gamma (\sigma' r)^{-sp} t}{\epsilon^{\beta-1}(\sigma'-\sigma)^p}\,\sup\limits_{\tau \in (0, t_2)}\int\limits_{B_{\sigma' r}\times\{\tau\}}[w+\epsilon]^{p-1}\,dx\leqslant\\\leqslant\frac{\gamma (\sigma' r)^N}{\epsilon^{\beta-1}(\sigma'-\sigma)^p}\frac{t}{(\sigma' r)^{sp}} \mathcal{M}^{(1-q)(p-1)}\big(\sup\limits_{\tau \in (0, t_2)} \mathcal{I}(\sigma', \tau)+\mathcal{M}^{q-1}\epsilon\big)^{p-1}=\\=\frac{\gamma (\sigma' r)^N}{(\sigma'-\sigma)^p}\frac{(\mathcal{M}^{q-1}\epsilon)^{2-p}}{\epsilon^{\beta-1}}\big(\sup\limits_{\tau \in (0, t_2)} \mathcal{I}(\sigma', \tau)+\mathcal{M}^{q-1}\epsilon\big)^{p-1}.
\end{multline}

\begin{multline}\label{eqH13}
\int\limits^{t_2}_0 \int\limits_{B_{\sigma' r}}\int\limits_{B_{\sigma' r}}\Big(\frac{\tau}{t}\Big)^\alpha \frac{[w(y, \tau)+\epsilon]^{\beta (p-1)}}{|x-y|^{N+sp}}[w(x, \tau)+\epsilon]^{p-\beta p}|\zeta(x)-\zeta(y)|^p\,dx\,dy\,d\tau\leqslant\\\leqslant
\frac{\gamma (\sigma' r)^{-sp} t}{\epsilon^{p(\beta-1)}(\sigma'-\sigma)^p}\,\sup\limits_{\tau \in (0, t_2)}\int\limits_{B_{\sigma' r}\times\{\tau\}}[w+\epsilon]^{\beta(p-1)}\,dx\leqslant\\\leqslant\frac{\gamma (\sigma' r)^N}{\epsilon^{p(\beta-1)}(\sigma'-\sigma)^p}\frac{t}{(\sigma' r)^{sp}} \mathcal{M}^{\beta(1-q)(p-1)}\big(\sup\limits_{\tau \in (0, t_2)} \mathcal{I}(\sigma', \tau)+\mathcal{M}\epsilon\big)^{\beta(p-1)}=\\=\frac{\gamma (\sigma' r)^N}{(\sigma'-\sigma)^p}\frac{(\mathcal{M}^{q-1}\epsilon)^{1-\beta(p-1)}}{\epsilon^{\beta-1}}\big(\sup\limits_{\tau \in (0, t_2)} \mathcal{I}(\sigma', \tau)+\mathcal{M}^{q-1}\epsilon\big)^{\beta(p-1)}.
\end{multline}
Finally, collect estimates \eqref{eqH5}-\eqref{eqH13} and set
$$\mathbf{Z}:=\sup\limits_{\tau \in (0, t_2)} \mathcal{I}(\sigma', \tau)+\mathcal{M}^{q-1}\epsilon,$$
we obtain
\begin{multline}\label{eqH14}
\int\limits^{t_2}_0 \int\limits_{B_{\sigma' r}}\int\limits_{B_{\sigma' r}}\frac{|w(x, \tau)-w(y, \tau)|^{p-1}}{|x-y|^{N+sp}}|\zeta^p(x)-\zeta^p(y)|\,dxdyd\tau\leqslant\\\leqslant\frac{\gamma (\sigma' r)^N}{(\sigma'-\sigma)^\gamma}
\Big[\big(\mathcal{M}^{q-1}\epsilon\big)^{2-p}\mathbf{Z}^{p-1}+
\big(\mathcal{M}^{q-1}\epsilon\big)^{1-\beta(p-1)}\mathbf{Z}^{\beta(p-1)}\Big]^{\frac{p-1}{p}}
\Big[\big(\mathcal{M}^{q-1}\epsilon\big)^{1-\beta(p-1)}\mathbf{Z}^{\beta(p-1)}\Big]^{\frac{1}{p}}+\\+
\frac{\gamma (\sigma' r)^N}{(\sigma'-\sigma)^\gamma (1-\sigma')^\gamma}\Big[\big(\mathcal{I}(\sigma', t_2)\big)^{\frac{p-1}{p}}+ \big[\operatorname{Tail}((u-\mu^+)_+, \mathcal{Q})\big]^{q\frac{p-1}{p}}\Big]\Big[\big(\mathcal{M}^{q-1}\epsilon\big)^{1-\beta(p-1)}\mathbf{Z}^{\beta(p-1)}\Big]^{\frac{1}{p}},
\end{multline}
which by the Young inequality yields
\begin{multline*}
\frac{1}{(\sigma' r)^N}\int\limits^{t_2}_0 \int\limits_{B_{\sigma' r}}\int\limits_{B_{\sigma' r}}\frac{|w(x, \tau)-w(y, \tau)|^{p-1}}{|x-y|^{N+sp}}|\zeta^p(x)-\zeta^p(y)|\,dxdyd\tau\leqslant\\\leqslant \frac{\delta}{2}\,\sup\limits_{\tau \in (0, t_2)}\mathcal{I}(\sigma', \tau)+
\frac{\gamma}{\delta^\gamma (\sigma'-\sigma)^\gamma}\Big[\mathcal{I}(\sigma', t_2)+ \mathcal{M}^{q-1}\epsilon+[\operatorname{Tail}((u-\mu^+)_+, \mathcal{Q})]^q\Big],
\end{multline*}
with any $\delta \in (0, 1)$. This completes the proof of the lemma.
\end{proof}

To complete the proof of Theorem \ref{thLq}  use \eqref{eqH1}, \eqref{eqH3} and Lemma \ref{lemHLq1}. By the Young inequality
we obtain with any  $\delta\in (0, 1)$
\begin{multline*}
\int\limits_{B_{\sigma r}\times\{t_1\}} \big[|\mu^+|^{q-1}\mu^+-|u|^{q-1}u\big]\,dx\leqslant \delta\sup\limits_{\tau\in (0,t_2)} \int\limits_{B_{\sigma' r}\times\{\tau\}}\big[|\mu^+|^{q-1}\mu^+-|u|^{q-1}u\big]\,dx +\\+\frac{\gamma }{\delta^\gamma (\sigma' -\sigma)^\gamma} \int\limits_{B_{\rho}\times\{t_2\}}\big[|\mu^+|^{q-1}\mu^+-|u|^{q-1}u\big]\,dx+\\+\frac{\gamma \rho^N}{\delta^\gamma (\sigma'-\sigma)^\gamma}\Big[\mathcal{M}^{q-1}\Big(\mathcal{M}^{1-q}\frac{t}{\rho^{sp}}\Big)^{\frac{1}{2-p}}+[\operatorname{Tail}((u-\mu^+)_+, \mathcal{Q})]^q\Big].
\end{multline*}
Choose   $t_1$  such that
$$\int\limits_{B_{\sigma r}\times\{t_1\}} \big[|\mu^+|^{q-1}\mu^+-|u|^{q-1}u\big]\,dx=\sup\limits_{\tau\in (0, t_2)}\int\limits_{B_{\sigma r}\times\{\tau\}}\big[|\mu^+|^{q-1}\mu^+-|u|^{q-1}u\big]\,dx,$$
we obtain
\begin{multline*}
\sup\limits_{\tau\in (0, t_2)}\int\limits_{B_{\sigma r}\times\{\tau\}}\big[|\mu^+|^{q-1}\mu^+-|u|^{q-1}u\big]\,dx
\leqslant \delta\sup\limits_{\tau\in (0, t_2)} \int\limits_{B_{\sigma' r}\times\{\tau\}}\big[|\mu^+|^{q-1}\mu^+-|u|^{q-1}u\big]\,dx +\\+\frac{\gamma}{\delta^\gamma (\sigma'-\sigma)^\gamma} \int\limits_{B_{\rho}\times\{t_2\}}\big[|\mu^+|^{q-1}\mu^+-|u|^{q-1}u\big]\,dx+\\+\frac{\gamma \rho^N}{\delta^\gamma (\sigma'-\sigma)^\gamma}\Big[\mathcal{M}^{q-1}\Big(\mathcal{M}^{1-q}\frac{t}{\rho^{sp}}\Big)^{\frac{1}{2-p}}+[\operatorname{Tail}((u-\mu^+)_+, \mathcal{Q})]^q\Big],
\end{multline*}
which by interpolation yields
\begin{multline*}
\sup\limits_{\tau\in (0, \tilde{t})}\int\limits_{B_{\frac{1}{2}\rho}\times\{\tau\}}\big[|\mu^+|^{q-1}\mu^+-|u|^{q-1}u\big]\,dx \leqslant
\sup\limits_{\tau\in (0, t_2)}\int\limits_{B_{\frac{1}{2}\rho}\times\{\tau\}}\big[|\mu^+|^{q-1}\mu^+-|u|^{q-1}u\big]\,dx \leqslant \\\leqslant \gamma 
\int\limits_{B_{\rho}\times\{t_2\}}\big[|\mu^+|^{q-1}\mu^+-|u|^{q-1}u\big]\,dx+
\gamma \Big[\mathcal{M}^{q-1}\Big(\mathcal{M}^{1-q}\frac{t}{\rho^{sp}}\Big)^{\frac{1}{2-p}}+[\operatorname{Tail}((u-\mu^+)_+, \mathcal{Q})]^q\Big],
\end{multline*}
choosing $t_2$  such that
$$\int\limits_{B_{\rho}\times\{t_2\}} \big[|\mu^+|^{q-1}\mu^+-|u|^{q-1}u\big]\,dx=\inf\limits_{\tau\in (\tilde{t}, t)}\int\limits_{B_{\rho}\times\{\tau\}}\big[|\mu^+|^{q-1}\mu^+-|u|^{q-1}u\big]\,dx,$$
we arrive at the required \eqref{eqLq}, this completes the proof of Theorem \ref{thLq}.

\subsection{Proof of Theorem \ref{thLq,1}, Case $q>p-1$ and $p>2$}
The proof of Theorem \ref{thLq,1} is similar to that of Theorem \ref{thLq}, we give a sketch here.
In what follows we set
$$\epsilon:=\Big(\frac{t}{(\sigma' r)^{sp}}\Big)^{\frac{1}{q-p+1}}.$$
Since $q> 1$, by \eqref{eqalg1} from the algebraic  Lemma \ref{lemAlg} there holds
\begin{equation}\label{eqH15}
(\mu^{+}-u)^q\leqslant (\mu^{+}-u) (|\mu^{+}|+|u|)^{q-1}\leqslant \gamma [|\mu^{+}|^{q-1}\mu^{+}-|u|^{q-1}u].
\end{equation}
We will estimate the terms on the right-hand side of \eqref{eqH1}. Similarly to \eqref{eqH3} we have
\begin{multline}\label{eqH16}
\int\limits^{t_2}_{t_1}\int\limits_{B_{\bar{\sigma}r}}\int\limits_{\mathbb{R}^N\setminus B_{\sigma' r}}\frac{|w(x, \tau)-w(y, \tau)|^{p-2}(w(x, \tau)-w(y, \tau))}{|x-y|^{N+sp}}\zeta^p(x)\,dy dx d\tau\leqslant\\\leqslant 
\int\limits^{t_2}_0\int\limits_{B_{\bar{\sigma}r}}\int\limits_{\mathbb{R}^N\setminus B_{\sigma' r}}\frac{(w(x, \tau)-w(y, \tau))^{p-1}_+}{|x-y|^{N+sp}}\zeta^p(x)\,dy dx d\tau\leqslant\\\leqslant 
\gamma \int\limits^{t_2}_0\int\limits_{B_{\bar{\sigma} r}}\int\limits_{B_R\setminus B_{\sigma' r}}\frac{w(x, \tau)^{p-1}}{|x-y|^{N+sp}}\zeta^p(x)\,dy dx d\tau+\\+\gamma \int\limits^t_0\int\limits_{B_{\bar{\sigma}r}}\int\limits_{\mathbb{R}^N\setminus B_{R}}\frac{(w(x, \tau)+(u(y, \tau)-\mu^+)_+)^{p-1}}{|x-y|^{N+sp}}\zeta^p(x)\,dy dx d\tau\leqslant\\\leqslant
\frac{\gamma\,t}{(\sigma'-\sigma)^{N+sp} (\sigma' r)^{sp}} \sup\limits_{\tau\in (0, t_2)}\int\limits_{B_{\sigma' r}\times\{\tau\}}w^{p-1}\,dx+\gamma (\sigma' r)^N\int\limits_0^{t_2} \int\limits_{\mathbb{R}^N\setminus B_{R}}\frac{ (u(y, \tau)-\mu^+)^{p-1}_+}{|x_0-y|^{N+sp}}\,dy\,d\tau\leqslant\\\leqslant \frac{\gamma (\sigma' r)^{N-sp}\,t}{(\sigma'-\sigma)^{N+sp}}
\Big(\sup\limits_{\tau\in (0, t_2)}\fint\limits_{B_{\sigma' r}\times\{\tau\}}w^q\,dx\Big)^{\frac{p-1}{q}}+ \gamma (\sigma' r)^N \big[\operatorname{Tail}(u-\mu^+)_+, \mathcal{Q})\big]^q\leqslant\\\leqslant\frac{\gamma (\sigma' r)^{N-sp}\,t}{(\sigma'-\sigma)^{N+sp}}
\Big(\sup\limits_{\tau\in (0, t_2)}\fint\limits_{B_{\sigma' r}\times\{\tau\}}\big[|\mu^+|^{q-1}\mu^+-|u|^{q-1} u\big]\,dx\Big)^{\frac{p-1}{q}}+ \\+\gamma \,(\sigma' r)^N \big[\operatorname{Tail}\big((u-\mu^+)_+, \mathcal{Q}\big)\big]^q\leqslant\frac{\gamma (\sigma' r)^N}{(\sigma'-\sigma)^{N+sp}}\,\Big[\epsilon^{q-p+1}\,\big(\sup\limits_{\tau\in (0, t_2)}\mathcal{I}(\sigma', \tau)\big)^{\frac{p-1}{q}}+ \big[\operatorname{Tail}\big((u-\mu^+)_+, \mathcal{Q}\big)\big]^q\Big].
\end{multline}

To estimate the second term on the right-hand side of \eqref{eqH1} we need the following lemma
\begin{lemma}\label{lemHLq2}
With every $\delta \in (0, 1)$ there holds
\begin{multline}\label{eaH17}
\frac{1}{(\sigma' r)^N}\int\limits^{t_2}_0 \int\limits_{B_{\sigma' r}}\int\limits_{B_{\sigma' r}}\frac{|w(x, \tau)-w(y, \tau)|^{p-1}}{|x-y|^{N+sp}}|\zeta^p(x)-\zeta^p(y)|\,dxdyd\tau\leqslant\\\leqslant \frac{\delta}{2}\,\sup\limits_{\tau \in (0, t_2)}\mathcal{I}(\sigma', \tau)+
\frac{\gamma}{\delta^\gamma (\sigma'-\sigma)^\gamma}\Big[\mathcal{I}(\sigma', t_2)+ \epsilon^q+[\operatorname{Tail}((u-\mu^+)_+, \mathcal{Q})]^q\Big].
\end{multline}
\end{lemma}
\begin{proof}
Fix
$$0 <\alpha < \frac{1}{p-1},\quad 1 <\beta < \min(\frac{q}{p-1}, 2).$$
Similarly to \eqref{eqH5}, by the H\"{o}lder inequality
\begin{multline}\label{eqH18}
\int\limits^{t_2}_0 \int\limits_{B_{\sigma' r}}\int\limits_{B_{\sigma' r}}\frac{|w(x, \tau)-w(y, \tau)|^{p-1}}{|x-y|^{N+sp}}|\zeta^p(x)-\zeta^p(y)|\,dxdyd\tau\leqslant\\\leqslant
\frac{\gamma}{(\sigma'-\sigma)r}\bigg(\int\limits^{t_2}_0 \int\limits_{B_{\sigma' r}}\int\limits_{B_{\sigma' r}}\frac{|w(x, \tau)-w(y, \tau|^{p}}{|x-y|^{N+sp}}\Big(\frac{\tau}{t}\Big)^\alpha\big[w(x, \tau)+\epsilon\big]^{-\beta}\, [\max(\zeta(x), \zeta(y))]^{p}dx dy d\tau\bigg)^{\frac{p-1}{p}}\times\\\times
\bigg(\int\limits^{t_2}_0 \int\limits_{B_{\sigma' r}}\int\limits_{B_{\sigma' r}}\Big(\frac{t}{\tau}\Big)^{\alpha(p-1)}\,\frac{\big[w(x, \tau)+\epsilon\big]^{\beta(p-1)}}{|x-y|^{N-(1-s)p}}
dx dy dt\bigg)^{\frac{1}{p}}.
\end{multline}
By our choices of $\alpha$, $\beta$ and using the H\"{o}lder inequality
\begin{multline}\label{eqH19}
\int\limits^{t_2}_0\int\limits_{B_{\sigma' r}}\int\limits_{B_{\sigma' r}}\Big(\frac{t}{\tau}\Big)^{\alpha(p-1)}\,\frac{\big[w(x, \tau)+\epsilon\big]^{\beta(p-1)}}
{|x-y|^{N-(1-s)p}}
dx dy dt\leqslant\\\leqslant \gamma (\sigma' r)^{(1-s)p}\int\limits_0^{t_2}\int\limits_{B_{\sigma' r}}\Big(\frac{t}{\tau}\Big)^{\alpha(p-1)}\,\big[w(x, \tau)+\epsilon\big]^{\beta(p-1)} dx dt\leqslant\\\leqslant \gamma (\sigma' r)^{N+(1-s)p} t \,\sup\limits_{\tau \in (0, t_2)}\fint\limits_{B_{\sigma' r}\times\{\tau\}}
[w(x, \tau)+\epsilon]^{\beta(p-1)}\,dx\leqslant \\\leqslant\gamma (\sigma' r)^{N+(1-s)p} t \,\Big(\sup\limits_{\tau \in (0, t_2)}\fint\limits_{B_{\sigma' r}\times\{\tau\}}
[w(x, \tau)+\epsilon]^q\,dx\Big)^{\frac{\beta(p-1)}{q}}\leqslant\\\leqslant \gamma (\sigma' r)^{N+p}\epsilon^{q-p+1}\Big(\sup\limits_{\tau \in (0, t_2)}
\mathcal{I}(\sigma', \tau)+\epsilon^q\Big)^{\frac{\beta(p-1)}{q}}.
\end{multline}
Now we need to estimate the integral on the right-hand side of \eqref{eqH18}. For this we test \eqref{eqDefinition3} by 
$$\varphi(x, \tau)=\Big(\frac{\tau}{t}\Big)^\alpha \big[w(x, \tau)+\epsilon]^{1-\beta}\,\zeta^{p}(x),$$
the resulting integral was estimated in \eqref{eqH7} 
\begin{multline}\label{eqH20}
\int\limits^{t_2}_0\int\limits_{B_{\sigma' r}}\int\limits_{B_{\sigma' r}}K(x, y, \tau)|w(x, \tau)-w(y, \tau)|^{p-2}(w(y, \tau)-w(x, \tau))\big[\varphi(x, \tau)-\varphi(y, \tau)\big]\,dx dy d\tau+\\+
2\int\limits^{t_2}_0\int\limits_{B_{\sigma' r}}\int\limits_{\mathbb{R}^N\setminus B_{\sigma' r}}K(x, y, \tau)|w(x, \tau)-w(y, \tau)|^{p-2}(w(y, \tau)-w(x, \tau))\,\varphi(x, \tau)\,dy dx d\tau\leqslant\\\leqslant
\int\limits^t_0\int\limits_{\mathbb{R}^N}\int\limits_{\mathbb{R}^N}K(x, y, \tau)|u(x, \tau)-u(y, \tau)|^{p-2}(u(x, \tau)-u(y, \tau))\big[\varphi(x, \tau)-\varphi(y, \tau)\big]\,dx dy d\tau+\\+\alpha\,q\int\limits^{t_2}_0\int\limits_{B_{\bar{\sigma} r}}\Big(\frac{\tau}{t}\Big)^{\alpha-1}\int\limits^w_0\frac{|\mu^+-z|^{q-1}}{(z+\epsilon)^{\beta-1}}dz
\zeta^{p}(x)dx d\tau=
\\= q\int\limits_{B_{\bar{\sigma} r}\times\{t_2\}}\int\limits_0^w\frac{|\mu^+-z|^{q-1}}{[z+\epsilon]^{\beta-1}}d\,z\zeta^{p}(x)\,dx
\leqslant \frac{\gamma}{\epsilon^{\beta-1}}\int\limits_{B_{\sigma' r}\times\{t_2\}}\big[|\mu^+|^{q-1}\mu^+-|u|^{q-1}u\big]\,dx=\\= \frac{\gamma (\sigma' r)^N}{\epsilon^{\beta-1}}
\mathcal{I}(\sigma', t_2).
\end{multline}
We will move the second integral on the left-hand side of \eqref{eqH20} to the right and evaluate it similarly to \eqref{eqH16}
\begin{multline*}
\int\limits^{t_2}_0\int\limits_{B_{\sigma' r}}\int\limits_{\mathbb{R}^N\setminus B_{\sigma' r}}\frac{|w(x, \tau)-w(y, \tau)|^{p-2}(w(x, \tau)-w(y, \tau))}{|x-y|^{N+sp}}\,\varphi(x, \tau)\,dy dx d\tau\leqslant\\\leqslant\frac{1}{\epsilon^{\beta-1}}\int\limits^{t_2}_0\int\limits_{B_{\sigma' r}}\int\limits_{\mathbb{R}^N\setminus B_{\sigma' r}}\frac{(w(x, \tau)-w(y, \tau))^{p-1}_+}{|x-y|^{N+sp}}\,\zeta^p(x)\,dy dx d\tau\leqslant\\\leqslant \frac{\gamma (\sigma' r)^N}{\epsilon^{\beta-1}}\Big[\epsilon^{q-p+1}\big(\sup\limits_{\tau\in (0, t_2)}\mathcal{I}(\sigma', \tau)\big)^{\frac{p-1}{q}}+\frac{1}{(\sigma'-\sigma)^{N+sp}} \big[\operatorname{Tail}\big((u-\mu^+)_+, \mathcal{Q}\big)\big]^q\Big].
\end{multline*}
Hence, inequality \eqref{eqH20} yields
\begin{multline}\label{eqH21}
\int\limits^{t-2}_0\int\limits_{B_{\sigma' r}}\int\limits_{B_{\sigma' r}}\frac{|w(x, \tau)-w(y, \tau)|^{p-2}(w(y, \tau)-w(x, \tau))}{|x-y|^{N+sp}}\big[\varphi(x, \tau)-\varphi(y, \tau)\big]\,dx dy d\tau\leqslant\\ \leqslant\frac{\gamma (\sigma' r)^N}{(\sigma'-\sigma)^{N+sp}\epsilon^{\beta-1}} \bigg[
\mathcal{I}(\sigma', t_2)+\epsilon^{q-p+1}\big(\sup\limits_{\tau\in (0, t_2)}\mathcal{I}(\sigma', \tau)\big)^{\frac{p-1}{q}}+ \big[\operatorname{Tail}\big((u-\mu^+)_+, \mathcal{Q}\big)\big]^q\bigg].
\end{multline}

To complete the proof of the lemma we need to estimate the term on the left-hand side of \eqref{eqH21}, this was done in \eqref{eqH8}-\eqref{eqH10}. So,  as in \eqref{eqH11} we obtain
\begin{multline}\label{eqH22}
\frac{\beta-1}{2}K_1\int\limits^{t_2}_0 \int\limits_{B_{\sigma' r}}\int\limits_{B_{\sigma' r}}\frac{|w(x, \tau)-w(y, \tau)|^{p}}{|x-y|^{N+sp}}\Big(\frac{\tau}{t}\Big)^\alpha\big[w(x, \tau)+\epsilon\big]^{-\beta}\, [\max(\zeta(x), \zeta(y))]^{p}dx dy d\tau\leqslant\\\leqslant \gamma \int\limits^{t_2}_0 \int\limits_{B_{\sigma' r}}\int\limits_{B_{\sigma' r}}\Big(\frac{\tau}{t}\Big)^\alpha \frac{[w(y, \tau)+\epsilon]^{p-\beta}}{|x-y|^{N+sp}}|\zeta(x)-\zeta(y)|^p\,dx\,dy\,d\tau+\\+\gamma \int\limits^{t_2}_0 \int\limits_{B_{\sigma' r}}\int\limits_{B_{\sigma' r}}\Big(\frac{\tau}{t}\Big)^\alpha \frac{[w(y, \tau)+\epsilon]^{\beta (p-1)}}{|x-y|^{N+sp}}[w(x, \tau)+\epsilon]^{p-\beta p}|\zeta(x)-\zeta(y)|^p\,dx\,dy\,d\tau+\\+\frac{\gamma (\sigma' r)^N}{(\sigma'-\sigma)^{N+sp}\epsilon^{\beta-1}} \bigg[
\mathcal{I}(\sigma', t_2)+\epsilon^{q-p+1}\big(\sup\limits_{\tau \in (0, t_2)} \mathcal{I}(\sigma', \tau)\big)^{\frac{p-1}{q}}+ \big[\operatorname{Tail}\big((u-\mu^+)_+, \mathcal{Q}\big)\big]^q\bigg].
\end{multline}
Now, by the H\"{o}lder inequality, 
\begin{multline}\label{eqH23}
\int\limits^{t_2}_0 \int\limits_{B_{\sigma' r}}\int\limits_{B_{\sigma' r}}\Big(\frac{\tau}{t}\Big)^\alpha \frac{[w(y, \tau)+\epsilon]^{p-\beta}}{|x-y|^{N+sp}}|\zeta(x)-\zeta(y)|^p\,dx\,dy\,d\tau\leqslant\\\leqslant \frac{\gamma (\sigma' r)^{-sp} t}{\epsilon^{\beta-1}(\sigma'-\sigma)^p}\,\sup\limits_{\tau \in (0, t_2)}\int\limits_{B_{\sigma' r}\times\{\tau\}}[w+\epsilon]^{p-1}\,dx\leqslant\\\leqslant\frac{\gamma (\sigma' r)^N}{(\sigma'-\sigma)^p}\frac{\epsilon^{q-p+1}}{\epsilon^{\beta-1}}\big(\sup\limits_{\tau \in (0, t_2)} \mathcal{I}(\sigma', \tau)+\epsilon^q\big)^{\frac{p-1}{q}}.
\end{multline}

\begin{multline}\label{eqH24}
\int\limits^{t_2}_0 \int\limits_{B_{\sigma' r}}\int\limits_{B_{\sigma' r}}\Big(\frac{\tau}{t}\Big)^\alpha \frac{[w(y, \tau)+\epsilon]^{\beta (p-1)}}{|x-y|^{N+sp}}[w(x, \tau)+\epsilon]^{p-\beta p}|\zeta(x)-\zeta(y)|^p\,dx\,dy\,d\tau\leqslant\\\leqslant
\frac{\gamma (\sigma' r)^{-sp} t}{\epsilon^{p(\beta-1)}(\sigma'-\sigma)^p}\,\sup\limits_{\tau \in (0, t_2)}\int\limits_{B_{\sigma' r}\times\{\tau\}}[w+\epsilon]^{\beta(p-1)}\,dx\leqslant\\\leqslant\frac{\gamma (\sigma' r)^N}{\epsilon^{p(\beta-1)}(\sigma'-\sigma)^p}\frac{t}{r^{sp}} \big(\sup\limits_{\tau \in (0, t_2)} \mathcal{I}(\sigma', \tau)+\epsilon^q\big)^{\frac{\beta(p-1)}{q}}=\\=\frac{\gamma (\sigma' r)^N}{(\sigma'-\sigma)^p}\epsilon^{q-\beta p+1}\big(\sup\limits_{\tau \in (0, t_2)} \mathcal{I}(\sigma', \tau)+\epsilon^q\big)^{\frac{\beta(p-1)}{q}}.
\end{multline}
Finally, collecting estimates \eqref{eqH18}-\eqref{eqH24} and setting
$$\mathbf{Z}:=\sup\limits_{\tau \in (0, t)} \mathcal{I}(\sigma', \tau)+\epsilon^q,$$
we arrive at
\begin{multline}\label{eqH25}
\int\limits^{t_2}_0 \int\limits_{B_{\sigma' r}}\int\limits_{B_{\sigma' r}}\frac{|w(x, \tau)-w(y, \tau)|^{p-1}}{|x-y|^{N+sp}}|\zeta^p(x)-\zeta^p(y)|\,dxdyd\tau\leqslant\\\leqslant\frac{\gamma (\sigma' r)^N}{(\sigma'-\sigma)^\gamma}
\bigg[\frac{1}{\epsilon^{\beta-1}}\Big(\mathcal{I}(\sigma', t_2)+\epsilon^{q-p+1}\mathbf{Z}^{\frac{p-1}{q}}+[\operatorname{Tail}((u-\mu^+)_+, \mathcal{Q})]^q\Big)+\epsilon^{q-\beta p+1}
\mathbf{Z}^{\frac{\beta(p-1)}{q}}\bigg]^{\frac{p-1}{p}}\times\\\times\Big[\epsilon^{q-p+1}\mathbf{Z}^{\frac{\beta(p-1)}{q}}\Big]^{\frac{1}{p}}
\leqslant\\\leqslant\frac{\gamma (\sigma' r)^N}{(\sigma'-\sigma)^\gamma}\bigg\{
\epsilon^{q(1-\frac{(p-1)(\beta+p-1)}{q p})}\mathbf{Z}^{\frac{(p-1)(\beta+p-1)}{q p}}+
\epsilon^{q(1-\frac{\beta(p-1)}{q})}\mathbf{Z}^{\frac{\beta(p-1)}{q}}+\\+
\bigg[\big(\mathcal{I}(\sigma', t_2)\big)^{\frac{p-1}{p}}+[\operatorname{Tail}((u-\mu^+)_+, \mathcal{Q})]^{\frac{q(p-1)}{p}}\bigg]\Big(\epsilon^{q(1-\frac{\beta(p-1)}{q})}\mathbf{Z}^{\frac{\beta(p-1)}{q}}\Big)^{\frac{1}{p}}\bigg\}.
\end{multline}
By the Young inequality from \eqref{eqH25} with any $\delta \in (0, 1)$ we obtain
\begin{multline*}
\frac{1}{(\sigma' r)^N}\int\limits^{t_2}_0 \int\limits_{B_{\sigma' r}}\int\limits_{B_{\sigma' r}}\frac{|w(x, \tau)-w(y, \tau)|^{p-1}}{|x-y|^{N+sp}}|\zeta^p(x)-\zeta^p(y)|\,dxdyd\tau\leqslant\\\leqslant \frac{\delta}{2}\,\sup\limits_{\tau \in (0, t_2)}\mathcal{I}(\sigma', \tau)+
\frac{\gamma}{\delta^\gamma (\sigma'-\sigma)^\gamma}\Big[\mathcal{I}(\sigma', t_2)+\epsilon^q+[\operatorname{Tail}((u-\mu^+)_+, \mathcal{Q})]^q\Big],
\end{multline*}
which completes the proof of the lemma.
\end{proof}

The rest of the proof  is completely similar to that of Theorem \ref{thLq}, this completes the proof  of Theorem \ref{thLq,1}.

\section{\bf Reduction of the Oscillation}\label{sec:RedOsc}

Construct the cylinder $\mathcal{Q}:= B_R(x_0)\times (T_1, T_2) \subset \Omega_T$ and let $\mu^+$, $\mu^-$ and $\omega$ be the numbers satisfying the conditions \eqref{munu}. Construct also the cylinder 
$$Q_{r, b\omega^{q-p+1} r^{sp}}:=Q_{r, b\omega^{q-p+1} r^{sp}}(x_0, t_0)$$
with $b$ and $r$ to be chosen later.

The following proposition is the key ingredient in proving H\"older continuity of weak solution.

\begin{proposition}\label{prMain}
Let u be a locally bounded, local, weak solution to \eqref{eq1.1}- \eqref{eq1.3} in $\Omega_T$, let  conditions \eqref{eqCondition1} or \eqref{eqCondition2}  be fulfilled.
There exist numbers $b$, $\delta_0$, $\sigma_0$, $\eta_0$,  $\epsilon_0\in (0, 1)$  depending only on the data such that if
$Q_{r, b\omega^{q-p+1} r^{sp}}\subset \mathcal{Q}$ with $0<r\leqslant  \frac{1}{2}\,R$ and 
\begin{equation}\label{eqMain1}
\begin{cases}
\max\big(\mu^+, -\mu^-\big)\leqslant (1+\eta_0)\, \omega,\\
\,\operatorname{Tail}(u, \mathcal{Q})\leqslant \,\delta_0\,\sigma_0\,\omega,\\
T_2-T_1\leqslant \big(\delta_0\,\sigma_0\big)^q \,R^{sp}\omega^{q-p+1},
\end{cases}
\end{equation}
then 
\begin{equation}\label{eqMain3}
\osc\limits_{Q_{\epsilon_0 r, b\omega^{q-p+1} (\epsilon_0 r)^{sp}}(x_0, t_0)} u \leqslant (1-\sigma_0)\,\omega.
\end{equation}
\end{proposition}

%%%%%%%%%%%%%%%%%%%%%%%%%%%%%%%%%%%%%%%%%%%%%%%%%%%%%%%%%%%%%%%%%%%%%%%%%%%%%%%%%

The remaining part of the section is devoted to the proof of Proposition~\ref{prMain}.

First, note that \eqref{eqMain1} yields
\begin{equation}\label{eqm1}
\operatorname{Tail}((u-\mu^{\pm})_{\pm}, \mathcal{Q})\leqslant \gamma\,\delta_0\,\sigma_0\,\omega.
\end{equation}

\subsection{Proof of Proposition \ref{prMain} under conditions $q<p-1$ and $p<2$}

Let the parameters $p$ and $q$ satisfy \eqref{eqCondition1}. In this case, we choose $\eta_0=\frac{1}{64}$ and thus assume that
\begin{equation}\label{eq3.1}
\max\big(\mu^+, -\mu^-\big)\leqslant \frac{65}{64}\,\omega.
\end{equation}
In what follows, we also assume that
\begin{equation}\label{eq3.2}
\max(\mu^+, -\mu^-) \geqslant \frac{1}{4}\omega,
\end{equation}
since otherwise the desired estimate follows immediately from
\begin{equation}\label{eq3.3}
\osc\limits_{Q_{r, b\,\omega^{q-p+1} r^{sp}}} u\leqslant \frac{1}{2}\,\omega.
\end{equation}
Condition \eqref{eq3.2} implies that either
\begin{equation}\label{eq3.4}
\mu^+=\max (\mu^+, -\mu^-) \geqslant \frac{1}{4}\,\omega,
\end{equation}
or
\begin{equation}\label{eq3.5}
-\mu^-=\max (\mu^+, -\mu^-) \geqslant \frac{1}{4}\,\omega.
\end{equation}

We first consider the case \eqref{eq3.4}.
Under conditions \eqref{eq3.4}, we assume that one of the following alternatives holds:
either
\begin{equation}\label{eq3.6}
|Q_{\frac{1}{2}r, b\,\omega^{q-p+1} r^{sp}}\cap\{u\leqslant \tfrac{1}{8}\,\omega\}|\leqslant \nu\,|Q_{\frac{1}{2}r, b\,\omega^{q-p+1} r^{sp}}|,
\end{equation}
or
\begin{equation}\label{eq3.7}
\begin{aligned}
|Q_{\frac{1}{2}r, b\,\omega^{q-p+1} r^{sp}}\cap\{u\leqslant \mu^+-\tfrac{1}{8}\,\omega\}|
&\geqslant
|Q_{\frac{1}{2}r, b\,\omega^{q-p+1} r^{sp}}\cap\{u\leqslant \tfrac{1}{8}\,\omega\}|
\\&\geqslant \nu\,|Q_{\frac{1}{2}r, b\,\omega^{q-p+1} r^{sp}}|,
\end{aligned}
\end{equation}
where $\nu=\frac{1}{\gamma}\,b^{\frac{N}{sp}}$,  is the number defined in Remark \ref{rem:nu}.

\subsubsection{\textbf{Analysis of the First Alternative}}
Let inequality \eqref{eq3.6} hold. 
By \eqref{eq3.1} and Lemma~\ref{lemDG}, which is applicable in view of \eqref{eqMain1} provided that $\delta_0$ is sufficiently small, we obtain
$$\inf\limits_{Q_{\frac{1}{4} r, \frac{1}{2} b\,\omega^{q-p+1} r^{sp}}} u \geqslant \frac{1}{32}\,\omega,$$
which yields
\begin{equation}\label{eq3.8}
\osc\limits_{Q_{\frac{1}{4} r, \frac{1}{2} b\,\omega^{q-p+1} r^{sp}}} u\leqslant \mu^+-\frac{1}{32}\,\omega\leqslant \frac{63}{64}\,\omega.
\end{equation}

\subsubsection{\textbf{Analysis of the Second Alternative}}
Under condition \eqref{eq3.7}, there exists a time level $s\in (t_0-b\,\omega^{q-p+1}r^{sp}, t_0-\frac{1}{2}\nu\,b\,\omega^{q-p+1}r^{sp})$ such that
\begin{equation*}
\big|B_{\frac{1}{2}r}(x_0)\cap \big\{u(\cdot, s)\leqslant \mu^+-\tfrac{1}{8}\omega\big\}\big|\geqslant \frac{1}{2}\nu\,|B_{\frac{1}{2}r}(x_0)|,\quad \nu=\frac{1}{\gamma}\,b^{\frac{N}{sp}},
\end{equation*}
since otherwise we get the contradiction to \eqref{eq3.7}.

We will apply Theorem \ref{thLq} for the function $|\mu^+|^{q-1}\mu^+-|u|^{q-1}u$.
First, we note that
$$\pm(\mu^{\pm}-u)\leqslant |\mu^{\pm}|+|u|\leqslant 2 \max(\mu^+, -\mu^-)\leqslant \gamma \omega,$$
Recalling that $q<1$ under our choice of parameters and applying Lemma~\ref{lemAlg} together with \eqref{eq3.4}, we obtain
\begin{equation*}
\begin{aligned}
\frac{1}{\gamma}\omega^{q-1}[\pm(\mu^{\pm}-u)]
&\leqslant \frac{1}{\gamma}[\max(\mu^+, -\mu^-)]^{q-1}[\pm(\mu^{\pm}-u)]\leqslant \frac{1}{\gamma}\Big[|u|+|\mu^{\pm}|\Big]^{q-1}[\pm(\mu^{\pm}-u)]
\\&\leqslant \pm\big(|\mu^{\pm}|^{q-1}\mu^{\pm}-|u|^{q-1} u\big)
\leqslant \gamma \Big[|u|+|\mu^{\pm}|\Big]^{q-1}[\pm(\mu^{\pm}-u)]
\leqslant \gamma [\pm(\mu^{\pm}-u)]^q.
\end{aligned}
\end{equation*} 
Thus, we get  
\begin{equation*}
\begin{aligned}
\fint\limits_{B_{\frac{1}{2} r}(x_0)\times\{s\}}\Big[|\mu^+|^{q-1}\mu^+-|u|^{q-1} u\Big]\,dx
&\geqslant
\frac{1}{\gamma}\,\omega^{q-1}\frac{1}{|B_{\frac{1}{2} r}(x_0)|}\int\limits_{B_{\frac{1}{2}r}(x_0)\cap\{u(\cdot, s)\leqslant \mu^+-\frac{1}{8}\omega\}}\big(\mu^+-u(x, s)\big)\,dx
\\&\geqslant
\frac{1}{\gamma}\,\nu\,\omega^q
=
\frac{1}{\gamma}\,b^{\frac{N}{sp}}\,\omega^q.
\end{aligned}
\end{equation*}
Applying Theorem~\ref{thLq} with $\rho=r$, $\eta=t_0-b\,\omega^{q-p+1}r^{sp}$, $t=t_0$, and $\tilde{t}=s$, using also the algebraic inequalities derived above and \eqref{eqm1}, we obtain, for all $t\in (t_0-\frac{1}{2}\,\nu\, b\,\omega^{q-p+1}\,r^{sp}, t_0)$,
\begin{equation}\label{eq3.9}
\begin{aligned}
&\frac{1}{\gamma}\,b^{\frac{N}{sp}}\,\omega^q
\leqslant\fint\limits_{B_{\frac{1}{2} r}(x_0)\times\{s\}}\Big[|\mu^+|^{q-1}\mu^+-|u|^{q-1} u\Big]\,dx
\\&\leqslant
\gamma\,\fint\limits_{B_r(x_0)\times\{t\}}\Big[|\mu^+|^{q-1}\mu^+-|u|^{q-1} u\Big]\,dx
+\gamma\,\omega^{\frac{(1-q)(p-1)}{2-p}}(b\omega^{q-p+1})^{\frac{1}{2-p}}
\\&+\gamma \big[\operatorname{Tail}((u-\mu^+)_+, \mathcal{Q})\big]^q
\leqslant
\gamma \fint\limits_{B_r(x_0)\times\{t\}}(\mu^+-u)^q\,dx
+\gamma \big(b^{\frac{1}{2-p}}+\delta^q_0\sigma^q_0\big)\,\omega^q
\\&\leqslant
\gamma \Big[\epsilon^q+b^{\frac{1}{2-p}}+\delta^q_0\Big]\omega^q+ \gamma\,\omega^q\frac{|B_r(x_0)\cap\{\mu^+-u(\cdot, t)\geqslant \epsilon \omega\}|}{|B_r(x_0)|}.
\end{aligned}
\end{equation}
Fix $b\in (0, 1)$ sufficiently small so that
$\gamma\,b^{\frac{1}{2-p}}\leqslant \frac{1}{4\gamma}\,b^{\frac{N}{sp}}$, that is, $b^{\frac{sp+N(p-2)}{sp(2-p)}}\leqslant \frac{1}{4\gamma}$, which is possible under the parameter assumptions \eqref{eqCondition1}.
Choosing $\epsilon=\epsilon(b)$, $\delta_0=\delta_0(b)\in (0, 1)$ such that $\gamma(\epsilon^q +\delta^q_0)\leqslant\frac{1}{4 \gamma}\,b^{\frac{N}{sp}}$, estimate \eqref{eq3.9} yields
\begin{equation}\label{eq3.10}
|B_r(x_0)\cap\{\mu^+-u(\cdot, t)\geqslant \epsilon \omega\}|\geqslant \alpha |B_r(x_0)|,\quad \alpha=
\tfrac{1}{\gamma}b^{\frac{N}{sp}}\in (0, 1),
\end{equation}
for all $t\in (t_0-\frac{1}{2}\,\nu\,b\,\omega^{q-p+1}\,r^{sp}, t_0)$. 
By \eqref{eq3.1}, \eqref{eq3.4}, and \eqref{eq3.10}, we can apply Proposition~\ref{prExpSing}, which guarantees the existence of constants $\eta_1$, $\delta_1 \in (0, 1)$, depending only on the data, such that
\begin{equation*}
u\leqslant \mu^+-\eta_1\,\epsilon\,\omega\quad \text{in}\quad B_{\frac{1}{2}r}(x_0)\times (t_0-\big[\tfrac{1}{2}\,\nu\,b-\tfrac{1}{4}\delta_1\,\epsilon^{2-p}\big]\omega^{q-p+1} r^{sp}, t_0).
\end{equation*}
Choosing $\epsilon$ suffisiently small to ensure $\delta_1\,\epsilon^{2-p}\leqslant\nu\,b$, we obtain
\begin{equation}\label{eq3.11}
\osc\limits_{Q_{\frac{1}{2}r, \frac{1}{4}\nu b\,\omega^{q-p+1} r^{sp}}} u\leqslant (1-\eta_1\,\epsilon)\,\omega.
\end{equation}

The arguments under condition \eqref{eq3.5} is completely similar. We only need to change the alternatives and assume that either
\begin{equation}\label{eq3.12}
|Q_{\frac{1}{2}r, b\,\omega^{q-p+1} r^{sp}}\cap\{u\geqslant -\tfrac{1}{8}\,\omega\}|\leqslant \nu\,|Q_{\frac{1}{2}r, b\,\omega^{q-p+1} r^{sp}}|,
\end{equation}
or
\begin{equation}\label{eq3.13}
\begin{aligned}
|Q_{\frac{1}{2}r, b\,\omega^{q-p+1} r^{sp}}\cap\{u\geqslant \mu^-+\tfrac{1}{8}\,\omega\}|
&\geqslant|Q_{\frac{1}{2}r, b\,\omega^{q-p+1} r^{sp}}\cap\{u\geqslant -\tfrac{1}{8}\,\omega\}|
\\&\geqslant
 \nu\,|Q_{\frac{1}{2}r, b\,\omega^{q-p+1} r^{sp}}|,
\end{aligned}
\end{equation}
with the same $\nu$ as in \eqref{eq3.4} and \eqref{eq3.5}. By the same arguments, using  Theorem \ref{thLq} for the function $|u|^{q-1}u-|\mu^-|^{q-1}\mu^-$,  we obtain that either \eqref{eq3.8} or \eqref{eq3.11} hold.

\subsubsection{\textbf{Proof of Proposition \ref{prMain} concluded}}

Collecting \eqref{eq3.3}, \eqref{eq3.8}, \eqref{eq3.11} and choosing 
$$
\epsilon_0=\min\left\{\tfrac{1}{2},\left(\tfrac{1}{4}\nu\right)^{\frac{1}{sp}}\right\},\qquad
\sigma_0=\min\left\{\eta_1\epsilon,\tfrac{1}{64}\right\},
$$
we arrive at
\begin{equation}\label{eq3.17}
\osc\limits_{Q_{\epsilon_0 r, b\, \omega^{q-p+1} (\epsilon_0 r)^{sp}}} u \leqslant (1-\sigma_0)\,\omega,
\end{equation}
which  completes the proof of Proposition \ref{prMain} under conditions $q<p-1$ and $p<2$.

\subsection{Proof of Proposition \ref{prMain} Under Conditions $q>p-1$ and $p>2$}

We first fix $\epsilon_*\in (0, \frac{1}{4})$ to be defined depending on the data only. In what follows, we distinguish between the alternatives
$$\min(\mu^+, -\mu^-)\leqslant \epsilon_*\,\omega,$$
and
$$\min(\mu^+, -\mu^-)\geqslant \epsilon_*\,\omega.$$
In view of $\eqref{eqMain1}^1$, this leads to the following three cases:
\begin{equation}\label{eq4.2}
-\mu^-=\min(\mu^+, -\mu^-)\leqslant \epsilon_*\,\omega ,\quad \text{and}\quad \mu^+=\max(\mu^+, -\mu^-)\leqslant (1+\eta_0)\,\omega,
\end{equation}
or
\begin{equation}\label{eq4.3}
\mu^+=\min(\mu^+, -\mu^-)\leqslant \epsilon_*\, \omega,\quad \text{and}\quad -\mu^-=\max(\mu^+, -\mu^-)\leqslant (1+\eta_0)\,\omega,
\end{equation}
or
\begin{equation}\label{eq4.4}
\epsilon_*\,\omega\leqslant \min(\mu^+, -\mu^-)\leqslant \max(\mu^+, -\mu^-)\leqslant (1+\eta_0)\,\omega.
\end{equation}

\subsubsection{\textbf{Proof of Proposition \ref{prMain} under conditions \eqref{eq4.2} and \eqref{eq4.3}}}
We first assume that \eqref{eq4.2} holds and $\mu^+\geqslant \frac{1}{4}\omega$, since otherwise we obtain
\begin{equation}\label{eqM2}
\osc\limits_{Q_{r, b \omega^{q-p+1} r^{sp}}} u\leqslant \left(\frac{1}{4}+\epsilon_*\right)\omega\leqslant \frac{1}{2}\,\omega.
\end{equation}
In what follows, we assume that one of the following alternative cases holds: either
\begin{equation}\label{eq4.5}
\big|Q_{\frac{1}{2} r, b\omega^{q-p+1} r^{sp}}\cap\big\{u\geqslant \mu^+ -\tfrac{1}{8}\omega\big\}\big|\leqslant \nu|Q_{\frac{1}{2} r, b\omega^{q-p+1} r^{sp}}|,
\end{equation}
or
\begin{equation}\label{eq4.6}
\begin{aligned}
\big|Q_{\frac{1}{2} r, b\omega^{q-p+1} r^{sp}}\cap\big\{u\geqslant \mu^-+\tfrac{1}{8}\omega\big\}\big|
&\geqslant
\big|Q_{\frac{1}{2} r, b\omega^{q-p+1} r^{sp}}\cap\big\{u\geqslant \mu^+-\tfrac{1}{8}\omega\big\}\big|
\\&\geqslant  \nu|Q_{\frac{1}{2} r, b\omega^{q-p+1} r^{sp}}|,
\end{aligned}
\end{equation}
where  $\nu=\frac{1}{\gamma}\,b^{\frac{N}{s p}}$ is the number defined in Lemma \ref{lemDGp}.

{\textbf{Analysis of the first alternative.}}
If condition \eqref{eq4.5} holds, we apply a De Giorgi-type lemma, Lemma \ref{lemDGp}, (since $\frac{1}{4}\omega\leqslant \mu^+\leqslant (1+\eta_0)\,\omega$, and by \eqref{eqm1} with sufficiently small $\delta_0$, this lemma is applicable) to obtain
$$u\leqslant \mu^+-\frac{1}{32}\,\omega,\quad \text{in}\quad {Q_{\frac{1}{4}r, \frac{1}{2} b\omega^{q-p+1} r^{sp}}},$$
which yields
\begin{equation}\label{eq4.7}
\osc\limits_{{Q_{\frac{1}{4}r, \frac{1}{2} b\omega^{q-p+1} r^{sp}}}} u\leqslant \frac{31}{32}\,\omega.
\end{equation}

{\textbf{Analysis of the second alternative.}}
Under condition \eqref{eq4.6} there exists a time level $s\in (t_0-b\omega^{q-p+1}r^{sp}, t_0-\frac{1}{2}\,\nu\,b\omega^{q-p+1}r^{sp})$ such that
\begin{equation*}
\big|B_{\frac{1}{2} r}(x_0)\cap\big\{u(\cdot, s)\geqslant \mu^-+\tfrac{1}{8}\omega\big\}\big|\geqslant \frac{1}{2}\,\nu\,|B_{\frac{1}{2}r}(x_0)|.
\end{equation*}
By the fact that $q>1$, and by the algebraic lemma, Lemma \ref{lemAlg}, we get
\begin{multline*}
[\pm(\mu^{\pm}-u)]^q\leqslant \gamma [\pm(\mu^{\pm}-u)]\,(|\mu^{\pm}|+|u|)^{q-1}\leqslant \gamma \big[\pm\big(|\mu^{\pm}|^{q-1}\mu^{\pm}-|u|^{q-1}u\big)\big]\leqslant\\\leqslant \gamma [\pm(\mu^{\pm}-u)]\,(|\mu^{\pm}|+|u|)^{q-1}
\leqslant \gamma [\max(\mu^+, -\mu^-)]^{q-1} [\pm(\mu^{\pm}-u)]\leqslant \gamma \omega^{q-1}[\pm(\mu^{\pm}-u)].
\end{multline*}
Thus, we obtain  
\begin{equation*}
\begin{aligned}
\fint\limits_{B_{\frac{1}{2} r}(x_0)\times\{s\}}\Big[|u|^{q-1}u-|\mu^-|^{q-1}\mu^-\Big]\,dx
&\geqslant
\frac{1}{\gamma}\,\omega^{q-1}\frac{1}{|B_{\frac{1}{2} r}(x_0)|}\int\limits_{B_{\frac{1}{2}r}(x_0)\cap\{u(\cdot, s)\geqslant \mu^-+\frac{1}{8}\omega\}}\big(u(x, s)-\mu^-\big)^q\,dx
\\&\geqslant
\frac{1}{\gamma}\,\nu\,\omega^q
=
\frac{1}{\gamma}\,b^{\frac{N}{sp}}\,\omega^q.
\end{aligned}
\end{equation*}
Applying Theorem~\ref{thLq,1} with $\rho=r$, $\eta=t_0-b\,\omega^{q-p+1}r^{sp}$, $t=t_0$, and $\tilde{t}=s$, using also the algebraic inequalities derived above and \eqref{eqm1}, we obtain, for all $t\in (t_0-\frac{1}{2}\,\nu\, b\,\omega^{q-p+1}\,r^{sp}, t_0)$,
\begin{equation*}
\begin{aligned}
&\frac{1}{\gamma}\,b^{\frac{N}{sp}}\,\omega^q
\leqslant\fint\limits_{B_{\frac{1}{2} r}(x_0)\times\{s\}}\Big[|u|^{q-1}u-|\mu^-|^{q-1}\mu^-\Big]\,dx
\\&\leqslant
\gamma\fint\limits_{B_r(x_0)\times\{t\}}\Big[|u|^{q-1}u-|\mu^-|^{q-1}\mu^-\Big]\,dx +\gamma \omega^q\,b^{\frac{q}{q-p+1}}+\gamma \big[ \operatorname{Tail}((\mu^--u)_+, \mathcal{Q})\big]^q
\\&\leqslant\gamma\,\omega^{q-1}\fint\limits_{B_r(x_0)\times\{t\}}(u-\mu^-)\,dx+\gamma \omega^q\,\big(b^{\frac{q}{q-p+1}}+\delta_0^q\big)
\\&\leqslant
\gamma \Big[\xi+\delta_0^q+ b^{\frac{q}{q-p+1}}\Big]\,\omega^q+\gamma \omega^q\frac{|B_r(x_0)\cap\{u(\cdot, t)-\mu^-\geqslant \xi \omega\}|}{|B_r(x_0)|}.
\end{aligned}
\end{equation*}
Fix $b\in (0, 1)$ sufficiently small so that
$\gamma b^{\frac{q}{q-p+1}}=\frac{1}{4\gamma}b^{\frac{N}{sp}}$, that is, $b^{\frac{sqp+N(p-q-1)}{sp(q-p+1)}}=\frac{1}{4\gamma}$, which is possible under the parameter assumptions \eqref{eqCondition2}.
Choosing $\xi=\xi(b)$, $\delta_0=\delta_0(b)\in (0, 1)$ such that $\gamma(\xi^q +\delta^q_0)\leqslant\frac{1}{4 \gamma}\,b^{\frac{N}{sp}}$, the above estimate yields
\begin{equation}\label{eq4.8}
|B_r(x_0)\cap\{u(\cdot, t)-\mu^-\geqslant \xi \omega\}|\geqslant \alpha |B_r(x_0)|,\quad \alpha=\frac{1}{2\gamma} b^{\frac{N}{sp}},
\end{equation}
for all $t\in (t_0-\frac{1}{2}\,\nu\,b\,\omega^{q-p+1}\,r^{sp}, t_0)$. 
By the first inequality in \eqref{eq4.2} and by \eqref{eqMain1}, we can apply Theorem~\ref{prExpDoblyNonl} provided that $\delta_0$ and $\sigma_0$ are sufficiently small. Theorem \ref{prExpDoblyNonl} ensures the existence of $\xi_*\in (0, 1)$, depending only on the data, such that
$$u \geqslant \frac{1}{4}\xi_*\xi\,\omega,\quad \text{in}\quad Q_{\frac{1}{2} r, \frac{1}{8}\nu  b \omega^{q-p+1} r^{sp}}.$$
Hence, by the second inequality in \eqref{eq4.2}, we get
\begin{equation}\label{eq4.9}
\osc\limits_{Q_{\frac{1}{2} r, \frac{1}{8}\nu b \omega^{q-p+1} r^{sp}}} u\leqslant \mu^+ -\frac{1}{4}\,\xi_*\xi\,\omega \leqslant \left(1+\eta_0-\frac{1}{4}\,\xi_*\xi\right)\omega \leqslant \left(1-\frac{1}{8}\,\xi_*\xi\right)\omega,
\end{equation}
provided that $\eta_0\leqslant \frac{1}{8}\,\xi_*\xi$.

Under condition \eqref{eq4.3} the proof  is completely similar to the previous one, only we  change the alternatives: either
\begin{equation}\label{eq4.10}
\big|Q_{\frac{1}{2} r, b\omega^{q-p+1} r^{sp}}\cap\big\{u\leqslant \mu^-+\tfrac{1}{8}\omega\big\}\big|\leqslant \nu|Q_{\frac{1}{2}r, b\omega^{q-p+1}r^{sp}}|,
\end{equation}
or
\begin{equation}\label{eq4.11}
\begin{aligned}
\big|Q_{\frac{1}{2} r, b\omega^{q-p+1} r^{sp}}\cap\big\{u\leqslant \mu^+-\tfrac{1}{8}\omega\big\}\big|&\geqslant \big|Q_{\frac{1}{2} r, b\omega^{q-p+1} r^{sp}}\cap\big\{u\leqslant \mu^-+\tfrac{1}{8}\omega\big\}\big|
\\&\geqslant \nu|Q_{\frac{1}{2}r, b\omega^{q-p+1}r^{sp}}|,
\end{aligned}
\end{equation}
where  $\nu=\frac{1}{\gamma}\,b^{\frac{N}{s p}}$ is the number defined in Lemma \ref{lemDGp}.
Arguing as in the previous proof and applying Theorem~\ref{thLq,1} to the function $|\mu^+|^{q-1}\mu^+-|u|^{q-1}u$ in the case \eqref{eq4.11}, we conclude that either \eqref{eq4.7} or \eqref{eq4.9} holds.

\subsubsection{\textbf{Proof of Propostion \ref{prMain} under condition \eqref{eq4.4}}}

Condition \eqref{eq4.4} guarantees that both $\mu^+$ and $\mu^-$ satisfy
\begin{equation}\label{eq4.15}
\epsilon_*\,\omega \leqslant \pm \mu^{\pm}\leqslant (1+\eta_0)\,\omega\leqslant 2\,\omega,
\end{equation}
so, we can use the expansion of positivity, Proposition \ref{prExpDeg}. For this define $\bar{\epsilon}'=\big(\frac{b}{B}\big)^{\frac{1}{sp}}$,
where $B>1$ is the number depending only on the data to be defined and construct the cylinder
$$Q_{\bar{r}, B\omega^{q-p+1} \bar{r}^{sp}}:=B_{\bar{r}}(x_0)\times(t_0-B\omega^{q-p+1}\bar{r}^{sp}, t_0)\subset Q_{r, b\,\omega^{q-p+1} r^{sp}},
\quad \bar{r}:=\bar{\epsilon}'\,r.$$
We distinguish between the following two cases: either
$$\big|B_{\bar{r}}(x_0)\cap\big\{u(\cdot, t_0- B\omega^{q-p+1} \bar{r}^{sp})\leqslant \mu^-+\frac{1}{8}\omega\big\}\big|\leqslant \frac{1}{2}|B_{\bar{r}}(x_0)|,$$
or
$$\big|B_{\bar{r}}(x_0)\cap\big\{u(\cdot, t_0- B\omega^{q-p+1} \bar{r}^{sp})\geqslant \mu^+-\frac{1}{8}\omega\big\}\big|\leqslant \frac{1}{2}|B_{\bar{r}}(x_0)|.$$
Proposition \ref{prExpDeg} ensures the existence of $B>1$ and $\eta_1 \in (0, 1)$ depending only on the data  such that
\begin{equation}\label{eq4.18}
\osc\limits_{Q_{\frac{1}{2}\bar{r}, \frac{1}{2}b \omega^{q-p+1} \,\bar{r}^{sp}}} u\leqslant
\osc\limits_{Q_{\frac{1}{2}\bar{r}, \frac{1}{2}B \omega^{q-p+1} \,\bar{r}^{sp}}} u\leqslant (1-\eta_1)\,\omega.
\end{equation}

\subsubsection{\textbf{Proof of Proposition \ref{prMain} concluded}}
Collecting \eqref{eq4.7}, \eqref{eq4.9},   \eqref{eq4.18}  and choosing $\epsilon_0:=\min \big[\frac{1}{2}\bar{\epsilon}', \frac{3}{8}\,\nu^{\frac{1}{sp}}\big]$, $\sigma_0:=\min\big[\frac{1}{8}\,\xi_*\xi,  \eta_1\big]$, 
we arrive at
\begin{equation*}
\osc\limits_{Q_{\epsilon_0 r, b\, \omega^{q-p+1} \,(\epsilon_0 r)^{sp}}} u\leqslant (1-\sigma_0)\,\omega,
\end{equation*}
which completes the proof of Proposition \ref{prMain}.

\section{\bf Proof of Theorem \ref{th1.1}}\label{sec:ProofTh1}

The proofs in both cases $q<p-1$, $p<2$, and $q>p-1$, $p>2$ follow essentially the same argument and rely on Proposition~\ref{prMain}. We therefore present the details only for the case $q<p-1$ and $p<2$.

Fix $(x_0, t_0)\in \Omega_T$, and construct the cylinder $Q_{\tilde{R}}:=B_{\tilde{R}}(x_0)\times (t_0-\tilde{R}^{sp}, t_0)\subset \Omega_T$.  Set 
$$\mu^+_0:=\sup\limits_{Q_{\tilde{R}}} u, \quad \mu^-_0:=\inf\limits_{Q_{\tilde{R}}} u, \quad \omega_0:=2\max(\mu^+_0, -\mu^-_0)+ C_*\,\operatorname{Tail}(u, Q_{\tilde{R}}),$$ 
with $C_* >1$ to be fixed. For any $0<\rho<\tilde{R}$, set
$$\mathcal{Q}_0:=Q_{\rho, b\,\omega^{q-p+1}_0\,(\epsilon \rho)^{sp}}:=B_\rho(x_0)\times (t_0-b\omega^{q-p+1}_0 (\epsilon \rho)^{sp},t_0)
\subset Q_0:=Q_{\tilde{R}, \omega^{q-p+1}_0\,\tilde{R}^{sp}}\subset Q_{\tilde{R}},$$
with  $\epsilon$, $b \in (0, 1)$ to be defined.
By our choice of $\omega_0$, we have
\begin{equation}\label{eq5.1}
\max(\mu^+_0, -\mu^-_0)\leqslant \frac{1}{2}\,\omega_0\,< (1+\eta_0)\,\omega_0,
\end{equation}
where $\eta_0\in(0,1]$ will be specified later. Moreover, we have 
\begin{equation}\label{eq5.2}
\begin{aligned}
\frac{1}{\delta^q_0}\big[\operatorname{Tail}(u, \mathcal{Q}_0)\big]^q
&=\frac{1}{\delta^q_0}\int^{t_0}_{t_0- b\,\omega^{q-p+1}_0 (\epsilon \rho)^{sp}}\int_{B_{\tilde{R}}(x_0)\setminus B_\rho(x_0)}\frac{|u(x, t)|^{p-1}}{|x-x_0|^{N+sp}} dx dt
\\&\quad+\frac{1}{\delta^q_0}
\int^{t_0}_{t_0- b\,\omega^{q-p+1}_0\,(\epsilon \rho)^{sp}}\int_{\mathbb{R}^N\setminus B_{\tilde{R}}(x_0)}\frac{|u(x, t)|^{p-1}}{|x-x_0|^{N+sp}} dx dt
\\&\leqslant \gamma\frac{\epsilon^{sp}}{\delta^q_0} \omega^q_0+\frac{1}{\delta^q_0}\big[\operatorname{Tail}(u, Q_{\tilde{R}})\big]^q
\leqslant \frac{\gamma}{\delta^q_0}\Big[\epsilon^{sp}+\frac{1}{C^q_*}\Big]\omega^q_0\leqslant\sigma^q_0\,\omega^q_0,\quad \delta_0, \sigma_0 \in (0, 1),
\end{aligned}
\end{equation}
provided that $\epsilon$ and $C_*$ are chosen so that
$$\frac{\gamma}{\delta^q_0}\Big[\epsilon^{sp}+\frac{1}{C^q_*}\Big]\leqslant  \sigma^q_0.$$

\subsection{Reduction of Oscillation Near Zero}

In view of \eqref{eq5.1} and \eqref{eq5.2}, we may apply Proposition~\ref{prMain} in the cylinder
$$Q_{\epsilon \rho, b \omega^{q-p+1}_0(\epsilon \rho)^{sp}}\subset \mathcal{Q}_0.$$
Indeed, the third condition in \eqref{eqMain1} is satisfied because $\epsilon^{sp}\leqslant(\delta_0\sigma_0)^q$. We therefore obtain
\begin{equation*}
\osc\limits_{Q_{\epsilon \epsilon_0 \rho, b\,\omega^{q-p+1}_0(\epsilon \epsilon_0\rho)^{sp}}} u\leqslant (1-\sigma_0)\,\omega_0
:= \omega_1.
\end{equation*}
with $b$, $\delta_0$, $\epsilon_0$, $\sigma_0\in (0, 1)$ depending only on the data.
For notational simplicity, we replace $\epsilon_0$ by the smaller constant
$\epsilon_0(1-\sigma_0)^{\frac{p-1-q}{sp}}$ and retain the notation
$\epsilon_0$ for this new constant. We now define
$$r_1:=\epsilon \epsilon_0 \rho,\quad Q_1:=Q_{r_1, b\,\omega_1^{q-p+1}r^{sp}_1},\quad \mathcal{Q}_1:=Q_{r_1, b \omega_1^{q-p+1}(\epsilon r_1)^{sp}}.$$
From the last estimate, we have
\begin{equation*}
\osc\limits_{\mathcal{Q}_1} u \leqslant \osc\limits_{Q_1} u\leqslant \omega_1.
\end{equation*}
Denote 
\begin{equation}\label{eq5.3}
\begin{cases}
r_j:=(\epsilon \epsilon_0)^j\,\rho,\qquad Q_{j}:=Q_{r_j, b\,\omega^{q-p+1}_j\,r_j^{sp}},\qquad
\mathcal{Q}_j:=Q_{r_{j}, b \omega^{q-p+1}_j (\epsilon r_j)^{sp}},\\
\omega_j:=\max\big[(1-\sigma_0) \omega_{j-1}, \frac{1}{\delta_0}\operatorname{Tail}(u, \mathcal{Q}_{j-1})\big],\qquad j=1, 2, ... .
\end{cases}
\end{equation}
By the fact that $\omega_{j+1}\geqslant (1-\sigma_0) \omega_j$ and by our choice of $\epsilon_0$, the following inclusion follows
$$\mathcal{Q}_{j+1}\subset Q_{j+1} \subset Q_j,\qquad j=0, 1, ... .$$
We can repeat the previous arguments assuming
on each step that 
\begin{equation}\label{eq5.4}
\max\big(\mu^+_{j}, -\mu^-_{j}\big)\leqslant (1+\eta_0)\,\omega_{j}.
\end{equation}
This yields
\begin{equation}\label{eq5.5}
\osc\limits_{\mathcal{Q}_{j+1}}\leqslant \osc\limits_{Q_{j+1}} u\leqslant \omega_{j+1}.
\end{equation}
It remains to control the tail term at each step. To this end, we claim that
\begin{equation}\label{eq5.6}
\frac{1}{\delta_0}\operatorname{Tail}(u, \mathcal{Q}_{j})\leqslant  \frac{\gamma \epsilon^{\frac{sp}{q}}}{\delta_0}\,\omega_j+\frac{\gamma}{\delta_0} \bigg(\int^{t_0}_{t_0- \omega^{q-p+1}_0 \,\rho^{sp}}\int_{\mathbb{R}^N\setminus B_{\tilde{R}}(x_0)}\frac{|u(x, t)|^{p-1}}{|x-x_0|^{N+sp}}\,dx\bigg)^{\frac{1}{q}}.
\end{equation}
Indeed,
\begin{equation*}
\begin{aligned}
\big[\operatorname{Tail}(u, \mathcal{Q}_{j})\big]^q&=\int^{t_0}_{t_0-b \omega^{q-p+1}_j\,(\epsilon r_j)^{sp}}\int_{B_{\rho}(x_0)\setminus B_{ r_j}(x_0)}\frac{|u(x, t)|^{p-1}}{|x-x_0|^{N+sp}} dx dt
\\&+\int^{t_0}_{t_0-b \omega^{q-p+1}_j\,(\epsilon r_j)^{sp}}\int_{\mathbb{R}^N\setminus B_{\rho}(x_0)}\frac{|u(x, t)|^{p-1}}{|x-x_0|^{N+sp}} dx dt.
\end{aligned}
\end{equation*}
By the fact that $\omega_j\geqslant (1-\sigma_0)^{j-i}\,\omega_i\geqslant \big(\frac{1}{2}\big)^{j-i}\omega_i$ for $i\leqslant j$, we obtain
\begin{equation*}
\begin{aligned}
&\int^{t_0}_{t_0-b \omega^{q-p+1}_j\,(\epsilon r_j)^{sp}}\int_{B_{\rho}(x_0)\setminus B_{r_j}(x_0)}\frac{|u(x, t)|^{p-1}}{|x-x_0|^{N+sp}} dx dt
\\=&\sum\limits_{i=1}^j\int^{t_0}_{t_0-b \omega^{q-p+1}_j (\epsilon r_j)^{sp}}\int_{B_{r_{i-1}}(x_0)\setminus B_{ r_i}(x_0)}\frac{|u(x, t)|^{p-1}}{|x-x_0|^{N+sp}} dx dt
\\\leqslant&\gamma \epsilon^{sp}\omega^{q}_j \,\sum\limits_{i=1}^j\frac{\omega^{p-1}_{i-1} r^{sp}_j}{\omega^{p-1}_j r^{sp}_i}
\leqslant \gamma \epsilon^{sp}\omega^q_j 
\sum\limits_{i=1}^j\,(2^{p-1}\,\epsilon_0^{sp})^{j-i}\leqslant \gamma \epsilon^{sp}\,\omega^q_j,
\end{aligned}
\end{equation*}
provided that $\epsilon_0$ is chosen to satisfy 
$$2^{p-1}\epsilon_0^{sp}\leqslant \frac{1}{2}.$$
Moreover,
\begin{equation*}
\begin{aligned}
&\int^{t_0}_{t_0-b \omega^{q-p+1}_j (\epsilon r_j)^{sp}}\int_{\mathbb{R}^N\setminus B_{\rho}(x_0)}\frac{|u(x, t)|^{p-1}}{|x-x_0|^{N+sp}} dx dt
=\int^{t_0}_{t_0-b \omega^{q-p+1}_j\,(\epsilon r_j)^{sp}}\int_{\mathbb{R}^N\setminus B_{\tilde{R}}(x_0)}\frac{|u(x, t)|^{p-1}}{|x-x_0|^{N+sp}} dx dt
\\&\ \ +\int^{t_0}_{t_0-b \omega^{q-p+1}_j (\epsilon r_j)^{sp}}\int_{B_{\tilde{R}}(x_0)\setminus B_{\rho}(x_0)}\frac{|u(x, t)|^{p-1}}{|x-x_0|^{N+sp}} dx dt
\leqslant \int^{t_0}_{t_0- \omega_0^{q-p+1} \rho^{sp}}\int_{\mathbb{R}^N\setminus B_{\tilde{R}}(x_0)}\frac{|u(x, t)|^{p-1}}{|x-x_0|^{N+sp}} dx dt
\\&\ \ +\gamma \epsilon^{sp}\,\frac{r_j^{sp}}{\rho^{sp}}\omega^{q-p+1}_j\,\omega_0^{p-1}
\leqslant \int^{t_0}_{t_0- \omega_0^{q-p+1} \rho^{sp}}\int_{\mathbb{R}^N\setminus B_{\tilde{R}}(x_0)}\frac{|u(x, t)|^{p-1}}{|x-x_0|^{N+sp}} dx dt
+\gamma \epsilon^{sp}\,\omega^q_j(2^{p-1}\,(\epsilon \epsilon_0)^{sp})^{j}
\\&\leqslant \int^{t_0}_{t_0- \omega_0^{q-p+1} \rho^{sp}}\int_{\mathbb{R}^N\setminus B_{\tilde{R}}(x_0)}\frac{|u(x, t)|^{p-1}}{|x-x_0|^{N+sp}} dx dt+\gamma \epsilon^{sp}\,\omega^q_j,
\end{aligned}
\end{equation*}
which proves the claim.

From the iterative construction of $\omega_j$ it follows that 
\begin{equation*}
\omega_{j+1}\leqslant(1-\sigma_0)\,\omega_j+\frac{1}{\delta_0}\,\operatorname{Tail}(u, \mathcal{Q}_{j})\leqslant \big(1-\sigma_0+  \frac{\gamma \,\epsilon^{sp}}{\delta_0}\big)\omega_j +\frac{\gamma}{\delta_0} \bigg(\int^{t_0}_{t_0- \omega_0^{q-p+1} \,\rho^{sp}}\int_{\mathbb{R}^N\setminus B_{\tilde{R}}(x_0)}\frac{|u(x, t)|^{p-1}}{|x-x_0|^{N+sp}}\,dx\bigg)^{\frac{1}{q}}.
\end{equation*}
Choosing $\epsilon$ so small that 
$1-\sigma_0+  \frac{\gamma\,\epsilon^{sp}}{\delta_0}\leqslant \sigma <1$, by iteration, we obtain
\begin{equation}\label{eq5.7}
\omega_{j+1}\leqslant \sigma^{j+1}\,\omega_0+\frac{\gamma}{\delta_0(1-\sigma)}\bigg(\int^{t_0}_{t_0- \omega_0^{q-p+1} \,\rho^{sp}}\int_{\mathbb{R}^N\setminus B_{\tilde{R}}(x_0)}\frac{|u(x, t)|^{p-1}}{|x-x_0|^{N+sp}}\,dx\bigg)^{\frac{1}{q}}.
\end{equation}
So, for any $1\leqslant i \leqslant j+1$ there holds
\begin{equation}\label{eq5.8}
\osc\limits_{Q_{r_i, \omega_i^{q-p+1} r_i^{sp}}(x_0, t_0)} u\leqslant \gamma \omega_0\sigma^i+
\gamma \bigg(\int^{t_0}_{t_0-\omega_0^{q-p+1}\,\rho^{sp}}\int_{\mathbb{R}^N\setminus B_{\tilde{R}}(x_0)}\frac{|u(x, t)|^{p-1}}{|x-x_0|^{N+sp}}\,dxdt\bigg)^{\frac{1}{q}}.
\end{equation}

\subsection{Reduction of Oscillation Away From Zero}
Assume now that $j_0\geqslant 1$ is the first number for which
\begin{equation}\label{eq5.9}
\begin{cases}
\osc\limits_{Q_{j_0}} u\leqslant \omega_{j_0},\\
\max\big(\mu^+_{j_0}, -\mu^-_{j_0}\big)\geqslant (1+\eta_0)\,\omega_{j_0}.
\end{cases}
\end{equation}
By the fact that $\omega_{j_0}\geqslant \mu^+_{j_0}-\mu^-_{j_0}$, inequalities \eqref{eq5.9} yield
\begin{equation*}
\begin{cases}
\mu^-_{j_0}\geqslant \frac{\eta_0}{1+\eta_0}\mu^+_{j_0}\geqslant \eta_0\,\omega_{j_0},\qquad &\text{if}\quad \max(\mu^+_{j_0}, -\mu^-_{j_0})=\mu^+_{j_0},\\
-\mu^+_{j_0}\geqslant -\frac{\eta_0}{1+\eta_0} \mu^-_{j_0}\geqslant \eta_0\,\omega_{j_0},\qquad &\text{if}\quad \max(\mu^+_{j_0}, -\mu^-_{j_0})=-\mu^-_{j_0}.
\end{cases}
\end{equation*}
Since the second inequality in \eqref{eq5.9} is violated for $j=j_0-1$ (for $j=0$ this inequality is violated by \eqref{eq5.1}), we have
\begin{equation}\label{eq5.10}
\begin{aligned}
\eta_0\,\omega_{j_0}&\leqslant \frac{\eta_0}{1+\eta_0}\,\mu^+_{j_0}\leqslant \mu^-_{j_0}\leqslant \mu^+_{j_0-1}\leqslant 
\max(\mu^+_{j_0-1}, -\mu^-_{j_0-1})
\\&\leqslant (1+\eta_0) \omega_{j_0-1}\leqslant\frac{1+\eta_0}{\sigma_0}\omega_{j_0},\qquad \text{if}\quad
\max(\mu^+_{j_0}, -\mu^-_{j_0})=\mu^+_{j_0}.
\end{aligned}
\end{equation}
Similarly,
\begin{equation}\label{eq5.11}
\begin{aligned}
\eta_0\,\omega_{j_0}&\leqslant -\frac{\eta_0}{1+\eta_0}\mu^-_{j_0}\leqslant -\mu^+_{j_0}\leqslant -\mu^-_{j_0}\leqslant -\mu^-_{j_0-1}\leqslant \max(\mu^+_{j_0-1}, -\mu^-_{j_0-1})
\\&\leqslant (1+\eta_0)\, \omega_{j_0-1}\leqslant \frac{1+\eta_0}{\sigma_0}\omega_{j_0},\qquad \text{if}\quad
\max(\mu^+_{j_0}, -\mu^-_{j_0})=-\mu^-_{j_0}.
\end{aligned}
\end{equation}
Let us consider the case $\max(\mu^+_{j_0}, -\mu^-_{j_0})=\mu^+_{j_0}$, since the  case $\max(\mu^+_{j_0}, -\mu^-_{j_0})-\mu^-_{j_0}$ is analogous. By \eqref{eq5.10}  $u$ is a non-negative 
solution to \eqref{eq1.1}-\eqref{eq1.3} in the cylinder $Q_{j_0}$ satisfying 
\begin{equation}\label{eq5.12}
\eta_0\,\omega_{j_0}\leqslant \mu^-_{j_0}\leqslant u\leqslant\mu^+_{j_0}\leqslant \frac{(1+\eta_0)^2}{\eta_0 \sigma_0}\,\omega_{j_0} \quad \text{in}\quad Q_{j_0}.
\end{equation}
Consider the new unknown function
$$v(x, \tau):=\Big(\frac{u(x, \tau)}{\mu^-_{j_0}}\Big)^q,\quad \tau:=\frac{t}{\omega_{j_0}^{q-p+1}}.$$
The function $v$ is a non-negative, local weak solution to the equation
\begin{equation}\label{eq5.13}
\begin{cases}
v_t+\operatorname{P.V.}\int\limits_{\mathbb{R}^N}K(x, y, \tau)\mathbf{A}(x, y, \tau, v(x, \tau), v(y, \tau))\,dy=0, \quad (x, \tau)\in Q_{r_{j_0},  r_{j_0}^{sp}},\\
\mathbf{A}(x, y, \tau, v(x, \tau), v(y, \tau)):=\Big(\frac{\mu^-_{j_0}}{\omega_{j_0}}\Big)^{p-1-q}|[v(x, \tau)]^{\frac{1}{q}}-[v(y, \tau)]^{\frac{1}{q}}|^{p-2}\big([v(x, \tau)]^{\frac{1}{q}}-[v(y, \tau)]^{\frac{1}{q}}\big),\\
1\leqslant v \leqslant \gamma_0:=\frac{(1+\eta_0)^2}{\eta_0^2\,\sigma_0}\quad \text{in}\quad  Q_{r_{j_0},  r^{sp}_{j_0}}.
\end{cases}
\end{equation}
By the last inequalities in \eqref{eq5.13} the function $v$  belongs to the function space \eqref{eqDefinition1} with $q=1$ defined on $Q_{r_{j_0},  r^{sp}_{j_0}},$  and moreover, by \eqref{eq5.12} and the algebraic Lemma \ref{lemAlg}
\begin{multline*}
\gamma_1(\eta_0, \sigma_0)|v(x, \tau)-v(y, \tau)|^{p-2}(v(x, \tau)-v(y, \tau))\leqslant \mathbf{A}(x, y, \tau, v(x, \tau), v(y, \tau))\leqslant
\\\leqslant \gamma_2(\eta_0, \sigma_0)|v(x, \tau)-v(y, \tau)|^{p-2}(v(x, \tau)-v(y, \tau)),\quad \text{in}\quad Q_{r_{j_0},  r^{sp}_{j_0}},
\end{multline*}
with some $\gamma_1(\eta_0, \sigma_0)$, $\gamma_2(\eta_0, \sigma_0) >0$ depending only on the data and $\eta_0$, $\sigma_0$. This shows that $v$ is a non-negative, local weak solution to \eqref{eq1.1}-\eqref{eq1.3} with $q=1$ in $Q_{r_{j_0},  r^{sp}_{j_0}}$. Choose $\epsilon$ so small that $\gamma^{2-p}_0\,\epsilon^{sp}\leqslant \frac{1}{2}$ and construct in  $Q_{r_{j_0},  r^{sp}_{j_0}}$ the following cylinder
\begin{equation*}
 \mathcal{\tilde{Q}}_{0}:=Q_{r_{j_0},  \tilde{\omega}_{0}^{2-p}\,(\epsilon r_{j_0})^{sp}},\qquad \tilde{\omega}_{0}:=\gamma_0.
\end{equation*}
By our choices (see \cite{AdiMod2025arxiv, Li2026}) the Tail is replaced by
$$\textbf{T}(v, \mathcal{\tilde{Q}}_{0} ):=\int\limits^{t_0}_{t_0-\tilde{\omega}_{0}^{2-p}\, (\epsilon r_{j_0})^{sp}}\int\limits_{\mathbb{R}^N\setminus B_{r_{j_0}}(x_0)}\frac{|v(x, \tau)|^{\frac{p-1}{q}}}{|x-x_0|^{N+sp}} dx\,d\tau.$$
We  also have
$$\osc\limits_{\mathcal{\tilde{Q}}_{0}} v\leqslant \osc\limits_{Q_{r_{j_0},  r^{sp}_{j_0}}} v \leqslant \tilde{\omega}_{0}.$$
Now we can closely follow to \cite[Chapter 4]{Lia2024a} and obtain that there exist $\epsilon_0$, $\tilde{\delta}_0 \in (0, 1)$, $\tilde{\sigma}_0\in (\frac{1}{2}, 1)$ 
depending only on the data, $\eta_0$, $\sigma_0$ such that either
$$\frac{1}{\tilde{\delta}_0}\textbf{T}(v, \mathcal{\tilde{Q}}_{0} )\geqslant \,\tilde{\sigma}_0\,\tilde{\omega}_{0},$$
or
$$\osc\limits_{Q_{\epsilon \epsilon_0 r_{j_0}, \tilde{\omega}_{0}^{2-p}(\epsilon \epsilon_0 r_{j_0})^{sp}}} v\leqslant
(1-\tilde{\sigma}_0)\,\tilde{\omega}_{0}.$$
Continuing in the same way we define 
\begin{equation}\label{eq5.14}
\begin{cases}
\tilde{r}_{j}:=(\epsilon \epsilon_0)^j\, r_{j_0},\quad \tilde{\omega}_{j+1}:= \max\big[(1-\tilde{\sigma}_0 ) \tilde{\omega}_{j},\,\frac{1}{\tilde{\delta}_0}\,\textbf{T}(v, \mathcal{\tilde{Q}}_{j})\big],\quad j\geqslant 0,\\
\tilde{Q}_{j}:=Q_{\tilde{r}_j, \tilde{\omega}^{2-p}_j\,\tilde{r}_j^{sp}},\quad
\mathcal{\tilde{Q}}_j:=Q_{\tilde{r}_{j}, \tilde{\omega}^{2-p}_j (\epsilon \tilde{r}_j)^{sp}}.
\end{cases}
\end{equation}
To proceed we  observe that 

Claim. There holds
\begin{equation}\label{eq5.15}
\frac{1}{\tilde{\delta}_0}\textbf{T}(v, \mathcal{\tilde{Q}}_{j})\leqslant  \frac{\gamma \gamma^{\frac{(p-1)(1-q)}{q}}_0 \,\epsilon^{sp}}{\tilde{\delta}_0}\,\tilde{\omega}_j
+\frac{\gamma}{\omega^q_{j_0} \tilde{\delta}_0} \int\limits^{t_0}_{t_0- \omega^{q-p+1}_0\rho^{sp}}\int\limits_{\mathbb{R}^N\setminus B_{\tilde{R}}(x_0)}\frac{|u(x, t)|^{p-1}}{|x-x_0|^{N+sp}}\,dx\,dt.
\end{equation}
Indeed,
\begin{multline}\label{eq5.16}
\textbf{T}(v, \mathcal{\tilde{Q}}_{j})\leqslant\int\limits^{t_0}_{t_0-\tilde{\omega}^{2-p}_j\,(\epsilon \tilde{r}_j)^{sp}}
\int\limits_{B_{r_{j_0}}(x_0)
\setminus B_{\tilde{r}_j}(x_0)} \frac{|v(x, \tau)|^{\frac{p-1}{q}}}{|x-x_0|^{N+sp}}dx\,d\tau+\\+\int\limits^{t_0}_{t_0- \tilde{\omega}^{2-p}_j\,(\epsilon \tilde{r}_{j})^{sp}}
\int\limits_{\mathbb{R}^N\setminus B_{r_{j_0}}(x_0)}\frac{|v(x, \tau)|^{\frac{p-1}{q}}}{|x-x_0|^{N+sp}}dx\,d\tau.
\end{multline}
By our choices $\tilde{\omega}_j\geqslant (1-\tilde{\sigma}_0)^{j-i}\tilde{\omega}_i\geqslant \big(\frac{1}{2}\big)^{j-i}\omega_i$ for $i\leqslant j$ and hence
\begin{multline*}
\int\limits^{t_0}_{t_0-\tilde{\omega}^{2-p}_j\,(\epsilon \tilde{r}_j)^{sp}}\int\limits_{B_{r_{j_0}}(x_0)
\setminus B_{\tilde{r}_j}(x_0)} \frac{|v(x, \tau)|^{\frac{p-1}{q}}}{|x-x_0|^{N+sp}}dx\,d\tau\leqslant\gamma \epsilon^{sp}\,\tilde{\omega}_j\sum\limits_{i=1}^j\frac{\tilde{\omega}^{\frac{p-1}{q}}_{i-1} \tilde{r}^{sp}_j}{\tilde{\omega}^{p-1}_j \tilde{r}^{sp}_i}\leqslant\\\leqslant \gamma \gamma_0^{\frac{(p-1)(1-q)}{q}}\,\epsilon^{sp}\tilde{\omega}_j\sum\limits_{i=1}^j (2^{p-1}\epsilon_0^{sp})^{j-i}\leqslant \gamma \gamma_0^{\frac{(p-1)(1-q)}{q}}\,\epsilon^{sp}\,\tilde{\omega}_j,
\end{multline*}
provided that 
$2^{p-1}\epsilon_0^{sp}\leqslant \frac{1}{2}$. To estimate the second term on the right-hand side of \eqref{eq5.16} we return to the original function $u$ and use \eqref{eq5.12}
\begin{multline*}
\int\limits^{t_0}_{t_0-\tilde{\omega}^{2-p}_j\,(\epsilon \tilde{r}_{j})^{sp}}
\int\limits_{\mathbb{R}^N\setminus B_{r_{j_0}}(x_0)}\frac{|v(x, \tau)|^{\frac{p-1}{q}}}{|x-x_0|^{N+sp}}dx\,d\tau\leqslant\\\leqslant \frac{\gamma}{\omega^q_{j_0}} \int\limits^{t_0}_{t_0-\tilde{\omega}^{2-p}_j\,\omega^{q-p+1}_{j_0}(\epsilon \tilde{r}_{j})^{sp}}
\int\limits_{\mathbb{R}^N\setminus B_{r_{j_0}}(x_0)}\frac{|u(x, t)|^{p-1}}{|x-x_0|^{N+sp}}dx\,dt=\\=
\frac{\gamma}{\omega^q_{j_0}} \int\limits^{t_0}_{t_0-\tilde{\omega}^{2-p}_j\,\omega^{q-p+1}_{j_0}(\epsilon \tilde{r}_{j})^{sp}}
\int\limits_{B_{\rho}(x_0)\setminus B_{r_{j_0}}(x_0)}\frac{|u(x, t)|^{p-1}}{|x-x_0|^{N+sp}}dx\,dt+\\+
\frac{\gamma}{\omega^q_{j_0}} \int\limits^{t_0}_{t_0-\tilde{\omega}^{2-p}_j\,\omega^{q-p+1}_{j_0}(\epsilon \tilde{r}_{j})^{sp}}
\int\limits_{B_{\tilde{R}}(x_0)\setminus B_{\rho}(x_0)}\frac{|u(x, t)|^{p-1}}{|x-x_0|^{N+sp}}dx\,dt+\\+
\frac{\gamma}{\omega^q_{j_0}} \int\limits^{t_0}_{t_0-\tilde{\omega}^{2-p}_j\,\omega^{q-p+1}_{j_0}(\epsilon \tilde{r}_{j})^{sp}}
\int\limits_{\mathbb{R}^N\setminus B_{\tilde{R}}(x_0)}\frac{|u(x, t)|^{p-1}}{|x-x_0|^{N+sp}}dx\,dt.
\end{multline*}
The integrals on the right-hand side we estimate similarly to \eqref{eq5.6}.  By the facts that $\tilde{\omega}_j\geqslant \frac{1}{2}\,\gamma_0$ and $\omega_j\geqslant \big(\frac{1}{2}\big)^{j-i}\omega_i$ for $j\geqslant i$
\begin{multline*}
\frac{1}{\omega^q_{j_0}} \int\limits^{t_0}_{t_0-\tilde{\omega}^{2-p}_j\,\omega^{q-p+1}_{j_0}(\epsilon \tilde{r}_{j})^{sp}}
\int\limits_{B_{\rho}(x_0)\setminus B_{r_{j_0}}(x_0)}\frac{|u(x, t)|^{p-1}}{|x-x_0|^{N+sp}}dx\,dt=\\=
\sum\limits_{i=1}^{j_0}\frac{\gamma}{\omega^q_{j_0}} \int\limits^{t_0}_{t_0-b\tilde{\omega}^{2-p}_j\,\omega^{q-p+1}_{j_0}(\epsilon \tilde{r}_{j})^{sp}}
\int\limits_{B_{r_{i-1}}(x_0)\setminus B_{r_{i}}(x_0)}\frac{|u(x, t)|^{p-1}}{|x-x_0|^{N+sp}}dx\,dt\leqslant\\\leqslant\gamma \epsilon^{sp}\,\tilde{\omega}^{2-p}_j\,\tilde{r}^{sp}_j\sum\limits_{i=1}^{j_0}\frac{\omega^{p-1}_{i-1}}{\omega^{p-1}_{j_0} r^{sp}_i}\leqslant
\gamma \epsilon^{sp}\,\tilde{\omega}_j\,(2^{p-1}\epsilon_0^{sp})^j\sum\limits_{i=1}^{j_0}
(2^{p-1}\,\epsilon_0^{sp})^{j_0-i}\leqslant \gamma \epsilon^{sp}\,\tilde{\omega}_j,
\end{multline*}
provided that $2^{p}\epsilon^{sp}_0\leqslant \frac{1}{2}$.  Similarly
\begin{multline*}
\frac{1}{\omega^q_{j_0}} \int\limits^{t_0}_{t_0-\tilde{\omega}^{2-p}_j\,\omega^{q-p+1}_{j_0}(\epsilon \tilde{r}_{j})^{sp}}
\int\limits_{B_{\tilde{R}}(x_0)\setminus B_{\rho}(x_0)}\frac{|u(x, t)|^{p-1}}{|x-x_0|^{N+sp}}dx\,dt\leqslant\frac{\gamma\, \tilde{\omega}_j}{\gamma^{p-1}_0}\frac{\omega^{p-1}_0}{\omega^{p-1}_{j_0}}\frac{2^{(p-1)j}(\epsilon \tilde{r}_j)^{sp}}{\rho^{sp}}
\leqslant\\\leqslant \gamma \epsilon^{sp} \,\tilde{\omega}_j\big(2^{p-1}\, \epsilon_0^{sp}\big)^{j+j_0}
\leqslant \gamma \epsilon^{sp}\tilde{\omega}_j.
\end{multline*}
Collecting the last four inequalities, from \eqref{eq5.16} we arrive at \eqref{eq5.15}, which proves the claim.

Choosing $\epsilon$ small enough, such that $1-\tilde{\sigma}_0+ \frac{\gamma \gamma^{\frac{(p-1)(1-q)}{q}}_0\,\epsilon^{sp}}{\tilde{\delta}_0} \leqslant \tilde{\sigma} <1$, from \eqref{eq5.14}, \eqref{eq5.15} by 
iteration we obtain
\begin{equation*}
\tilde{\omega}_{j+1}\leqslant \tilde{\sigma}^{j+1}\tilde{\omega}_0+
\frac{\gamma}{\omega^q_{j_0} (1-\tilde{\sigma})\tilde{\delta}_0} \int\limits^{t_0}_{t_0- \omega^{q-p+1}_0\rho^{sp}}\int\limits_{\mathbb{R}^N\setminus B_{\tilde{R}}(x_0)}\frac{|u(x, t)|^{p-1}}{|x-x_0|^{N+sp}}\,dx\,dt,
\end{equation*}
and hence, for any $j\geqslant 0$
\begin{equation*}
\osc\limits_{Q_{\tilde{r}_j, \tilde{\omega}^{2-p}_j \tilde{r}^{sp}_j}} v\leqslant \gamma \tilde{\omega}_0\tilde{\sigma}^j + \frac{\gamma}{\omega^q_{j_0} (1-\tilde{\sigma})\tilde{\delta}_0} \int\limits^{t_0}_{t_0- \omega^{q-p+1}_0\rho^{sp}}\int\limits_{\mathbb{R}^N\setminus B_{\tilde{R}}(x_0)}\frac{|u(x, t)|^{p-1}}{|x-x_0|^{N+sp}}\,dx\,dt.
\end{equation*}
Returning to the original function $u$ and using the fact that $q<1$, the algebraic Lemma \ref{lemAlg} and \eqref{eq5.12}, we get for any $j\geqslant 0$
\begin{equation}\label{eq5.17}
\osc\limits_{Q_{r_{j+j_0},  \omega^{q-p+1}_{j+j_0} r^{sp}_{j+j_0}}} u\leqslant \gamma \gamma_0\,\omega_{j_0}\,\tilde{\sigma}^{j+j_0} +\gamma\,\omega_{j_0}^{1-q}\int\limits^{t_0}_{t_0- \omega^{q-p+1}_{0}\rho^{sp}}\int\limits_{\mathbb{R}^N\setminus B_{\tilde{R}}(x_0)}\frac{|u(x, t)|^{p-1}}{|x-x_0|^{N+sp}}\,dx\,dt.
\end{equation}
\begin{remark}
In the case $q> p-1$, $p >2$, i. e. $q>1$,  we use  here \eqref{eq5.12} and the fact that $a^q-b^q\geqslant (a-b)^q$, $a\geqslant b >0$ to obtain
\begin{equation}\label{eq5.18}
\osc\limits_{Q_{r_{j+j_0},  \omega^{q-p+1}_{j+j_0} r^{sp}_{j+j_0}}} u\leqslant \gamma \gamma_0\,\omega_{j_0}\,\tilde{\sigma}^{\frac{j+j_0}{q}} +\gamma\bigg(\int\limits^{t_0}_{t_0- \omega^{q-p+1}_{0}\rho^{sp}}\int\limits_{\mathbb{R}^N\setminus B_{\tilde{R}}(x_0)}\frac{|u(x, t)|^{p-1}}{|x-x_0|^{N+sp}}\,dx\,dt\bigg)^{\frac{1}{q}}.
\end{equation}
\end{remark}

\subsection{The Final Argument}
To complete the proof of the  continuity we collect estimates \eqref{eq5.8}, \eqref{eq5.17}. So, choosing $\sigma:=\max[\sigma_0, \tilde{\sigma}_0]$, we have with any $j\geqslant 1$
\begin{multline*}
\osc\limits_{Q_{r_{j}, \omega^{q-p+1}_{j} r^{sp}_{j}}} u\leqslant \gamma \,\omega_{0}\,\sigma^j +\gamma  \bigg(\int\limits^{t_0}_{t_0-\omega_0^{q-p+1}\,\rho^{sp}}\int\limits_{\mathbb{R}^N\setminus B_{\tilde{R}}(x_0)}\frac{|u(x, t)|^{p-1}}{|x-x_0|^{N+sp}}\,dxdt\bigg)^{\frac{1}{q}}+\\+
\gamma\,\omega_{0}^{1-q}\int\limits^{t_0}_{t_0- \omega^{q-p+1}_{0}\,\rho^{sp}}\int\limits_{\mathbb{R}^N\setminus B_{\tilde{R}}(x_0)}\frac{|u(x, t)|^{p-1}}{|x-x_0|^{N+sp}}\,dx\,dt.
\end{multline*}
Next, we observe that the sequence $\big\{\omega^{q-p+1}_j r^{sp}_j\big\}_{j \in \mathbb{N}}$ decreases to zero. For fixed $r\in (0, \rho)$
there exists $j \in \mathbb{N}$ such that $\omega^{q-p+1}_{j+1} r^{sp}_{j+1} \leqslant \omega^{q-p+1}_0 r^{sp}_0\leqslant \omega^{q-p+1}_j r^{sp}_j$, which yields 
\begin{multline}\label{eq5.19}
\osc\limits_{Q_{\bar{\epsilon} r, \omega^{q-p+1}_{0} (\bar{\epsilon} r)^{sp}}} u\leqslant \gamma \,\omega_{0}\,\Big(\frac{r}{\rho}\Big)^{\beta} +\gamma  \bigg(\int\limits^{t_0}_{t_0-\omega_0^{q-p+1}\,\rho^{sp}}\int\limits_{\mathbb{R}^N\setminus B_{\tilde{R}}(x_0)}\frac{|u(x, t)|^{p-1}}{|x-x_0|^{N+sp}}\,dxdt\bigg)^{\frac{1}{q}}+\\+
\gamma\,\omega_{0}^{1-q}\int\limits^{t_0}_{t_0- \omega^{q-p+1}_{0}\,\rho^{sp}}\int\limits_{\mathbb{R}^N\setminus B_{\tilde{R}}(x_0)}\frac{|u(x, t)|^{p-1}}{|x-x_0|^{N+sp}}\,dx\,dt,
\end{multline}
with some $\bar{\epsilon} \in (0, 1)$ depending only on the data. Since $\rho \in (r, R)$ is arbitrary,  choose $\rho=r^\mu\,R^{1-\mu}$, $\mu\in (0, 1)$, 
which proves \eqref{eqContinuity}, this completes the proof of Theorem \ref{th1.1}.

\bibliographystyle{abbrvurl}
\bibliography{ref}

\end{document}